\documentclass[11pt,reqno]{amsart}
\usepackage{amsmath,amsfonts, amssymb, amsthm}
  \usepackage{paralist}
  \usepackage{graphics} 
  \usepackage{epsfig} 
\usepackage{graphicx}  \usepackage{epstopdf}
 \usepackage[colorlinks=true]{hyperref}
\hypersetup{urlcolor=blue, citecolor=red}

\newtheorem{theorem}{Theorem}[section]
\newtheorem{corollary}{Corollary}[section]

\newtheorem{lemma}[theorem]{Lemma}
\newtheorem{proposition}{Proposition}[section]
\newtheorem{conjecture}{Conjecture}[section]

\theoremstyle{definition}

\newtheorem{remark}{Remark}[section]

\newcommand{\ep}{\varepsilon}

\def\pmod #1{\ ({\rm{mod}}\ #1)}
\def\ch{\mathrm{ch}}
\newcommand{\cO}{\mathcal O}
\newcommand{\m}{\mathfrak m}
\newcommand{\Tr}{\operatorname{Tr}}
\newcommand{\N}{\operatorname{N}}

\newcommand{\Trd}{\operatorname{Trd}}
\newcommand{\Nrd}{\operatorname{Nrd}}

\newcommand{\F}{\mathbb F}
\newcommand{\Q}{\mathbb Q}
\newcommand{\Z}{\mathbb Z}
\newcommand{\R}{\mathbb R}

\def\bg{\bigg}
\def\({\bg(}
\def\){\bg)}
\def\t{\text}
\def\f{\frac}
\def\mo{{\rm{mod}\ }}
\def\pmod#1{\ (\mo\ #1)}

\def\ord{{\rm ord}}

\def\ov{\overline}
\def\ls{\leq}
\def\gs{\geq}
\def\se {\subseteq}
\def\sm{\setminus}

\def\al{\alpha}

\def\ga{\gamma}

\def\eq{\equiv}

\def\da{\delta}
\def\la{\lambda}
\def\La{\Lambda}
\def\ta{\theta}

\def\supp {\rm supp}
\def\colon{{:}\;}

\newcommand{\Sel}{\operatorname{Sel}}
\newcommand{\Sha}{\operatorname{Sha}}
\newcommand{\Br}{\operatorname{Br}}
\newcommand{\Pic}{\operatorname{Pic}}
\newcommand{\rk}{\operatorname{rank}}
\newcommand{\Gal}{\operatorname{Gal}}
\newcommand{\ang}[1]{\langle #1\rangle}
\newcommand{\hh}[3]{\langle #1,#2\rangle_{#3}}
\newcommand{\PP}{\mathbb P}
\newcommand{\ox}{\cO_{K,S}}
\newcommand{\Ts}{\mathcal T}
\newcommand{\Ws}{\mathcal W}
\newcommand{\Sc}{\mathcal S}
\newcommand{\tr}{\operatorname{Tr}}
\begin{document}
\hbox{Preprint}
\medskip

\title[Diophantine representations with three unknowns]
      {Diophantine representations over global fields with three unknowns}

\author[Zhi-Wei Sun]{Zhi-Wei Sun$^\star$}

\address{School of Mathematics, Nanjing
University, Nanjing 210093, People's Republic of China}
\email{zwsun@nju.edu.cn}

\keywords{Undecidability, definability, diophantine sets, Hilbert's tenth problem, global fields.
\newline \indent
$^\star$ Supported by the National Natural Science Foundation of China (grant no. 12371004).}

\begin{abstract}
We construct an explicit polynomial $H\in\mathbb Z[x,u,v,w]$ of total degree $20$
such that $x\in\mathbb Q$ is not an integer if and only if $H(x,u,v,w)=0$ for some
$u,v,w\in\mathbb Q$. Combining this with a recent result of Sun and Xie, we obtain that
there is no algorithm to decide for any polynomial $G(a,b,c,d,x,y,z)$
with integer coefficients whether
$$\forall a,b,c,d\in\mathbb Q\,\exists x,y,z\in\mathbb Q\,[G(a,b,c,d,x,y,z)=0].$$

 We also give a
three-unknown definition of the complement of any ring of
$S$-integers in every global function field. For every global
field, we give unconditional three-unknown definitions for poles at places
nonsplit in both of two quadratic extensions and, outside a finite
set, for poles of odd order. For number fields, we deduce a
four-unknown definition of the complement of any ring of
$S$-integers, give a sufficient condition in terms of prime
quadratic twists for a three-unknown definition, and obtain a
sharp lower bound for the exceptions to a class of norm equations.
\end{abstract}
\maketitle


\section{Introduction}
\setcounter{equation}{0}

Hilbert's Tenth Problem over a ring $R$ asks for an algorithm
to determine whether a given polynomial equation over $R$ has
a solution in $R$. In 1970, Matiyasevich \cite{M70} proved that
no such algorithm exists over $\Z$. The question how many
unknowns are needed in diophantine definitions is closely related
to the problem of deciding sentences with few quantifiers.

In 1949, Robinson \cite{R49} proved that $\Z$ is definable in the
field $\Q$ of rational numbers. In 2009, Poonen \cite{Po} gave
a universal-existential definition of $\Z$ in $\Q$.
Koenigsmann \cite{K} subsequently proved that $\Q\sm\Z$ is
diophantine over $\Q$. For reductions in the number of unknowns
and extensions to global fields, see Daans \cite{Daans2021},
Zhang and Sun \cite{ZS2022}, Daans \cite{Daans2024} and Sun's preprints
\cite{Sun7,Sun4}.

Let $K$ be a field, and let $m,n\in\Z^+=\{1,2,3,\ldots\}$.
A subset $D\se K^m$ is called \emph{diophantine over $K$ with
$n$ unknowns} if there exists a polynomial
$P\in K[X_1,\ldots,X_m,Y_1,\ldots,Y_n]$ such that
for every $(x_1,\ldots,x_m)\in K^m$ we have
\[
 (x_1,\ldots,x_m)\in D
 \iff\exists y_1,\ldots,y_n\in K\
 [P(x_1,\ldots,x_m,y_1,\ldots,y_n)=0].
\]
In this case, we also say that $D$ has a {\it diophantine representation over $K$
with $n$ unknowns}. In particular, our main results concern
subsets of $K$ (the case $m=1$).

Now we state our first result.

\begin{theorem}\label{rational}
Let 
$$\Sc=\{2,3,5,7,19,47\}\ \ \t{and}\ \ M=5\cdot7\cdot19\cdot47=31255.$$
Put
\begin{equation}\label{explicit}
\begin{gathered}A=\f{95}{48}+6(u^2-M^2x^2),\ \ 
\ \ B=-7+114v^2,
\\P=48^2(w^2+AB(A-1)(B-1))\  \t{and}\ \ H=P\prod_{q\in\Sc} L_q,
\end{gathered}
\end{equation}
where $L_2=u^2+v^2+w^2-7-8x^2$, and
$$L_q=l_qu^2+qv^2+l_qqw^2-(q-1+qx^2)$$
for all $q\in\Sc\sm\{2\}$, with $l_5=2$ and $l_q=1$ for $q=3,7,19,47$. 
Then $H\in\Z[x,u,v,w]$ has total degree $20$, and for every
$x\in\Q$ we have
\[
 x\notin\Z\iff\exists u,v,w\in\Q\ [H(x,u,v,w)=0].
\]
\end{theorem}

Now we give a consequence of Theorem \ref{rational}.

\begin{corollary}\label{mixed}
There is no algorithm to decide, for an arbitrary polynomial
$G\in\Z[X_1,\ldots,X_4,Y_1,Y_2,Y_3]$, whether
\[
 \forall x_1,\ldots,x_4\in\Q\ \exists y_1,y_2,y_3\in\Q\
 [G(x_1,\ldots,x_4,y_1,y_2,y_3)=0].
\]
\end{corollary}

\begin{proof}
Write $\mathbb N=\{0,1,2,\ldots\}$. By the Gauss-Legendre theorem on sums of three square
(cf. \cite[pp. 17--23]{N96}), 
$$\{x^2+y^2+z^2:\ x,y,z\in\Z\}=\mathbb N\sm\{4^a(8b+7):\ a,b\in\mathbb N\}.$$
Thus a positive rational number is a sum of three rational
squares unless it belongs to $7\Q_2^{\times2}$. Indeed, one can
clear a square denominator. Of any two positive numbers $r$ and $2r$,
at least one avoids this exceptional class. Thus, with
$D=u^2+v^2+w^2$, the polynomial
\[
 J(x,u,v,w)=H(x,u,v,w)(1+xD)(2+xD)
\]
represents $\Q\sm\mathbb N$. For $x<0$ take $r=-1/x$.
By Sun and Xie \cite{SunXie}, the existence of a
zero in $\mathbb N^4$ of an integer polynomial $F$ is undecidable.
Apply the indicated prefix to
\[
 G=(F(\boldsymbol x)y_1-1)
       \prod_{j=1}^4 J(x_j,y_1,y_2,y_3).
\]
The sentence is true exactly when $F$ has no zero in $\mathbb N^4$.
\end{proof}

Let $K$ be a global field and $V_K$ the set of its nonarchimedean
places. Normalize each valuation $v$ to have value group $\Z$, with
$v(0)=+\infty$. Write $K_v,\cO_v,\m_v,\kappa_v$ for the
completion, its valuation ring, the maximal ideal of $\cO_v$,
and its residue field, respectively. We regard $K$ as a
subfield of $K_v$. The symbols $\cO_v$ and $\m_v$ always
refer to subsets of $K_v$; when intersecting with $K$ we write
$K\cap\cO_v$ and $K\cap\m_v$ explicitly.
For $S\se V_K$, put
$\ox=\bigcap_{v\in V_K\sm S}(K\cap\cO_v)$.

\begin{theorem}\label{global}
Let $K=\Q$ or let $K$ be a global function field of arbitrary
characteristic. For every finite $S\se V_K$, the set
$K\sm\ox$ is diophantine over $K$ with three unknowns.
More generally, one may replace $\ox$ by any finitely generated
subring of $K$ with fraction field $K$.
\end{theorem}

\begin{remark}\label{oneunknown}
If $K$ is any global function field with full constant field
$\F_q$ and $S=\varnothing$, then
$\cO_{K,S}=\F_q$. Consequently,
\[
 x\in K\sm\cO_{K,S}
 \quad\Longleftrightarrow\quad
 \exists u\in K\ \bigl[(x^q-x)u=1\bigr].
\]
Thus, in this special case only one unknown is needed. 
\end{remark}

\begin{theorem}\label{evenintro}
Let $K$ be a global function field of characteristic two, and let
$L_1,\ldots,L_n$ be separable quadratic extensions of $K$.
Let $D$ consist of the places nonsplit in at least one $L_i$.
Then $K\sm\bigcap_{v\in D}(K\cap\cO_v)$ is diophantine over $K$ with
three unknowns by a polynomial of total degree $6n$. In the case $n=1$,
the polynomial can be taken absolutely irreducible.
\end{theorem}

We give a result for every global field, without hypotheses on
elliptic curves. A {\it multiquadratic extension} below is a field extension with its Galois group an 
elementary abelian $2$-group.

\begin{theorem}\label{almost}
Let $K$ be a global field, and let $S\se V_K$ be finite. For any positive integer $n$,
there are a multiquadratic extension $F/K$ of degree $2^n$
split completely at $S$ and a polynomial $P_n\in K[x,t,y,z]$
such that for any $x\in K$ we have
\begin{equation}\label{exactset}
\begin{split}
 &\exists t,y,z\in K\ [P_n(x,t,y,z)=0]\\
 \iff&\text{some pole of $x$ outside $S$ has odd order}\\
 &\text{or does not split completely in $F$.}
\end{split}
\end{equation}
\end{theorem}

Thus an element of $K\sm\ox$ is missed exactly when all its
poles outside $S$ have even order and split completely in $F$.
Theorem~\ref{count} gives matching upper and lower bounds for
this exception by height. We may prescribe finitely many further
places off $S$ to be nonsplit. For the height $H_K$ of
\eqref{Ht}, the number of omitted nonintegral elements of height
at most $B$ has order $B^{3/2}(\log B)^{2^{-n}-1}$. The total
number of elements in this height range has order $B^2$.
Here the order of a pole at $v$ is the positive integer $-v(x)$,
independent of the residue degree of $v$.

\begin{corollary}\label{fourunknowns}
Let $K$ be any number field. For every finite $S\se V_K$, the
set $K\sm\ox$ is diophantine over $K$ with four unknowns.
More generally, the same holds for the complement of any finitely
generated subring of $K$ with fraction field $K$.
\end{corollary}
The proof of Corollary~\ref{fourunknowns} is given at the end of
Section~\ref{bounds}.
It gives another proof, for number fields, of the four-unknown
result of \cite{Sun4}.

In contrast with Corollary \ref{fourunknowns},
we formulate the following conjecture.

\begin{conjecture}\label{threeunknownoptimal}
 Let $K$ be any number field, and let $S\se V_K$ be
finite. Then $K\sm\ox$ is diophantine over $K$ with three
unknowns.
\end{conjecture}

\begin{theorem}\label{bothintro}
Let $L_1$ and $L_2$ be separable quadratic extensions of a global
field $K$. Then the set
\[
 \{x\in K:\ v(x)<0\ \t{for some}\ v\in V_K\ \text{nonsplit in both } L_1\ \t{and}\ L_2\}
\]
is diophantine over $K$ with three unknowns by an absolutely
irreducible polynomial.
\end{theorem}

For distinct extensions the places in this theorem have Dirichlet
density $1/4$. In contrast, a nonempty union of nonsplit sets of
quadratic extensions has density at least $1/2$. We prove the
theorem in Section~\ref{fixed}.

Now we present one more theorem.

\begin{theorem}\label{oneunknownobstruction}
Let $K$ be any global field, and let $S\se V_K$ be finite. If $\ox$
is infinite, then $K\sm\ox$ cannot be diophantine over $K$ with
one unknown.
\end{theorem}

The infinitude condition holds for every number field. For a global
function field, it holds precisely when $S\ne\varnothing$, by Remark~\ref{oneunknown} and the
Riemann--Roch theorem (cf.\,\cite{Stichtenoth}) applied to multiples of a place in $S$.
We prove Theorem~\ref{oneunknownobstruction} in Section~\ref{oneobstruction}.

Here we propose another conjecture for further research.

\begin{conjecture} \label{two-unknown} Let $K$ be a global field, and let $S\se V_K$ be
finite. If $\ox$ is infinite, then $K\sm\ox$ cannot be
diophantine over $K$ with two unknowns.
\end{conjecture}

\begin{remark} In contrast with Theorem \ref{rational}, Conjecture \ref{two-unknown}
predicts that $\Q\sm\Z$ cannot be diophantine over $\Q$ with two unknowns.
\end{remark}

Theorem~\ref{rational} and the $K=\Q$ case of
Theorem~\ref{global} use the pointwise $2$-converse of OpenAI \cite[Theorem~1.1]{OAI2}. We specify the
precise input in Section~\ref{Qsection}. The proof in odd positive
characteristic uses instead the analytic rank-one theorem of
Qiu \cite{Qiu}. The main difficulty in both cases is to produce
points on two curves with the same twist parameter. In
Sections~\ref{desc} and \ref{dropsection} we give a simultaneous
descent applicable to both constructions.

In characteristic two we obtain a local-global principle for two
additive equations. It permits the use of just two further unknowns
after a common parameter has been chosen. Theorem~\ref{evenintro}
follows from Theorem~\ref{inert} by taking products. For any
finite $S$ we can arrange $D\se V_K\sm S$ and obtain
Dirichlet density $1-2^{-n}$ for $D$ (Corollary~\ref{densitytwo}).
Over a rational function field of characteristic two we give an
explicit sextic for poles at odd-degree places, including infinity
(Corollary~\ref{odddeg}).
For nonempty $S$ the characteristic two assertion of
Theorem~\ref{global} is proved in
Sections~\ref{newadd} and~\ref{everypole}.
The key point is to choose an auxiliary quadratic extension
nonsplit at every place of $S$. At a pole split in that extension
we can change two local invariants independently, whatever the
order of the pole. Three such extensions suffice to cover all
places outside $S$ apart from finitely many.
The full assertion for arbitrary number fields remains open here.
Section~\ref{modules} deals with finite modules.
In Sections~\ref{fixed}--\ref{bounds} we prove
Theorem~\ref{almost} and count the exceptions. In characteristic
different from two our unconditional argument uses Ch\^atelet
surfaces, first with a fixed quadratic field and then with a
quadratic field depending on the input.
Section~\ref{sharp} sharpens this result for number fields
when $S=\varnothing$. We also detect a pole of even
order if the input is locally nonsquare there. We also prove
that the remaining order of magnitude is optimal for the
family of norm equations specified in that section.

\section{Local conditions}\label{local}
\setcounter{equation}{0}

\begin{lemma}\label{balls}
Let $K$ be any global field. At finitely many distinct $v\in V_K$,
choose $t_v\in K$, $n_v\in\Z$, and either of the two conditions
\[
 v(x-t_v)\gs n_v,\qquad v(x-t_v)<n_v .
\]
For any such choices, the set of all $x\in K$ satisfying the
selected condition at every specified place is diophantine over
$K$ with three unknowns.
\end{lemma}
\begin{proof}
For an empty list use the zero polynomial. Otherwise, if the
number of places is odd, adjoin an auxiliary place $l$ distinct
from them. Let $D$ be a quaternion algebra over $K$ ramified precisely
at the resulting places and split at every archimedean place.
Write $\Trd_{D/K}:D\to K$ and $\Nrd_{D/K}:D\to K$
for its reduced trace and reduced norm, respectively.
By weak approximation take
$t,B\in K$ with $v(t-t_v)\gs n_v$ and $v(B)=1-2n_v$ at the
original places, and $l(B)=1$ if $l$ was added.
For $Y=B(x-t)^2$, we have $v(Y)>0$ precisely in the first case,
and $v(Y)<0$ otherwise. Thus $1+Y\ne0$.

At each place $v$ ramified in $D$ choose $a_v\in\kappa_v$
so that $Z^2-Z+a_v$ is irreducible over $\kappa_v$.
Such an $a_v$ always exists: in residue characteristic two
choose $a_v$ with $\Tr_{\kappa_v/\F_2}(a_v)=1$;
in odd residue characteristic choose $a_v$ with
$1-4a_v$ nonsquare in $\kappa_v$.
In either case the polynomial is separable. Choose $A,C\in K$
with residues $(a_v,0)$ or $(0,a_v)$ at each original place
$v$, according as the first or the second condition is desired,
and with residues $(a_l,a_l)$ at $l$ if it was added. Put
\[
 T=(A+CY)/(1+Y).
\]
At each ramified place $Z^2-Z+T$ is irreducible if the desired
condition holds, and otherwise splits with simple roots. At $l$
it is always irreducible. By the quadratic embedding criterion
\cite{GilleSzamuely}, all conditions hold exactly when $D$
has an element $z$ with $\Trd_{D/K}(z)=1$ and
$\Nrd_{D/K}(z)=T$.
Choose $z_0\in D$ with $\Trd_{D/K}(z_0)=1$ and a $K$-basis
$e_1,e_2,e_3$ of $\ker(\Trd_{D/K})$. Such a basis exists also
in characteristic two, since $\Trd_{D/K}$ is a nonzero
$K$-linear form (as can be checked over a splitting field).
The desired polynomial in $K[x,u,v,w]$ is
\[
 (1+Y)\Nrd_{D/K}(z_0+u e_1+v e_2+w e_3)-A-CY .
\]
The denominator $1+Y$ never vanishes on $K$, so clearing it
introduces no spurious solutions. The total degree is at most four.
\end{proof}

For the rest of Sections~\ref{local}--\ref{nf} assume
$\ch(K)\ne2$. We write $a\sim b$ if $a/b$ is a nonzero square
and $[a]$ for the square class of $a$. Use additive notation for
the exponent of a Hilbert symbol,
$(a,b)_v=(-1)^{\hh a b v}$. For a finite set $\Sigma$ of places
containing the archimedean and dyadic places, put
\[
 V_\Sigma=\cO_{K,\Sigma}^{\times}/\cO_{K,\Sigma}^{\times2}
 \ \ \t{and}\ \ 
 W_\Sigma=\prod_{v\in\Sigma} K_v^\times/K_v^{\times2}.
\]
In this notation only the finite members of $\Sigma$ enter the
definition of the ring. We take $\Sigma$ nonempty and large
enough that the ring is principal, by adjoining primes generating
the class group. Pair the factors of $W_\Sigma$ by the sum of
their additive Hilbert symbols.

\begin{lemma}\label{prime}
The natural map $V_\Sigma\to W_\Sigma$ is injective and its
image is its own orthogonal complement. For every $z\in W_\Sigma$
there are infinitely many primes $l$ outside $\Sigma$ with a
generator $\pi_l$ having image $z$ and divisor $l$ off $\Sigma$.
\end{lemma}
\begin{proof}
A unit whose image is trivial defines either a split algebra or
an everywhere unramified quadratic extension split at $\Sigma$.
The latter would be a nontrivial quotient of the ideal class
group of $\cO_{K,\Sigma}$ by class field theory, contrary to
principality. (In the function field case the splitting at the
nonempty set $\Sigma$ is part of this class field condition.) Reciprocity gives isotropy. The unit
theorem gives $\dim V_\Sigma=|\Sigma|$. The local dimensions at
odd finite, dyadic, real and complex places are respectively
$2,2+[K_v:\Q_2],1,0$. They sum to $2|\Sigma|$, also in the
function field case. This proves the first assertion.

Put $L=K(\sqrt{V_\Sigma})$, and define
\[
\lambda_z(b)=\sum_{v\in\Sigma}\hh{z_v}b v
\qquad(b\in V_\Sigma).
\]
Kummer theory gives a canonical isomorphism
of $\F_2$-vector spaces
\[
\Gal(L/K)\cong\operatorname{Hom}_{\F_2}(V_\Sigma,\F_2).
\]
By the Chebotarev density theorem
\cite[Theorem~6.3.1]{FriedJarden}, there are infinitely many primes
$l\notin\Sigma$ unramified in $L$ whose Frobenius automorphism
$\operatorname{Frob}_l\in\Gal(L/K)$ corresponds to $\lambda_z$.
For any such prime take a generator in $\cO_{K,\Sigma}$.
By reciprocity its image differs from $z$ by a vector orthogonal
to $V_\Sigma$, so a unit supplies the required correction.
\end{proof}

\section{Simultaneous two-descent}\label{desc}
\setcounter{equation}{0}

Take $a_i,f_i\in K^\times$, $c_i=1-a_i\ne0$ $(i=0,1)$, and put
\[
 \al_i=f_ic_i,\quad \kappa_i=-f_ia_i,\quad k_i=-a_ic_i.
\]
Assume that the six classes $f_i,a_i,c_i$ are independent modulo
$\ang{-1}$, and let $C$ be their span together with $[-1]$.
The two choices of square classes used below are
\[
 \begin{array}{c|cc}
 &\ep_0&\ep_1\\ \hline
 {\rm I}&1&-1\\
 {\rm II}&-\kappa_0&1
 \end{array}
\]
Here and below $\ep_i$ can be changed by a square. With $h\in
K^\times$, set
\begin{equation}\label{E}
 E_i(h)\colon Y^2=X(X-d_i)(X-d_i a_i)\ \ \t{with}\ \ d_i=\ep_if_i h.
\end{equation}
We use the standard full two-descent coordinates $(X,X-d_i a_i)$
in square classes. At a root put the product of the other two
root differences in place of a zero coordinate. The three points
of order two, in order of abscissae $0,d_i,d_i a_i$, have images
\begin{equation}\label{tors}
 \begin{aligned}
 T_{i,0}=(a_i,-d_i a_i),\ T_{i,1}=(d_i,d_ic_i),\ 
 T_{i,a}=(d_i a_i,k_i)=T_{i,0}T_{i,1}.
 \end{aligned}
\end{equation}
Write $\Ts_i(h)$ for their span, and $\Ws_{i,v}$ for the local
Kummer image. The $2$-Selmer group consists of the global pairs
belonging to $\Ws_{i,v}$ at every place. For related simultaneous
twisting arguments see Harpaz \cite{Harpaz}.

\begin{lemma}\label{bridge}
Over $K$ or $K_v$, if $t=a_i+f_i z^2$, $z\ne0$ and
$t(t-1)\sim\ep_i h$, then $(t,\al_i)$ is a Kummer image.
Conversely, if $(R,\al_i)$ is a Kummer image outside the image of
the two-torsion, we can take such $t$ and $z$ with $t\sim R$.
\end{lemma}
\begin{proof}
Take $X=d_it$. The right hand side of \eqref{E} is
$d_i^3t(t-1)f_i z^2$, a nonzero square because $d_i=\ep_i f_i h$.
Multiply the image $(d_it,d_if_i)$ by $T_{i,1}$ to obtain
$(t,f_i c_i)$. Conversely multiply by the same class and take
a representative point. It is neither a root point nor the origin,
since its class lies outside the image of the two-torsion.
Setting $t=X/d_i$ gives $t\sim R$ and
$t-a_i\sim\al_i c_i\sim f_i$, so $t=a_i+f_i z^2$ with $z\ne0$.
The equation of the curve then gives $t(t-1)\sim\ep_i h$.
\end{proof}

At an odd finite place $\dim\Ws_{i,v}=2$, since multiplication
by $2$ is invertible on an open subgroup and the kernel and
cokernel on the remaining finite quotient have the same order.
If $a_i,c_i$ are units and $v(d_i)$ is even, the image consists
of all pairs with even valuations. Indeed, after removing a
square factor of $d_i$, the three roots are distinct modulo
$\m_v$, and the assertion follows by taking valuations in
\eqref{E} and using the dimension. If $v(d_i)$ is odd and
$a_i,c_i$ are units, $T_{i,a},T_{i,0}$ have valuation vectors
$(1,0),(0,1)$ and form a basis.

\subsection{The local data}
Take $\Sigma$ as in Lemma~\ref{prime}, containing the supports
of all parameters above except $h$. For $v\in\Sigma$ prescribe
$t_{i,v}=a_i+f_i z_{i,v}^2$, with $z_{i,v}\ne0$, and classes $H_v$
such that
\begin{equation}\label{data}
 [t_{i,v}(t_{i,v}-1)]=[\ep_i]H_v\ \ \t{and}\ \ 
 \prod_{v\in\Sigma}(t_{0,v},t_{1,v})_v=1 .
\end{equation}
Write $R_{i,v}=[t_{i,v}]$. We also specify distinct odd finite
places $w_0,w_1\in\Sigma$. At both, the classes $R_{0,v},R_{1,v}$,
$\al_0,\al_1$ have even valuations. At $w_i$ the other curve has
$a_{1-i},c_{1-i}$ units and $d_{1-i}$ of even valuation, evaluated
using $[h]=H_v$. The conditions on curve $i$ are
\[
 \begin{array}{c|cc}
 &v(a_i)&\text{class of even valuation}\\ \hline
 {\rm I},\ \t{or }{\rm II}\text{ with }i=1&1&d_i\\
 {\rm II}\text{ with }i=0&-1&d_i a_i .
 \end{array}
\]

\begin{proposition}\label{sim}
Under these assumptions there are $h,r_0,r_1\in K^\times$ with
$[r_i]_v=R_{i,v}$ on $\Sigma$ and $[h]_v=H_v$ there except
possibly at $w_0,w_1$, such that for $i=0,1$ we have
\begin{equation}\label{goal}
 \Sel_2(E_i(h)/K)=\Ts_i(h)\oplus\ang{\ga_i},
 \quad \ga_i=(r_i,\al_i),\quad \dim\Ts_i(h)=2.
\end{equation}
At $w_0$ and $w_1$ only a unit twist is needed.
\end{proposition}

\subsection{Putting the two classes in the Selmer groups}
We first construct $h,r_i$ without changing any prescribed
class. Write $V=V_\Sigma$ and let $\mu_H,\mu_i$ be the functionals
on $V$ obtained by pairing with $H,R_i$ in $W_\Sigma$. Then
\begin{equation}\label{mu}
 \mu_i(\kappa_i)=0\ \ \t{and}\ \ \mu_i(\al_i)=\mu_H(\al_i).
\end{equation}
In fact, writing $t=t_{i,v}$ and $z=z_{i,v}$, we have
\[
 t/a_i=1-\kappa_i(z/a_i)^2\ \ \t{and}\ \ 
 (t-1)/(-c_i)=1-\al_i(z/c_i)^2.
\]
Thus $(t,\kappa_i)_v=(a_i,\kappa_i)_v$ and
$(t,\al_i)_v=(-c_i\ep_i H_v,\al_i)_v$. Apply reciprocity to
the fixed factors. It is important here to allow $H_v$ to vary.

For each type $e=(e_0,e_1)\in\F_2^2$ put
\[
 D_e=\{\la\in V^*:\ \la(\al_i)=0\ (e_i=0),\
                       \la(\kappa_i)=0\ (e_i=1)\}.
\]
Choose $Z\in V^*$ with $Z(\kappa_i)=0$ and
$Z(\al_i)=\mu_{1-i}(\al_i)$, possible by independence. Put
\[
 \begin{aligned}
 \La_{00}=Z+\mu_0+\mu_1+\mu_H,\ \La_{11}=Z,\
 \La_{10}=Z+\mu_0,\ \La_{01}=Z+\mu_1 .
 \end{aligned}
\]
By \eqref{mu}, $\La_e\in D_e$. List $\La_e$ once and a basis
of $D_e$ twice for each type. Index the entries by $j$, writing
$\la_j,e(j)$ for the functional and type. We may append a zero
of type $00$. Choose $\rho_j\in W_\Sigma$ inducing $\la_j$.
Since $\sum_j\la_j=\mu_H$ and $\sum_j e_i(j)\la_j=\mu_i$,
Lemma~\ref{prime} supplies $\Sigma$-units $h^*,r_i^*$ such that
\begin{equation}\label{hr}
 h=h^*\prod_j\pi_j\ \ \t{and}\ \ r_i=r_i^*\prod_j\pi_j^{e_i(j)}
\end{equation}
have the required classes whenever $\pi_j$ induces $\rho_j$ on
$\Sigma$ and has divisor a single prime $l_j$ outside $\Sigma$.
Use distinct primes. By Lemma~\ref{bridge} our classes already
satisfy the local conditions on $\Sigma$.

\begin{lemma}\label{edges}
The primes and their generators can be chosen so that at $l_j$ we have
$r_i\sim1$ for $e_i(j)=0$, and 
$ r_i\sim-\ep_i h$ for $e_i(j)=1$.
The first generator may be fixed in advance with the required
divisor and prescribed classes.
\end{lemma}
\begin{proof}
Put $b_{ij}=\hh{r_i}{\ep_i h}{l_j}$ and $b_j=(b_{0j},b_{1j})$.
The desired conditions amount to $b_j=0$ because $v_{l_j}(h)=1$.
On adjoining the preceding primes $l_a$ to $\Sigma$ in
Lemma~\ref{prime}, we may specify $\pi_j$ to have either unit
class at each $l_a$. Its actual valuations there are even.
Inductively each earlier $\pi_a$ has divisor $l_a$ off the original
$\Sigma$, so multiplication by
$\prod_{a<j}\pi_a^{-v_{l_a}(\pi_j)}$, a global square, makes
all these valuations zero without changing any of the prescribed
square classes. Thus each $\pi_j$ has divisor exactly $l_j$ off
the original $\Sigma$, as required in \eqref{hr}.
The reverse symbol is then determined by reciprocity for
$\pi_j$ and $\pi_a$. Changing this choice for a pair
adds $e(j)+e(a)$ at both ends of the pair and nowhere else.
This follows by expanding the exponents in
$r_i/(-\ep_i h)^{e_i(j)}$ at $l_j$. Thus we can make all these
choices independently, including pairs involving the first prime.

The orthogonal complement of the space of changes consists of
\[
 y_j=y_*+\eta(e_1(j),e_0(j))\ \ \t{with}\ y_*\in\F_2^2\ \t{and}\ \eta\in\F_2 .
\]
Indeed, $(y_j+y_a)\cdot(e(j)+e(a))=0$ for every pair. Comparison
with types differing in either coordinate shows that $y$ depends
only on the type. Subtracting the value at $00$ leaves
$(0,s),(t,0),(z,z)$ at $10,01,11$, with $s=t=z$.

Now $\sum_j b_{ij}=0$ by reciprocity, since at $\Sigma$ we have
$(t,t(t-1))_v=1$. Also
\[
 e_1(j)b_{0j}+e_0(j)b_{1j}=\hh{r_0}{r_1}{l_j}.
\]
To see this write $r_i=(-\ep_i h)^{e_i(j)}u_i$ locally, with
$u_i$ a unit. The only possible extra term occurs at type $11$,
where $-\ep_0\ep_1$ is a square, in case II because
$\la_j(\kappa_0)=0$. Hence $(-\ep_0h,-\ep_1h)_{l_j}=1$ there.
The sum of the right hand sides vanishes by \eqref{data} and
reciprocity. This proves the lemma.
\end{proof}

At $l_j$ a $\Sigma$-unit $b$ has character $(-1)^{\la_j(b)}$.
Thus $\ga_i$ is trivial there for $e_i(j)=0$, and is $T_{i,a}$
otherwise, by \eqref{tors}. All remaining places have the even
valuation condition. Thus $\ga_i$ belongs to the Selmer group.
The valuations at types $00,10,01$ give independence of $h,r_0,r_1$
modulo $C$. In particular, the two torsion images $T_{i,a}$ and $T_{i,0}$
are independent, as their valuation vectors are independent at
any of the $l_j$. The first coordinate of $\ga_i$ is $r_i$,
which is not in $C+\ang h$, whereas both coordinates of all
torsion images are in $C+\ang h$. This proves independence of
the three classes.

\section{Removing the extra Selmer classes}\label{dropsection}
\setcounter{equation}{0}

Keep $r_0,r_1$ fixed. We allow changes of $h$ preserving its
classes at the $l_j$ and on $\Sigma\sm\{w_0,w_1\}$, the valuation
parities at $w_0,w_1$, and the two Selmer conditions for $\ga_i$.
Put $L=C+\ang{h,r_0,r_1}$ in the square class space.

\begin{lemma}\label{rigid}
For any such $h$, we have
\[
 \Sel_2(E_i(h)/K)\cap (L\times L)=\Ts_i(h)\oplus\ang{\ga_i}.
\]
\end{lemma}
\begin{proof}
Take a pair $(R,T)$ on the left. Use $T_{i,a},T_{i,0}$ to
remove the occurrences of $h$ in its two coordinates.
At type $00$ both valuations are even after this operation.
Since the local Kummer image at $l_j$ is spanned by the two
torsion images with independent valuation vectors, the class
must be trivial there. Since the functionals span $D_{00}$ and both
$r_j$ are squares there, the constant parts are in
$\ang{\al_0,\al_1}$. Write $j=1-i$, and put
\[
 R=r_i^s r_j^t\al_i^m\al_j^n\ \ \t{and}\ \ 
 T=r_i^{s'}r_j^{t'}\al_i^{m'}\al_j^{n'},
\]
with exponents in $\F_2$.

At type $e_i=0,e_j=1$ the class is $T_{i,a}^tT_{i,0}^{t'}$,
by the valuations. All comparisons of constants at this type are
modulo $\ang{\al_i,\kappa_j}$, the annihilator of its functionals.
The first coordinate gives
\[
 \al_j^n\sim(-\ep_i\ep_j f_i a_i)^t a_i^{t'}
                         \pmod{\ang{\al_i,\kappa_j}} .
\]
In case I this gives $n=t=t'=0$ by independence. In case II with
$i=1$ the extra factor $\kappa_0$ is immaterial and we have the
same conclusion. In both instances the second coordinate gives
$n'=0$. In case II with $i=0$ the factor in parentheses is
$-1$ modulo squares, giving $n=t'=0$. The second coordinate now
gives $\al_1^{n'}\sim(\al_0\kappa_0)^t$ modulo
$\ang{\al_0,\kappa_1}$, whence $n'=t=0$.

At type $e_i=1,e_j=0$ we have $r_i\sim d_i a_i$ and
$\al_i\sim k_i$. Compare with $T_{i,a}^sT_{i,0}^{s'}$.
The first coordinate gives $\al_i^m\sim a_i^{s'}$ modulo
$\ang{\kappa_i,\al_j}$, so $m=s'=0$. The second gives $m'=s$,
leaving only $\ga_i^s$.
\end{proof}

\subsection{The change of local conditions}
If only the conditions at a finite set $D$ of odd places change,
write $\Ws_v,\Ws'_v$ for the old and new local images and put
$U_v=\Ws_v\cap\Ws'_v$. Denote by $I,I'$ the images of the
two Selmer groups in the direct sums over $D$ of
$\Ws_v/U_v,\Ws'_v/U_v$, respectively. Then
\begin{equation}\label{dim}
 \begin{aligned}
 \dim\Sel'_2-\dim\Sel_2&=\dim I'-\dim I,\\
 \dim I'+\dim I&\ls\sum_{v\in D}(2-\dim U_v).
 \end{aligned}
\end{equation}
The kernels coincide with the intersection. For the inequality,
the local Tate pairing in our coordinates is
$\hh R{T'}v+\hh T{R'}v$ on $(R,T),(R',T')$. By local duality
each Kummer image is its own orthogonal complement, so the two
quotients pair perfectly. Reciprocity makes the global images
orthogonal, since the local pairings outside $D$ vanish.

At $w_i$ twist by a nonsquare unit. For curve $i$ the old and new
images meet in the line of old classes with both valuations even.
Indeed, for $d$ a unit and $v(a)=1$ in \eqref{E}, if $v(X)\ls0$,
then $X/(X-da)$ is a principal unit. If $v(X)>0$, then $X-d$
is a unit, so both valuations have the same parity and they
cannot both be positive even. The root values follow from
\eqref{tors}. Thus the unit part is the unit diagonal, since the
image has dimension two and $T_0$ has valuation vector $(1,1)$.
Twisting changes $T_0$ by $(1,\xi)$ with $\xi$ a nonsquare unit,
which is off that diagonal. Here square factors of $d$ can always
be removed. When $v(a)=-1$ use $(da,1/a)$ instead of $(d,a)$.
This changes coordinates by $(R,T)\mapsto(R,RT)$.

Consequently, $T_{i,0}$ is nonzero modulo the intersection, and a
second class $T_i^*$ is zero there, where
\[
 T_i^*=\begin{cases}
 T_{0,a}&\t{in case II with }i=0,\\
 T_{i,1}&\t{otherwise}.
 \end{cases}
\]
The other curve has unchanged local image.

\begin{proof}[Proof of Proposition~\ref{sim}]
Suppose the dimension for curve $i$ exceeds three. By
Lemma~\ref{rigid} choose a class $(R,T)$ outside $L\times L$.
Multiply by $T_{i,0}$ if necessary to make its valuations even
at $w_i$. Enlarge $\Sigma$ to $\Sigma'$ containing all auxiliary
primes and all supports of $h,r_0,r_1,R,T$. Choose a functional
$\la$ on $V_{\Sigma'}$ with $\la(h)=1$ and vanishing on
\[
 -1,\ r_0,\ r_1,\ \al_0,\ \al_1,\ f_{1-i},\ a_{1-i}.
\]
The additional conditions are given by
\[
 \begin{array}{c|ccc}
 &\la(f_i)&\la(a_i)&\t{further condition}\\ \hline
 T_i^*=T_{0,a}&\da&0&\la(R^\da T)=1\\
 T_i^*=T_{i,1}&\eta&\eta&\la(RT^{1+\eta})=1 .
 \end{array}
\]
For some choice of the bit $\da$ or $\eta$ the argument in the
last column lies outside $L$, since the two possible arguments
span the same space as $R,T$. All other prescriptions are
consistent by the independence already established.

Let $\omega$ be valuation at $w_i$ modulo two. Take a local
vector inducing $\la$, and a second one obtained by multiplying
only at $w_i$ by a nonsquare unit. It induces $\la+\omega$.
By Lemma~\ref{prime} realize them by generators $\pi_0,\pi_1$
at two new primes $\ell_0,\ell_1$, and replace $h$ by
$h\pi_0\pi_1$. Within $\Sigma'$ the only change is the stated
unit twist at $w_i$. Here the two new-prime functionals are $\la$ and $\la+\omega$.
The conditions $\la(r_j)=\la(\al_j)=0$ for $j=0,1$ are explicitly
included in the vanishing list above, while
$\omega(r_j)=\omega(\al_j)=0$ follows from the prescribed even
valuations at $w_i$. Thus both coordinates of each $\ga_j$ are
squares at $\ell_0$ and $\ell_1$, so these classes belong to the
new local Kummer images there. At $w_i$ the two images have the
same even-valuation line, which contains the local classes of
$\ga_0,\ga_1$. All other conditions are unchanged.

At each new prime the old and new local images meet trivially:
the old image is the full even-valuation subspace, whereas the
new torsion images have independent valuation vectors and span
the new image. For both curves $\dim I'\gs2$ by the new torsion
classes at $\ell_0$. At this prime record the old unit characters as bits.
For curve $i$ the columns $T_{i,0},T_i^*$ are respectively
\[
 (0,1),(1,\da)\quad\t{or}\quad
 (\eta,1),(1+\eta,1)
\]
in the two rows of the table, by \eqref{tors}. For the other
curve use its corresponding row with bit zero. Thus $\dim I\gs2$
for both curves. For the other curve the bound in \eqref{dim}
is four and its dimension is unchanged.

For curve $i$ the bound is five, including the contribution at
$w_i$. If the image of $(R,T)$ were in the span of the two
torsion images, its zero image at $w_i$ would force its image
at $\ell_0$ to be a multiple of the second column. The last
condition in the table excludes this. Thus $\dim I\gs3$,
so equality holds and $\dim I'=2$. The dimension decreases by
one. Repetition terminates, since the Selmer groups are finite
and the three independent classes on each side are preserved.
\end{proof}

For both curves in \eqref{goal} the Kummer exact sequence gives
\begin{equation}\label{eqrank}
 \rk E_i(h)(K)+\dim_{\F_2}\Sha(E_i(h)/K)[2]=1 .
\end{equation}
In fact, for each of these curves, precisely one of the following
alternatives holds:
\begin{equation}\label{rankdichotomy}
 \begin{array}{c|c|c}
 &\rk E_i(h)(K)&\Sha(E_i(h)/K)[2^\infty]\\ \hline
 {\rm (a)}&1&0\\
 {\rm (b)}&0&\Q_2/\Z_2 .
 \end{array}
\end{equation}
Here the last entry denotes an isomorphism type. Indeed, if the
rank is zero, \eqref{eqrank} gives a unique nonzero element killed
by two. Each subgroup killed by $2^n$ is finite by induction on
$n$, using multiplication by two, and is cyclic by the structure
theorem for finite abelian groups. A finite nonzero cyclic
$2$-primary Tate--Shafarevich group is impossible: the
Cassels--Tate pairing on the finite $2$-primary group would be
perfect and alternating (the principal polarization of an
elliptic curve comes from the rational origin) \cite{PS}.
In the infinite case the nested cyclic groups have unbounded
order, and their union is isomorphic to $\Q_2/\Z_2$. If the rank
is one then there is no element of order two, hence no nonzero
element of $2$-power order. In particular the $2^\infty$-Selmer
corank is exactly one in both alternatives, by the
$2^\infty$-Kummer sequence.

\begin{remark}\label{prufer-obstruction}
The dichotomy \eqref{rankdichotomy} applies to the curves
produced by simultaneous descent, but does not by itself select
alternative~(a). Under this dichotomy, finiteness of the
$2$-primary Tate--Shafarevich group of either curve is equivalent
to excluding alternative~(b) for that curve. The local conditions
proving $\dim_{\F_2}\Sel_2=3$ alone do not exclude it.

The alternating Cassels--Tate pairing does not rule out
$\Q_2/\Z_2$: its divisible subgroup lies in the radical of
the pairing. The argument using a perfect alternating pairing
rules out a finite, nonzero, cyclic $2$-primary
Tate--Shafarevich group, not a divisible Pr\"ufer group.
\end{remark}

\begin{remark}\label{fourdescent-limit}
In alternative~(b), the nonzero class
$\delta\in\Sha(E/K)[2]$ admits a class
$\beta\in\Sha(E/K)[4]$ with $2\beta=\delta$.
Such a lift is compatible with local solubility of the associated
$4$-covering and does not imply the existence of a non-torsion
$K$-point.

For example, assume additionally that $E(K)[4]=E(K)[2]$.
In alternative~(a), $\#(E(K)/4E(K))=16$ and
$\Sha(E/K)[4]=0$. In alternative~(b),
$\#(E(K)/4E(K))=4$ and $\#\Sha(E/K)[4]=4$.
In either case the $4$-Kummer exact sequence gives
$\#\Sel_4(E/K)=16$. Thus even the order of the $4$-Selmer
group does not distinguish the alternatives; a rank argument,
a suitable global finiteness theorem, or a determination of the
relevant global Kummer image is still required.
\end{remark}

If both ranks are positive, the extra classes therefore come
from points.
By Lemma~\ref{bridge} there are $u,v$ with
\begin{equation}\label{getpoints}
 \begin{gathered}
 A=a_0+f_0u^2,\qquad B=a_1+f_1v^2,\\
 A(A-1)\sim\ep_0 h,\qquad B(B-1)\sim\ep_1 h.
 \end{gathered}
\end{equation}

\section{The explicit polynomial over the rationals}\label{Qsection}
\setcounter{equation}{0}

We first specify the external input used over $\Q$. The theorem
of OpenAI \cite[Theorem~1.1]{OAI2} asserts that for an elliptic
curve $E/\Q$ with a nonzero rational point of order two and
$2^\infty$-Selmer corank at most one, the analytic and algebraic
ranks equal that corank and $\Sha(E/\Q)$ is finite.
In our application $E$ has full rational two-torsion and
$\dim\Sel_2(E/\Q)=3$. By \eqref{rankdichotomy} its
$2^\infty$-Selmer corank is exactly one, so the cited theorem
applies without any further condition on the reduction at two.
The theorem excludes alternative (b), and hence the rank is one.

This is the only point in our constructions where we use the
pointwise $2$-converse preprint, and we use it only over $\Q$.
More precisely, for the rational assertions it suffices to know
that the curves produced by the simultaneous descent have finite
$2$-primary Tate--Shafarevich groups. The argument in the present
paper does not independently establish that finiteness over $\Q$;
it uses the cited preprint. Over function fields of odd
characteristic we exclude alternative (b) by the different argument
in Proposition~\ref{rank}, and in characteristic two we do not
use elliptic curves for the three-unknown construction.

\begin{proof}[Proof of Theorem~\ref{rational}]
The highest term of $P$ involving $u^4v^4$ is nonzero, and the
six other factors are quadratic. This gives the stated degree.

\smallskip\noindent
{\it The six local factors.}
The equation $L_q=0$ is soluble over $\Q$ precisely when $q$
is a denominator prime of $x$. For $q=2$, the positive number
$7+8x^2$ is congruent to $7$ modulo $8$ if $x$ is $2$-integral,
to $1$ if $v_2(x)=-1$, and has odd valuation if $v_2(x)\ls-2$.
Use Legendre's theorem as in Corollary~\ref{mixed}.

For odd $q$ write $l=l_q$. Then $-l$ is a nonsquare modulo $q$.
The form $lu^2+q(v^2+lw^2)$ cannot represent a unit congruent to
$-1$ at $q$, since the nonzero values of the unramified norm
$v^2+lw^2$ have even valuation. If $v_q(x)<0$, the number
$y=q-1+qx^2$ has negative odd valuation, so $y/q$ is such a
norm locally. The symbol $(-l,-q)$ is negative at $q$ and at
infinity and positive at every other odd prime, hence positive
at $2$. At every finite place other than $q$, the form is
therefore isotropic, since $-q$ and $l$ are norms. Now $y>0$,
so Hasse--Minkowski proves the assertion.

\smallskip\noindent
{\it The obstruction for integers.}
Suppose henceforth that $x$ is integral at $\Sc$. Put
\[
 a_0=95/48-6M^2x^2,\quad a_1=-7,\quad f_0=6,\quad f_1=114 .
\]
The equation $P=0$ reads
\begin{equation}\label{surface}
 w^2=A(A-1)B(1-B).
\end{equation}
We claim that on a rational solution
\begin{equation}\label{forcesign}
 (A,B)_3=-1,\quad (A,B)_\infty=1,\quad
 (A,B)_q=1\quad(q\ne3,\ v_q(x)\gs0).
\end{equation}
At $3$, $3a_0\eq2\pmod3$. If $v_3(u)=-1$, then
$3A\eq2+2(3u)^2\eq1\pmod3$. Comparing valuations in the
other cases shows that $v_3(A)$ is always negative odd.
Also $B\eq2\pmod3$ or $v_3(B)<0$. This excludes all four
rational zeros of the factors on the right of \eqref{surface}.
As $A(A-1)$ is a square locally, $B$ cannot have a pole there,
since $-1$ is nonsquare. This proves the first assertion.

At $2$ we have $v_2(a_0)=-4$ and $v_2(6u^2)$ is odd if finite.
Thus $v_2(A)\ls-4$ and $A(A-1)$ is a square. If $v_2(v)\ls-2$,
then $B(1-B)\sim-1$. If $v_2(v)=-1$, then
$2B\eq3\pmod8$ and $4B(1-B)\eq5\pmod8$. If $v_2(v)=0$,
then $v_2(1-B)=1$. All three possibilities are excluded,
so $B\eq1\pmod8$ is a square.

At an odd $q\ne3$ where $x$ is integral, if $v_q(A)$ is
positive odd, then $v_q(A(A-1))$ is odd. By \eqref{surface}
the valuation of $B(1-B)$ is odd as well. This forces either
$B\eq1\pmod q$ or $v_q(B)>0$.
In the latter case $-AB$ is a square. Both give symbol $1$,
and the same argument applies on interchanging $A,B$.
Negative valuations of $A$ are even. Only at $19$ can $B$ have
negative odd valuation. Then $A(A-1)\sim-1$. For $v_{19}(A)\ls0$, the term $6u^2$ dominates $a_0$
(which has valuation one), and $A\sim6\sim1$ since
$6\eq5^2\pmod{19}$. If $v_{19}(A)>0$, then $A-1\sim-1$,
so the equality $A(A-1)\sim-1$ again gives $A\sim1$.
Finally $A,B$ cannot both be negative over $\R$.
This proves \eqref{forcesign}, and reciprocity excludes integers.

\smallskip\noindent
{\it Local choices for a noninteger.}
Fix a denominator prime $p\notin\Sc$. We use case I with
$H_\nu=1$ at all places and $w_0=5,w_1=7$.
Notice that
\[
 v_5(a_0)=v_{47}(c_0)=v_7(a_1)=1\ \ \t{and}\ \ a_0\eq3\pmod7.
\]
The six classes are independent modulo $-1$. Use $5,47,7$ to
remove $a_0,c_0,a_1$ respectively, and then $19,3,2$ to remove
$114,6,8$. The required unit conditions at the two places follow
as well.

For each prime $q\gs29$ take $B,1-B$ both nonsquare units.
Indeed, on expanding $(1-\chi(B))(1-\chi(1-B))/4$ over $\F_q$
with $\chi(0)=0$, the two quadratic sums have absolute value
one and the quartic sum is bounded by $3\sqrt q$ by the Weil
bound \cite[Theorem~5.41]{LidlNiederreiter}. The two quadratics
are squarefree and coprime. Removing zeros leaves at least
$(q-10-3\sqrt q)/4>0$ choices. For smaller odd primes take
nonzero lifts of the entries in the row labelled $v\bmod q$.
\[
\begin{array}{c|rrrrrrrr}
 q&3&5&7&11&13&17&19&23\\ \hline
 v\bmod q&0&0&3&4&0&2&0&3\\
 B\bmod q&2&3&4&2&6&7&12&7\\
 (1-B)\bmod q&2&3&4&10&8&11&8&17
\end{array}
\]
Both entries are nonsquares except at $7$, where both are squares.
At $2$ take $v=2$, giving $B=449,\ 1-B=-64\cdot7$, both
squares. Over $\R$ take $B=1/2$.

At finite places other than $p$ give $u$ sufficiently negative
valuation that $A\sim6$ and $A(A-1)\sim1$. At the real place
take $u$ large. At $p$ put $m=-v_p(x)$ and $u=Mx+p^{m-1}$.
Then
\[
 A=95/48+12Mx p^{m-1}+6p^{2m-2}\ \ \t{and}\ \ v_p(A)=-1.
\]
Hence $A(A-1)\sim1$ and $(A,B)$ is negative exactly at $3,p$.
Choose $\Sigma$ containing these places and all places required
in Section~\ref{desc}. All the hypotheses of
Proposition~\ref{sim} hold. By the rank argument at the start
of this section we obtain \eqref{getpoints}, which gives
\eqref{surface}. This completes the proof.
\end{proof}

\section{A rank-one criterion over function fields}\label{height}
\setcounter{equation}{0}

Let $K$ be a global function field of odd characteristic with
full constant field $k=\F_Q$. For a place $v$ of split
multiplicative reduction of type $I_{N_v}$ put
\[
 m_v=v_2(N_v)-v_2(\deg v)\ \ \t{and}\ \ \deg v=[\kappa_v:k],
\]
where $v_2$ on integers is the ordinary $2$-adic valuation.

\begin{proposition}\label{rank}
Let $E[2](K)\cong(\Z/2\Z)^2$. Suppose that the Kummer image
of $E[2](K)$ has dimension two and $\dim\Sel_2(E/K)=3$.
Suppose $m_v$ has a unique maximum $m_*>2$ at $v_*$. If some
Selmer class has a coordinate of odd valuation at $v_*$ in full
two-descent, then $\rk E(K)=1$.
\end{proposition}

\begin{proof}
Write $X\to B$ for the relatively minimal regular elliptic
surface with zero section $O$, and $\ov X=X\times_k\ov k$.
The $j$-invariant is nonconstant. In
$U=H^2_{\rm et}(\ov X,\Q_2(1))$ let $N$ be spanned by $O$,
a geometric fibre, and the components of geometric fibres not
meeting $O$. The first two classes form a block of determinant
$-1$ and the other blocks are negative definite root lattices.
By Poincar\'e duality the cup product followed by trace is
nondegenerate on $U$, and the indicated intersection blocks
show that its restriction to $N$ is nondegenerate. Thus
$U=N\perp W$ for $W=N^\perp$. Geometric Frobenius $F$ is an isometry preserving both
summands and has finite order on $N$. Put $d=\dim N^F$.

By Ulmer \cite[Lecture 3, (5.2), (6.4) and Theorem~7.1]{Ulm},
we have
\begin{align}
 \rk\Pic(X)&=d+\rk E(K),\label{pic}\\
 \ord_{s=1}L(E/K,s)&=\operatorname{mult}_{1}(F\mid W),\label{analytic}\\
 \Br(X)[2^\infty]&\cong\Sha(E/K)[2^\infty].\label{bs}
\end{align}
Here $d$ equals two plus the total number of Frobenius orbits of
the nonidentity components. Formula \eqref{pic} uses the finiteness
of $\Pic^0(X)(k)$. In \eqref{analytic} the multiplicity is algebraic.
The pole order of $\zeta(X,s)$ at $1$ is the multiplicity on $U$
and one subtracts $d$. We do not assume semisimplicity. The map
in \eqref{bs} is restriction to the generic fibre followed by the
Hochschild--Serre edge map. Restriction along $O$ gives zero,
since $\Br(B)=0$.

\smallskip\noindent
{\it Lifting the extra class.}
By the Kummer sequence it suffices to rule out rank zero.
Suppose then that $\dim\Sha(E/K)[2]=1$ and $\rk E(K)=0$.
The argument for \eqref{rankdichotomy}, which uses only full
rational two-torsion and the given Selmer dimension, shows that
$\Sha(E/K)[2^\infty]\cong\Q_2/\Z_2$.
Choose elements $\xi_n$ of order $2^n$ with $2\xi_{n+1}=\xi_n$.

By \eqref{bs} and the Kummer exact sequences
\[
 0\longrightarrow\Pic(X)/2^n\longrightarrow H^2(X,\mu_{2^n})
    \longrightarrow\Br(X)[2^n]\longrightarrow0,
\]
there are compatible lifts $a_n$ of the $\xi_n$. The transition
maps are reduction on the Picard quotients and multiplication
by two on the Brauer groups. The sets of lifts are nonempty and
finite (the Picard group has finite torsion and finite rank);
one obtains compatible choices to any finite level by starting
at its top. Compactness gives the result. The geometric degrees
of the restrictions to the generic fibre form a compatible
system in $\Z/2^n\Z$. Subtract these multiples of the class of
$O$, which has degree one, to make all the degrees zero.
Restriction and inverse limit give $a\in H^2(\ov X,\Z_2(1))^F$.

We claim that $\dim W^F\ls1$. Since $k$ has $2$-cohomological
dimension one, $H^2(X,\mu_{2^n})$ surjects onto
$H^2(\ov X,\mu_{2^n})^F$. Inverse limits preserve this
surjectivity for finite groups. The exact sequences just used,
\eqref{pic} and the assumed rank zero give rank $d+1$ for
the inverse limit on the left, and $N^F$ accounts for $d$
dimensions on the right.

\smallskip\noindent
{\it The component met locally.}
For $L=K$ or $K_v$ there is a natural isomorphism
\[
 \f{\ker(H^2(E_L,\mu_2)\xrightarrow{\deg}\Z/2\Z)}
 {H^2(L,\mu_2)}\cong H^1(L,E[2]).
\]
Indeed the $(1,1)$ term of Hochschild--Serre has no incoming
differential, and $H^3(L,\mu_2)=0$. The base summand is split
by $O$. Naturality for $\mu_2\hookrightarrow\mathbb G_m$ identifies
the map to $H^1(L,E)$ with the edge map on the Brauer class.
The Chern class of $[P]-[O]$ maps to the Kummer class of $P$,
as is seen by choosing a square root of the line bundle and taking
the differences $\gamma(P/2)-P/2$.

Thus $a_1$ gives a Selmer lift of $\xi_1$. Indeed its Brauer
class on $E_{K_v}$ is zero, by local triviality and its value at
$O$. Consequently $a_1$ on that curve is the Chern class of a
divisor $[P_v]-[O]$ with $P_v\in E(K_v)$.
At $v_*$ put $m=N_{v_*}$. In the geometric component group
$\Z/m$ the points of order two have indices $0$ or $m/2$, both
even. Let $L^{\rm nr}$ denote the maximal unramified extension of
$L=K_{v_*}$. For a split Tate curve of type $I_m$ the component
group over $L^{\rm nr}$ is $\Z/m\Z$. Multiplication by two is
surjective on the identity component over $L^{\rm nr}$: it is
surjective on the multiplicative group of the algebraically
closed residue field and on the formal group, since the residue
characteristic is odd. Consequently a point is divisible by two
over $L^{\rm nr}$ if and only if its component index is even.
Every unit of $L^{\rm nr}$ is a square, so under full two-descent
the restriction of the Kummer class to $L^{\rm nr}$ vanishes
exactly when both coordinate valuations are even. This proves
the asserted equivalence between an odd component index and an
odd valuation in at least one Kummer coordinate. The class in the hypothesis cannot
come from $E[2](K)$. Under the rank-zero assumption the latter
image equals that of $E(K)/2E(K)$. The class of $a_1$ differs
from the specified class by such an image, so $P_{v_*}$ meets
a component of odd index $j_*$.

\smallskip\noindent
{\it The intersection number.}
Write $a^\perp$ for the projection of $a$ to $W$. For one
geometric fibre over $v$, let $-D_v$ be the intersection matrix
of the nonidentity components and $y_v$ the vector of their
intersections with $a$. Orthogonal projection gives
\begin{equation}\label{frac}
 (a^\perp)^2\eq
 \sum_v(\deg v)y_v^{\rm t}D_v^{-1}y_v\pmod{\Z_2},
\end{equation}
summing over reducible fibres. Indeed $a^2$ and the contribution
of the block of $O$ and a fibre are integral, and conjugate
geometric fibres give equal terms. At additive reduction the
nonempty root lattices have determinant at most four. For $I_m$
number the components cyclically starting at $O$. The inverse
Cartan matrix of type $A_{m-1}$ gives
\[
 (D^{-1})_{ij}=\min(i,j)-\f{ij}m\ \ \t{and}\ \ 
 y^{\rm t}D^{-1}y\eq-\f{(\sum_j j y_j)^2}{m}\pmod{\Z_2}
\]
(cf. \cite[Table~4]{SS}). At nonsplit multiplicative reduction
the local Frobenius reverses the numbering, so
$2\sum_j j y_j\in m\Z_2$ and the denominator has at most one
factor of two.

We justify carefully that $\sum_j j y_j$ is odd at $v_*$.
Base change to the completed strict henselization at this place.
On the generic fibre $a_1$ equals the Chern class of the local
section difference $[P_{v_*}]-[O]$. On the regular model their
difference is a sum of component classes modulo two, by localization
and purity. More explicitly, one first removes the crossing points,
which have codimension two and contribute no cohomology with
supports in degrees two or three. One then applies codimension-one
purity to the disjoint smooth divisors. All multiplicities are one
and the whole fibre is principal, so the identity component can
be eliminated. Pairing with the remaining components gives
\[
 y_{v_*}\eq \mathrm e_{j_*}
       \pmod{D_{v_*}\Z_2^{m-1}+2\Z_2^{m-1}},
\]
where $\mathrm e_{j_*}$ is a coordinate vector. Since
$(1,\ldots,m-1)D_{v_*}=(0,\ldots,0,m)$ and $m$ is even, the
claimed parity follows.

Thus the term at $v_*$ in \eqref{frac} has valuation exactly
$-m_*$ and every other term has larger valuation. In particular
$(a^\perp)^2\ne0$. We have shown that $W^F$ is a nondegenerate
line. Its orthogonal complement in $W$ is $F$-stable with no
fixed vector. Therefore the algebraic multiplicity in
\eqref{analytic} is one. The curve is nonisotrivial and has a
place of split multiplicative reduction, namely $v_*$; in
particular the rank-one theorem of Qiu
\cite[Theorem~1.2.2]{Qiu} applies. The rank is one, a contradiction.
\end{proof}

\section{Parameters over global fields of characteristic different from two}
\label{params}
\setcounter{equation}{0}

Let $S$ be finite. We give the construction for number fields and
function fields together. In the function field case with $S$
empty the constant field $\F_Q$ is defined by $x^Q=x$, so its
complement needs only $(x^Q-x)u=1$. Assume $S\ne\varnothing$
in that case.

In case II we take
\begin{equation}\label{setup}
 \begin{aligned}
 a_0=-kfP(x)^2,\ f_0=f,\ \ep_0=-k,\
 a_1=b,\ f_1=g,\ \ep_1=1 .
 \end{aligned}
\end{equation}
Here $P$ is linear and $\kappa_0\sim k$. Write $c=1-b$.
Our main equation is
\begin{equation}\label{mainpoly}
 \begin{gathered}
 A=f(u^2-kP(x)^2),\ B=b+gv^2,\
 w^2=-kA(A-1)B(B-1).
 \end{gathered}
\end{equation}
The norm in $A$ gives $(A,k)_\nu=(f,k)_\nu$ whenever $A\ne0$.
We use $\nu$ for a place when $v$ denotes an unknown.

Call an odd finite place large if its residue field has more
than $100$ elements. At such a place if $g$ is a unit and $b,c$
are units, the two nonzero residue characters of $B,B-1$ may
be specified arbitrarily, as in Section~\ref{Qsection}. If $b$
or $c$ vanishes modulo the place, take $v$ a unit. One character
is fixed and the other is arbitrary, by the quadratic character
sum for a squarefree quadratic. The same estimates apply to $A$
with $a_0,f$ in place of $b,g$.

\subsection{The constants}
Let $D$ consist of $S$ and the finite places which are not large.
Choose three disjoint pairs $q_j,r_j$ outside $D$ with $-1$ a
square, for $1\ls j\ls3$. In the function field case take even
degrees, and choose in addition three distinct places $z_{0,j}$
of odd degree outside $D$. All new places are chosen away from
the preceding ones. In the number field case we may require a
given finite set $J\se K$ to be integral at all $q_j$.

Choose $k^{(1)},k^{(2)}$ by approximation and put
$k^{(3)}=k^{(1)}k^{(2)}$. Require $k^{(j)}$ to be a nonsquare
unit at $q_j$ and to have valuation one at $r_j$ and also
at $z_{0,j}$ when present. For $j=3$ take the first factor
close to $1$ there. At $D$ give the first two factors valuation
one and require their product to be in the class of $-1$,
using a uniformizer and its negative. Fix one triple of data,
writing $k,q,r,z_0$ and dropping $z_0$ in the number field case.
At any odd place where all three $k^{(j)}$ are units at least
one is a square.

Choose a large $w_0$ where $-1,k$ are square units, by Chebotarev.
Choose $f$ such that
\begin{equation}\label{fchoice}
 (f,-k)_\nu=-1\iff \nu=q,r,\quad
 q(f)=w_0(f)=1,\quad r(f)=0 .
\end{equation}
At $z_0$ require $z_0(f)=1,\ f\sim k$. At $D$ choose $f$ a
square unit for the first two choices of $k$, and of valuation one
for the third. Thus $\nu(kf)$ is odd on $D$.
For existence, the quaternion ramified exactly at $q,r$ splits
over $K(\sqrt{-k})$, so has a presentation $(-k,f_*)$.
At $q$ the extension is unramified quadratic, at $r$ a nonsquare
unit pairs negatively with $-k$, and at $w_0$ the extension
splits. At $z_0$ use $(k,-k)=1$. For the third choice $-k$ is a
square at $D$. The ratio of each desired local value to $f_*$ is therefore a
local norm. By weak approximation a single global norm effects
all the adjustments.

For function fields choose a large place $z_1$ of degree $2$
modulo $4$ where $k,f$ are square units. The intersection of
$K(\sqrt k,\sqrt f)$ with the quartic constant extension has
degree at most two, so Chebotarev applies. In number fields
omit every condition concerning $z_0,z_1$ or the place $s_*$
introduced below.

Take $T_0$ as in Lemma~\ref{prime} containing $D,q,r,w_0,z_0,z_1$
and the supports of $k,f$. By that lemma choose $g$ with divisor
one new place $w_g$ off $T_0$, subject to
\[
 \begin{aligned}
 g&\sim1\ \t{at }q,\quad g\sim\t{a nonsquare unit at }r,\\
 z_1(g)&\eq1\pmod2,\quad
 g\sim-k\ \t{on }T_0\sm\{q,r,z_1\}.
 \end{aligned}
\]
Here $g$ may be rescaled by a local square when choosing $v$.
At $w_g$, clearly
\begin{equation}\label{wg}
 -1,f\ \t{are square units}\ \t{and} \  k\ \t{is a nonsquare unit}.
\end{equation}
Indeed, the product of $(-1,g)$ on $T_0$ is that of $(-1,-k)$
there, hence one. The symbols $(f,g)$ there are all positive,
and $(k,g)$ is negative only at $r$. Use reciprocity in each case.
Take three further large places $w_1,w_b,w_c$ and, in function
fields, $s_*$, where $-1,k,f,g$ are square units, off
$T_0\cup\{w_g\}$.

We impose three sets of local conditions on $b$.
\begin{compactitem}
\item $q(c)=r(c)=1$, $c\sim k$ at $r$, and $z_1(b)=64$.
\item At every finite $\nu\in T_0\sm\{q,r,z_1\}$ take
$\nu(c)=6\nu(2)+7$ for even $\nu(g)$ and $6\nu(2)+8$ otherwise.
At $z_0$ take $-c$ square. Require $b>0$ at real places.
\item At $w_g$ take $b,b-1$ units with $b\sim1,\ b-1\sim-k$.
Require $w_1(b)=w_b(c)=1$ and $w_c(b)=w_c(c)=0$.
\end{compactitem}
In number fields take an algebraic integer by the Chinese remainder
theorem and add a sufficiently large positive rational integer
preserving the congruences. In function fields prescribe a single
pole of sufficiently large order $n\eq2\pmod4$ at $s_*$, with
nonsquare leading coefficient. Riemann--Roch gives simultaneous
surjectivity for this coefficient and the finitely many local jets.
Let $D_b$ consist of the remaining zeros of $b,c$.

\subsection{The linear polynomial}
For function fields take two versions indexed by $j=6,7$. For
number fields a single version suffices. Take $P(x)=d+Lx$,
$L\ne0$, imposing the following conditions whenever $x$ is
integral at the indicated place.
\[
\begin{array}{c|l}
 \t{place}&\t{condition}\\ \hline
 q&q(P)<0\\
 w_0,w_g&\nu(P)=-1\\
 z_0&z_0(P)=2^{j-1}-1\\
 z_1&z_1(P)=1\\
 w_c&w_c(P)=0,\quad w_c(c_0)=1\\
 w_1,w_b,s_*,\ D_b&\nu(a_0)=\nu(c_0)=0\\
 \t{other finite }\nu\in T_0\sm D
 &\nu(a_0)\in\{0,1\},\quad\nu(c_0)=0 .
\end{array}
\]
In the last row first prescribe $\nu(P)$ according to the parity
of $\nu(kf)$, then avoid at most two nonzero residues. At $w_c$
perturb a square root of $-1/(kf)$ by an element of valuation
one. Choose $L$ integral off $q$ and sufficiently small at the
other indicated places. Take $d$ satisfying the open conditions
there, integral off the table and with $q(d)<\min(0,q(L))$.
For function fields use Riemann--Roch allowing a large pole at
$q$. For number fields apply the Chinese remainder theorem to a
fractional ideal, prescribing also the leading term at $q$.

We take one finite exceptional set for all the polynomials,
so that at the end we can multiply their local factors just once.
Let $T$ contain all the finite places used
for all versions and the supports of $k,f,g,b,c,d,L$, as well as
$S$. For each $\nu\in T\sm S$ take a polynomial for $\nu(x)<0$
by Lemma~\ref{balls}. In the sequel suppose $x$ integral on
$T\sm S$. Then $P(x)\ne0$ by the condition at $q$, and
$\nu(a_0)$ is odd throughout $D$, even at the places in $S$.

\section{The local computations}\label{locals}
\setcounter{equation}{0}

\begin{lemma}\label{sound}
With these integrality assumptions all four factors on the right
of \eqref{mainpoly} are nonzero for $u,v\in K$. On a solution,
$(A,B)_q=-1$, and $(A,B)_\nu=1$ at every other place except
possibly poles of $x$ outside $T$.
\end{lemma}
\begin{proof}
At $q$ we have
$q(A)=1+2\min(q(u),q(P))<0$, since $k$ is a nonsquare unit.
At $r$, $-b/g$ is nonsquare, so $B\ne0$. At $q$ the two terms
of $B-1=gv^2-c$ have different valuation parities, so $B\ne1$.

At $q$, $A(A-1)\sim1$ and $B(B-1)\sim-k$ is a nonsquare unit
class. If $gv^2$ does not dominate $c$, then $q(B-1)=1$ and
$B$ is a unit, which is impossible. Thus $B-1\sim g\sim1$
and the symbol is negative. At $r$, unless $B$ is square,
$r(B)$ is even and $B-1\sim g$. From $B\sim-kgA(A-1)$ and
$(A,A(A-1))_r=1$ we obtain
\[
 (A,B)_r=(f,k)_r(A,-g)_r=-(-1)^{r(A)} .
\]
If $r(A)$ is even the left side is one and the right side minus
one. Thus $r(A)$ is odd and the symbol is positive.

At a finite $\nu\in T_0\sm\{q,r,z_1\}$ write $e=\nu(2)$.
If $\nu(gv^2)>2e$ then $B$ is square. Otherwise
$B-1\sim g\sim-k$ and $B\sim A(A-1)$. At a real place $-k>0$
implies $B>0$, and if $-k<0$ the two numbers cannot both be
negative. At $z_1$, $A$ is square when $z_1(A)\ls0$, by
$z_1(P)=1$. Otherwise $B$ cannot be a unit, since $z_1(b)=64$
and $z_1(g)$ is odd. If $B$ has a pole then $A\sim k$ is
square, and if $B$ has a zero then $AB\sim-k$, giving
$(A,B)=(A,k)=1$ there.

At $w_g$, $A$ has negative even valuation by \eqref{wg},
so $B(B-1)\sim-k$ is a nonsquare unit class. Hence $B$ has
no pole. Since $w_g(g)=1$ we have $B\eq b$ in the residue
field and $B$ is square.

At the remaining places under consideration $k,f,g$ are units
and $P$ is integral. Negative valuations of $A,B$ are even.
At $s_*$ this uses the nonsquare leading coefficient of $-b/g$,
excluding cancellation. If $A$ has positive odd valuation,
$B(B-1)$ has odd valuation. Thus $B$ is congruent to one, or
both $A,B$ vanish, in which case $AB\sim-k$ and
$(A,B)_\nu=(f,k)_\nu=1$. The same alternatives apply when $B$
has positive odd valuation. Two even valuations give symbol one.
\end{proof}

\subsection{The choice at a denominator place}
Suppose that $p\notin T$ is a pole of $x$, and choose the version
with $k$ square at $p$. Write $m=-p(x)$. In function fields
choose $j\in\{6,7\}$ so that
\begin{equation}\label{avoid}
 j+1\ne v_2(4m)-v_2(\deg p).
\end{equation}
For \eqref{setup} the six classes required in Section~\ref{desc}
are indeed independent modulo $-1$. For $f,g,k,b,c,c_0$ use
the valuations at $w_c,w_b,w_1,w_g,r,w_0$ in turn to eliminate
$c_0,c,b,g,k,f$. Then use $a_0\sim-kf$.

We will prescribe local nonzero $u,v$ and take $t_0=A,t_1=B$,
\begin{equation}\label{localclasses}
 H_\nu=[-kA(A-1)]=[B(B-1)].
\end{equation}
Usually we take $u$ with a sufficiently deep pole so that
$A\sim f$ and $A(A-1)\sim1$. At large places with $g$ a unit
and $b$ integral one can then take $B,B-1$ units with product
in the class of $-k$.

In function fields the following test will be used. Suppress
indices in \eqref{E}. If $\nu(a)<0$, interchange the last two
roots, replacing $(d,a)$ by $(da,1/a)$. If $a,1-a$ are units,
$j(E)$ is integral. If $\nu(a)=n>0$ or $\nu(1-a)=n>0$, then
$j(E)$ has a pole of order $2n$. For even $\nu(d)$ remove a
square to make $d$ a unit. The reduction is nodal of type
$I_{2n}$, split precisely when $-d$ or $d$, respectively, is a
square, by the tangent lines. For odd $\nu(d)$ make $\nu(d)=1$.
The valuation of $c_4$ is two, the equation is minimal and the
reduction is additive. These tests include characteristic three.

At $p$, the slope of $P$ is a unit and its constant term is
integral, so $p(P(x))=-m$. Take $u=\sqrt kP+z$ with
$p(z)=m-1$. In $A=fz(2\sqrt kP+z)$ the term $2\sqrt kP$ has
valuation $-m<m-1$, and $f$ is a unit; hence $p(A)=-1$.
Take $B$ a nonsquare unit and $B-1$ a unit in the class of
$-k/B$. This gives $(A,B)_p=-1$ and $H_p=[-k]$. In function
fields $d_0a_0\sim h$ and $-h\sim k$ at $p$, so curve zero
has split type $I_{4m}$.

At $z_0$ we have $z_0(a_0)=2^j$. Take $u$ a unit, so that
$A\sim f$, $z_0(A)=1$ and $-kA(A-1)\sim kf\sim1$. Take $v$
small, giving $B\sim1,\ B-1\sim-c\sim1$. Thus $-d_0$ is a
square and curve zero has $m_{z_0}=j+1$.

At $z_1$ take $z_1(gv^2)=1$, so $B\sim g$, $z_1(B)=1$ and
$H_{z_1}=[-g]$. Take $A=1+\eta$ with $z_1(\eta)=1$ and
$\eta\sim g/k$. This is possible since $(A-a_0)/f$ is square.
Then $-kA(A-1)\sim-g$ and $-d_1$ is square. Curve one has split
type $I_{128}$, giving $m_{z_1}=6$.

\subsection{The other places}
At the remaining finite places of $T_0$ use the usual $A$, except
at $w_0$. There take $u=\sqrt kP+z$ with $z$ a unit. Since
$A=fz(2\sqrt kP+z)$ can have any nonzero residue, take $A,A-1$
square units. At $q$ take $B$ a nonsquare unit, $B-1$ a square
unit. This is possible since $b\eq1$ and $g$ is square locally.
At $r$ take $v$ small so that $B\sim1,\ B-1\sim-c\sim-k$.
At every other finite place of $T_0$ except $z_0,z_1$ take
\[
 2\nu(2)<\nu(gv^2)<\nu(c)-2\nu(2).
\]
Then $B\sim1$ and $B-1\sim g\sim-k$. At real places take $|A|$
large, and $B>1$ for $g>0$ or $0<B<\min(b,1)$ for $g<0$.
Complex places impose no condition.

Use the usual $A$ at $w_g,w_1,w_b,w_c,s_*$. At $w_g$ take
$v$ small, and at $s_*$ take $B$ with a deep pole, since $-k$
is square. At the other three places take $B,B-1$ units by the
finite field calculation, both square at $w_1$. In particular
$H_\nu=[-k]$ at $w_0,w_1$, and $A,B$ have even valuations
there. The table for $P$ verifies the other conditions at these
places, including $\nu(f c_0)=0$ at $w_0$.

For the function field construction, all split multiplicative
places so far, except the designated ones for each curve, have
$m_\nu\ls2$ for curve zero or $m_\nu\ls4$ for curve one.
For the first assertion $\nu(a_0)$ is odd on $D$ and at $q,w_0$,
and equals $-2$ at $w_g$. The other values follow from the table.
For the second use the positive orders $1,7,8$ of $b,c$ away
from $z_1$ when they vanish, and the pole order $2$ modulo four
at $s_*$. At $p$ curve one has integral $j$.

At $D_b$ the numbers $a_0,c_0,f$ are units. Write $\chi$ for
the quadratic character of the residue field. If $\nu(b)>0$
choose $v$ a unit with $B,B-1$ units and $\chi(B-1)=-\chi(-1)$.
Then $B\sim g$ and $-d_1\sim-(B-1)$ is nonsquare. If $\nu(c)>0$
take instead $\chi(B)=-1$, so $B-1\sim g$ and $d_1\sim B$ is
nonsquare. In either case choose $A,A-1$ units with the
prescribed product class in \eqref{localclasses}.

At all remaining places $k,f,g,b,c$ are units. First take $A$
as follows and then choose $B,B-1$ units realizing any required
$H_\nu$. Note that $d_0\sim fA(A-1)$.
\begin{compactitem}
\item If $\nu(a_0)>0$, take $u$ a unit so that $A,A-1$ are units
and $\chi(A-1)=-\chi(-1)$. Then $A\sim f$ and $-d_0$ is
nonsquare.
\item If $\nu(c_0)>0$, take $u$ a unit with $A,A-1$ units and
$\chi(A)=-1$. Now $A-1\sim f$ and $d_0$ is nonsquare.
\item If $\nu(a_0)<0$ and $k$ is nonsquare, use the usual $A$.
Then $-d_0a_0\sim-h\sim k$ is nonsquare. If $k$ is square, we
may specify any unit $A$, since $kP^2+A/f$ is square.
Take $A,A-1$ units with $\chi(A(A-1))=-1$. Again $-d_0a_0$
is nonsquare.
\item If $a_0,c_0$ are units take the usual $A$.
\end{compactitem}
These prescriptions exclude further split multiplicative places.
At poles of $x$ outside $T$ other than $p$, the chosen $A$ has
even valuation and $B$ is a unit. By the local proof of
Lemma~\ref{sound} the only negative signs are at $q,p$.

\subsection{Conclusion of the construction}
Choose $\Sigma$ as in Section~\ref{desc}, including $T$ and all
poles of $x$. Conditions \eqref{data} now hold. Apply
Proposition~\ref{sim}. In function fields all possible multiplicative
places lie in the original $\Sigma$, since outside it $a_i,c_i$
are units. Only $w_0,w_1$ can change within $\Sigma$, and the
only possible multiplicative type there is $I_2$. By \eqref{avoid}
the unique largest $m_\nu$ for curve zero occurs at $p$ or $z_0$,
and for curve one it occurs at $z_1$. In both cases the first
coordinate of $\ga_i$ has odd valuation there. Proposition~\ref{rank}
applies to each curve. Over $\Q$ use Section~\ref{Qsection}.

Thus in both cases \eqref{getpoints} yields \eqref{mainpoly}.
Taking the product of the three main polynomials in number
fields, or the six in function fields, together with the local
factors for $T\sm S$, gives the required polynomial. For an
$S$-integer, none of the local factors vanishes and any main
solution would contradict Lemma~\ref{sound} by reciprocity.
Every other input is covered either by a local factor or by the
construction above. This proves the $S$-integer assertion of
Theorem~\ref{global}. Over a general number field the steps up
to and including \eqref{goal} still apply unconditionally.

\section{A sufficient condition for number fields}\label{nf}
\setcounter{equation}{0}

For a number field $K$ and an elliptic curve $E/K$ with full
rational two-torsion let $\mathcal B(E)$ be the set of prime
ideals having a totally positive generator $\pi\eq1\pmod{8\cO_K}$
for which the quadratic twist $E^\pi$ satisfies
\[
 \dim\Sel_2(E^\pi/K)=3\ \ \t{and}\ \ \rk E^\pi(K)=0.
\]
Each prime ideal is counted just once. Write $\ov\da$ for upper
natural density among prime ideals ordered by norm.

\begin{theorem}\label{primecond}
Suppose there is a finite set $J\se K$ such that
$\ov\da(\mathcal B(E))=0$ for every such $E$ with $j(E)\notin J$.
Then the conclusion of Theorem~\ref{global} holds for $K$.
\end{theorem}

\begin{proof}
Use the choice of $q_j$ in Section~\ref{params} for the given $J$.
Suppose a nonintegral input outside the local factors is missed.
In the construction preceding Lemma~\ref{edges} append a zero
functional of type $00$, indexed by $*$, and take $\rho_*$ trivial.
Choose its generator first, with $(\pi_*)=l_*$ a prime ideal in
the ordinary ring of integers, $\pi_*$ totally positive and
congruent to $1$ modulo $8$ and locally square at $\Sigma$.
This is possible using the principal ray class with all real
places and sufficiently high powers of the finite primes in
$\Sigma$. Lemma~\ref{edges} allows this first choice to be fixed.

After Proposition~\ref{sim}, $l_*(h)$ is odd and may be made one
by removing a global square. Both $r_i$ are units there. Write
$h_0=h/\pi_*$ and $F_i=E_i(h_0)$. We have $j(F_i)\notin J$,
since $q(a_0)$ is negative odd, $q(1-a_1)=1$, and
\[
 j(F_i)=2^8(1-a_i+a_i^2)^3/(a_i^2(1-a_i)^2)
\]
has a pole at $q$ for both curves.

Let $\Delta$ contain the original $\Sigma$, all auxiliary
primes except $l_*$, and the supports of $h_0,r_0,r_1$, with
$l_*\notin\Delta$. Take a modulus including all real places and
sufficiently high powers of the finite places in $\Delta$ so
that congruence to one implies local squareness there and
congruence to one modulo eight at the dyadic places.
For any prime $\ell$ off $\Delta$ in the ray class of $l_*$,
write $\ell/l_*=(\ta)$ with $\ta$ congruent to one for this
modulus. Then $\pi=\ta\pi_*$ generates $\ell$ and has the
required positivity and congruences.

For either curve the old and new candidate square classes for
each Selmer coordinate lie respectively in
\[
 V_\Delta\oplus\ang{\pi_*}\ \ \t{and}\ \ V_\Delta\oplus\ang{\pi}.
\]
Indeed, away from the indicated places the valuations are even,
and $\cO_{K,\Delta}$ is principal. Identify the two spaces by
fixing $V_\Delta$ and replacing $\pi_*$ by $\pi$. This preserves
all local data at $\Delta$. At $l_*$ and $\ell$ use the indicated
generators as uniformizers. For each $\Delta$-unit $b$, we have
\[
 (b,\pi_*)_{l_*}=\prod_{\nu\in\Delta}(b,\pi_*)_\nu
 =\prod_{\nu\in\Delta}(b,\pi)_\nu=(b,\pi)_\ell .
\]
Thus the identification preserves both valuation bits and unit
characters at the moving primes. The local images there are
generated by \eqref{tors}, which correspond under this
identification. Elsewhere the even valuation conditions are
automatic. Hence \eqref{goal} holds unchanged with $h=h_0\pi$,
simultaneously for both $i$.

If both twists had positive rank, \eqref{getpoints} would give
a solution. Consequently the union $\mathcal B(F_0)\cup
\mathcal B(F_1)$ contains all but finitely many primes in this
ray class, a set of positive natural density. This contradicts
the hypothesis. The extension to subrings is given in
Section~\ref{modules}.
\end{proof}

\begin{remark}
The implication from a missed input to the stated covering of a
ray class uses no rank conjecture. Every exceptional twist has
$\Sha[2^\infty]\cong\Q_2/\Z_2$ by \eqref{rankdichotomy}. We have not proved the density hypothesis
for arbitrary number fields.
\end{remark}

\begin{remark}\label{bl-limit}
Even if a strong Bombieri--Lang statement for varieties of
(log) general type is used as an external input, it does not
by itself rule out alternative~(b) of \eqref{rankdichotomy}.
A smooth projective geometrically integral $2^n$-covering of
an elliptic curve is a genus-one curve, hence has Kodaira
dimension zero; its local solubility need not yield a $K$-point.
Furthermore, the density hypothesis in Theorem~\ref{primecond}
concerns the ranks of a moving family of quadratic twists.
Deducing it from Bombieri--Lang would require an additional,
proved reduction to rational points on an appropriate fixed
variety, including control of exceptional loci and fibres.
No such implication is used in the present paper.
\end{remark}

\section{Two additive equations in characteristic two}\label{add}
\setcounter{equation}{0}

In this section and the next, $K$ is a global function field of
characteristic two. The two norm equations below will be used only
to prove the existence of a parameter. Their variables will not be
counted among the unknowns of the final polynomial.

Fix $\pi\in K\sm K^2$, put $\sigma=\pi+1$, and write $f'=df/d\pi$.
In particular $(f')'=0$. Over $K$ and each $K_v$ we have
\[
 f=f_0^2+\pi f_1^2\ \ \t{and}\ \  f'=f_1^2 .
\]
Indeed $\pi$ is a separating element, and remains nonsquare in
the completions, as is also shown in Lemma~\ref{lem:c2-fixed-slot} below.

\begin{lemma}\label{additive}
Let $s,d,e\in K^\times$ and assume that
\begin{equation}\label{det}
 d'(e\sigma)'+e'(d\pi)'\ne0.
\end{equation}
For $f,g\in K$ the Hasse principle holds for the system
\begin{equation}\label{addsystem}
 \begin{cases}
 X^2+sX+dT^2+d\pi W^2=f,\\
 U^2+U+eT^2+e\sigma W^2=g.
 \end{cases}
\end{equation}
\end{lemma}

\begin{proof}
Let $\mathbb A$ be the adele ring of $K$. Use the pairing with
values in $\F_2$ given by
\[
 (z,A)=\sum_v\Tr_{\kappa_v/\F_2}\operatorname{res}_v(z_vA_v\,d\pi).
\]
We recall the two facts about this pairing that we need. The
annihilator of the diagonal $K$ is $K$, and every $\F_2$-linear
functional on $K$ is given by an adele. Indeed, the Laurent
coefficient pairing and the trace pairing give local self-duality.
At all but finitely many places $d\pi$ has order zero and the
integral lattices are self-dual. This gives self-duality of the
restricted product. At those places differentiation with respect
to $\pi$ and the operation $A\mapsto\sqrt{A'}$ preserve integrality;
thus the adjoints used below also take adeles to adeles. The rational
differentials are precisely the adelic differentials annihilating
$K$, by the residue theorem and Riemann--Roch (adelic Serre duality,
cf. \cite{Stichtenoth}). Finally $K$ is discrete in $\mathbb A$.
A functional on $K$ extends by zero on a sufficiently small open
additive subgroup meeting $K$ trivially, and then by linear algebra
to the whole group.

Put $C(A)=\sqrt{A'}$, component by component. Then
$(z^2,A)=(z,C(A))$. In fact the term $z^2 A_0^2\,d\pi$ is exact,
and the residues of $h^2\pi\,d\pi$ are the squares of those of
$h\,d\pi$. The latter assertion follows from the Cartier identity
$\mathcal C(h^2\pi\,d\pi)=h\,d\pi$, or directly by taking Laurent
coefficients. The absolute trace is invariant under squaring.

Let $P$ denote the additive map on the left of \eqref{addsystem}.
Its adjoint maps $(A,B)$ to
\[
 \big(C(A)+sA,\ C(B)+B,\ C(dA+eB),\
                      C(d\pi A+e\sigma B)\big).
\]
Suppose that $(A,B)$ annihilates $P(K^4)$. The four entries of
this vector are then rational, say $r_1,r_2,r_3,r_4$. Squaring the
first two equations gives
\[
 A'=R=(r_1+sA)^2\ \ \t{and}\ \  B'=S=(r_2+B)^2.
\]
On squaring the last two, we get
\begin{equation}\label{adjoint}
 \begin{aligned}
 d'A+e'B&=r_3^2+dR+eS,\\
 (d\pi)'A+(e\sigma)'B&=r_4^2+d\pi R+e\sigma S.
 \end{aligned}
\end{equation}
Conversely, differentiating these last two equations and using
\eqref{det} gives $A'=R$ and $B'=S$. Thus \eqref{adjoint} alone
suffices over $K$ and over its completions.

This pair of quadrics in $A,B$ defines a finite \'etale scheme of
degree four. The matrix of the highest terms $A^2,B^2$ has
determinant $s^2de(\sigma+\pi)=s^2de\ne0$, so there is no point at
infinity. Now use B\'ezout's theorem and \eqref{det} for the Jacobian.
The scheme has a point over every $K_v$, hence over $K$. Indeed,
by Chebotarev every element of the finite permutation group on the
four geometric points fixes a point. A transitive action of degree
greater than one has a fixed-point-free element by the orbit-counting
formula. In the only remaining case without a singleton orbit the
orbits have sizes $2,2$. The elements having a fixed point
then form the union of the two index-two kernels of the actions
on these orbits, which cannot be the whole group.

Subtract the resulting rational pair from $(A,B)$. This preserves
its functional on $K^2$ and makes its adjoint zero everywhere.
If \eqref{addsystem} is locally soluble, the new pair annihilates
$(f,g)$ at each place by local adjointness. Thus every functional
on $K^2$ which vanishes on $P(K^4)$ annihilates $(f,g)$. Linear
algebra over $\F_2$ proves the assertion.
\end{proof}

\begin{lemma}\label{normpair}
Let $L_a,L_b$ be distinct quadratic fields defined over $K$ by
$Z^2+Z=a$ and $Z^2+Z=b$, respectively. Let $d,e\in K^\times$.
Consider the conditions
\begin{equation}\label{twonorm}
 d(t^2+\pi)\in\N_{L_a/K}(L_a^\times)\ \ \t{and}\ \ 
 e(t^2+\sigma)\in\N_{L_b/K}(L_b^\times).
\end{equation}
Suppose that at least one of $d$ and $e$ fails to be a global norm
from the corresponding field. If at every
place a common $t\in K_v$ satisfies both conditions with the
local norms, then some $t\in K$ satisfies \eqref{twonorm}.
\end{lemma}

\begin{proof}
Multiplying $d$ by a norm leaves the question unchanged. We may
thus assume \eqref{det}. Indeed its left side is
$d'(e+e')+de'$. If $e+e'=0$ we are done. Otherwise at most one
logarithmic derivative $d'/d$ is forbidden. Norms have at least
two different logarithmic derivatives. At a split place their
values are dense locally by weak approximation, and $z'/z$ is
continuous and nonconstant there.

Write $N_a(X,Y)=X^2+XY+aY^2$, and similarly for $N_b$. We seek
\begin{equation}\label{fixedratio}
 N_a(X,s)=d(T^2+\pi W^2)\ \ \t{and}\ \ 
 N_b(U,1)=e(T^2+\sigma W^2)
\end{equation}
with a suitably chosen $s\in K^\times$. Let $D$ contain all poles
of $a,b$, all zeros and poles of $d,e,\pi,\sigma$ and all ramified
places of the two extensions. At each $v\in D$ use a local $t$,
initially with $(T,W)=(t,1)$. Both nonzero norms have
representations with nonzero second coordinates, since the smooth
norm conics with local points have infinitely many local points.
Divide the four norm coordinates and $T,W$ by the second coordinate
of the second representation. This gives \eqref{fixedratio} for a
local $s_v\ne0$. Solubility persists for $s$ close to $s_v$ by
Hensel's lemma, using the derivatives $s_v,1$ in $X,U$.

We may approximate all $s_v$ by an $s\in K^\times$ whose zeros
outside $D$ split in $L_b$ and whose poles outside $D$ split in
$L_a$. Here are details of the approximation. Invert a place $o$
outside $D$ splitting in both fields. First approximate by $s_0$.
Take the ray class group of the ring regular off $o$ with modulus
supported on $D$ and exponents so large that both extensions occur
in the ray class field and multiplication by an element congruent
to $1$ preserves the approximations. This finite group has two
independent quadratic characters $\chi_a,\chi_b$. Every class
is $c_1c_2^{-1}$ with $c_1\in\ker\chi_b$, $c_2\in\ker\chi_a$.
Apply this to the class of the divisor of $s_0$ off $D\cup\{o\}$.
By Chebotarev choose distinct primes in these two classes.
Replace the divisor by their difference, multiplying $s_0$ by a
ray principal element. No degree is prescribed for the primes.

At all remaining places where $s$ is a unit the two equations
modulo the maximal ideal can be solved with $X=U=0$, since the
residue field is perfect and $de(\pi+\sigma)$ is a unit. Lift in
$X,U$. The following zero and pole arguments also apply at the
inverted place $o$, where both quadratic fields split and all
the original coefficients are integral, with $d,e,\pi,\sigma$
units. At a zero of $s$ put $(X,T,W)=s(X_1,T_1,W_1)$, divide
the first equation by $s^2$, and solve it modulo the maximal ideal
with $X_1=W_1=0$ and $T_1^2=\ov{a/d}$ in the residue field.
The second reduces to $N_b(U,1)=0$, which is soluble since this
place splits in $L_b$. Both derivatives in $X_1,U$ are one,
so the two equations lift. At a pole put $X=sX_1$ and divide
just the first equation by $s^2$. The resulting equations are
\[
 N_a(X_1,1)=(d/s^2)(T^2+\pi W^2)\ \ \t{and}\ \ 
 N_b(U,1)=e(T^2+\sigma W^2).
\]
Modulo the maximal ideal choose a root $X_1$ of $N_a(X_1,1)$
(using splitting in $L_a$), set $U=W=0$ and take
$T^2=b/e$ in the residue field. The derivatives in $X_1,U$
are both one, so Hensel's lemma gives the required lift.

Apply Lemma~\ref{additive} with $f=as^2$ and $g=b$ to get a
global solution of \eqref{fixedratio}. If $W=0$
and $T\ne0$, then both $d,e$ are norms, contrary to hypothesis. If
$W=T=0$, then $N_b(U,1)=0$, also impossible. Take $t=T/W$.
\end{proof}

\section{A three-unknown definition in characteristic two}\label{even}
\setcounter{equation}{0}
\subsection{Quaternion algebras and differentials}

For a field $F$ of characteristic $2$, set
\[
 \wp(F)=\{y^2+y:y\in F\}\ \ \t{and}\ \ 
 \operatorname{AS}_F(A)=F[U]/(U^2+U+A).
\]
The latter is a quadratic field when $A\notin\wp(F)$ and is
$F\times F$ otherwise. We write $[A,B)$ for the quaternion algebra with
generators
\[
 i^2+i=A,\qquad j^2=B,\qquad ij+ji=j.
\]
Addition of quaternion algebras below means addition of their Brauer
classes. We use the cyclic presentation and the quadratic embedding criterion
as in \cite{GilleSzamuely,Daans2024}.
Write $df$ for the differential of $f$, using continuous differentials
at a completion.
\begin{lemma}\label{lem:c2-fixed-slot}
If $\pi\in K\sm K^2$, then
$K=K^2\oplus\pi K^2$ and
$K_v=K_v^2\oplus\pi K_v^2$ for every $v\in V_K$.
Over any of these fields, every quaternion algebra has a presentation
$[A,\pi)$, and
\begin{equation}\label{eq:c2-splitting}
 [A,\pi)\text{ is split}
 \iff
 A=r^2+r+\pi s^2
 \quad\text{for some }r,s.
\end{equation}
\end{lemma}

\begin{proof}
Let $k$ be the full constant field of $K$. Since $k$ is perfect and
$\pi\notin K^2$, the element $\pi$ is separating, so $K/k(\pi)$ is finite
separable. Also $[K:K^2]=2$, which gives the first decomposition.

We check that $\pi$ remains nonsquare in every completion. Let $w$ be
the place of $k(\pi)$ below $v$. The extension
$K_v/k(\pi)_w$ is finite separable. At the infinite place of $k(\pi)$,
the valuation of $\pi$ is $-1$, so $\pi$ is nonsquare. At a finite
place corresponding to an irreducible $f\in k[T]$, one has
$w(f(\pi))=1$. If $\pi$ were a square in $k(\pi)_w$, then $f(\pi)$
would also be a square, since every coefficient of $f$ has a square
root in $k$. This is impossible. A separable algebraic extension
contains no new purely inseparable algebraic elements, so $\pi$ is
nonsquare in $K_v$. Since $[K_v:K_v^2]=2$, the second decomposition
follows.

For the fixed-slot assertion, work over a field $F$ with
$F=F^2\oplus\pi F^2$. Write
$B=P^2+\pi Q^2$. If $Q=0$ the symbol is split and can be written as $[0,\pi)$.
Suppose $Q\ne0$. For generators $i,j$ as above, put
\[
 j'=\frac{j+P}{Q}\ \ \t{and}\ \ 
 i'=i+\frac{P}{B}ij.
\]
Direct multiplication gives
\[
 j'^2=\pi,\qquad i'j'+j'i'=j',\qquad
 i'^2+i'=\frac{A\pi Q^2}{B}.
\]
The change of generators is invertible, so this gives a presentation
with second slot $\pi$. The split algebra is $[0,\pi)$.

Finally, if $A\in\wp(F)$, then \eqref{eq:c2-splitting} holds with $s=0$.
Otherwise, $[A,\pi)$ is split precisely when $\pi$ is a norm from
$\operatorname{AS}_F(A)$. Writing that norm as
\[
 \pi=x^2+xy+Ay^2
\]
gives $y\ne0$, since $\pi$ is nonsquare, and hence
$A=(x/y)^2+x/y+\pi/y^2$. Conversely, such an expression with
$s\ne0$ gives the displayed norm identity with $y=s^{-1}$ and
$x=r/s$. This proves \eqref{eq:c2-splitting}.
\end{proof}

\begin{lemma}\label{lem:c2-identity}
Let $F=F^2\oplus\pi F^2$, let $\eta\in F^\times$, and let $t\in F$.
Then
\begin{equation}\label{eq:c2-identity}
 \left[\frac{\eta t}{t^2+\pi},\pi\right)
 \cong
 \left[\frac{\eta^2}{\pi},t^2+\pi\right).
\end{equation}
\end{lemma}
\begin{proof}
In the algebra on the left of
\eqref{eq:c2-identity}, set
\[
 j'=j+t\ \ \t{and}\ \ 
 i'=i+\frac{t}{\pi}ij+\frac{\eta}{\pi}j.
\]
The defining relations give
\[
 j'^2=t^2+\pi,\qquad
 i'^2+i'=\frac{\eta^2}{\pi},\qquad
 i'j'+j'i'=j'.
\]
The change is invertible because
$(1+(t/\pi)j)^2=(t^2+\pi)/\pi\ne0$. This proves the identity.

\end{proof}

\subsection{The choice of coefficients}

We now vary $\pi$. For each new choice of $\pi\notin K^2$ we
use the preceding results with $\sigma=\pi+1$.
Let $L/K$ be a separable quadratic extension. Denote by $D(L)$
the set of nonsplit places, including the ramified ones. Fix an
inert place $v_1$ and distinct split places $v_0,v_2$. We use the
following consequence of class field theory.

\begin{lemma}\label{support}
Prescribe integer valuations at all places in
$D(L)\cup\{v_2\}$, zero with finitely many exceptions. At finitely
many of these places prescribe also nonzero leading coefficients
in given uniformizers. There is an element of $K^\times$ with
these data, provided in the everywhere unramified case that the
sum of the prescribed valuations at the inert places is even.
\end{lemma}
\begin{proof}
Invert $v_0$. Let $T$ consist of the places with a nonzero
prescribed valuation or a prescribed leading coefficient,
together with $v_2$ and all ramified places. First approximate at
$T$ by $h$. In the ray class group with modulus $\sum_{v\in T}v$,
consider the class of the divisor of $h$ off $T\cup\{v_0\}$.
There is a prime in that class split in $L$. Indeed if $L/K$
ramifies, it is wildly ramified and so is disjoint from this ray
class field, which is at most tamely ramified. If $L/K$ is
unramified, it occurs in the ray class field since $v_0$ splits,
and the class has trivial image in $\Gal(L/K)$ by reciprocity
and the parity hypothesis. Chebotarev applies in both cases.
Replace the divisor by this prime, multiplying $h$ by a ray
principal element. Its congruence to one at $T$ preserves the
leading coefficients.
\end{proof}

Write $L=\operatorname{AS}_K(a)$. At each ramified place $v$,
choose a local representative $a_v$ of $a$ modulo $\wp(K_v)$
of pole order $2k_v+1$. This is possible since an even leading
pole can be removed using the perfect residue field, and an
integral representative would give an unramified or split algebra.
We retain these representatives throughout the argument.

\begin{lemma}\label{differential}
There is a $\pi\in K\sm K^2$ having simple zeros at $v_1,v_2$
and all ramified places, with
\[
 \Tr_{\kappa_v/\F_2}(\ov{\pi a_v})=1
 \quad\text{at ramified }v\text{ with }k_v=0 .
\]
On $D(L)$ the function $\pi$ is integral and $d\pi$ has order
zero, with at most one exception. At this exception, if present,
the place is inert, $\pi$ has a simple pole and $d\pi$ has
order $-2$.
\end{lemma}
\begin{proof}
Start with $f\in K\sm K^2$. Every order of $df$ is even, as
is clear on differentiating Laurent series. Choose $h$ by
Lemma~\ref{support} with
\[
 v(h)=-v(df)/2\quad(v\in D(L)\cup\{v_2\}).
\]
If necessary for parity, subtract one from the prescription at
one further inert place different from $v_1$. At each ramified
place with $k_v=0$ prescribe also the leading coefficient of $h$
so that the coefficient of the linear term of $h^2f$ times the
leading coefficient of $a_v$ has absolute trace one. This is
possible since $d(h^2f)=h^2df$ and squaring is bijective on the
residue field.

Add a square $g^2$ to $h^2f$. Where the differential has order
zero the negative terms have even exponents, and at the possible
exception the same holds for all terms below exponent $-1$.
Cancel these terms, and cancel the constant terms at the required
zeros. Riemann--Roch gives such a $g$ with the finitely many
prescribed Laurent coefficients and no further poles except
possibly at $v_0$. Here one may prescribe the entire principal
part at every pole in $D(L)\cup\{v_2\}$ and allow an arbitrarily
large pole at $v_0$. The linear terms are unchanged. This proves
the lemma with $\pi=h^2f+g^2$.
\end{proof}

\subsection{Poles at nonsplit places}

\begin{theorem}\label{inert}
For each separable quadratic extension $L/K$ in characteristic
two, the set
\[
 \{x\in K:\ v(x)<0\ \t{for some }v\in D(L)\}
\]
is diophantine over $K$ with three unknowns by an absolutely
irreducible polynomial of total degree six.
\end{theorem}

\begin{proof}
Use the notation above, take $\pi$ as in Lemma~\ref{differential}
and put $\sigma=\pi+1$. Let $\delta_i$ be the quaternion class
ramified precisely at $v_0,v_i$ for $i=1,2$. Write
$\delta_1+\delta_2=[u,\pi)$ by Lemma~\ref{lem:c2-fixed-slot}.

Take $\eta_0,\eta_1\in K^\times$ as follows. At $v_2$ prescribe
valuations $-1,0$, respectively. On $D(L)$ give both the same
valuation $e_v$ according to the table
\[
\begin{array}{c|c}
 \t{place}&e_v\\ \hline
 v\ \t{ramified}&1\ \t{or }2,\quad 1-e_v\not\eq k_v\pmod3\\
 v=v_1&1\ \t{or }2\\
 v\ne v_1\ \t{inert},\quad v(\pi)>0\ \t{or }v(\sigma)>0&1\\
 \t{all remaining nonsplit places}&0 .
\end{array}
\]
In the unramified case use the choice at $v_1$ to make the sum
even. Lemma~\ref{support} applies. Put
\[
 \eta=\eta_0+\eta_1x^3,\qquad b=\eta^2/\pi .
\]
At $v_2$ the two terms cannot cancel since their valuations
are distinct modulo three when $x\ne0$. Thus $v_2(\eta)<0$,
and $v_2(b)$ is negative and odd. In particular
$\operatorname{AS}_K(b)$ is a field distinct from $L$.

Consider the equation
\begin{equation}\label{c2eq}
 r^2+r+\pi z^2=
 u+\frac{a\pi}{t^2+\pi}
       +\frac{\eta(t+1)}{(t+1)^2+\pi}.
\end{equation}
Both denominators are nonzero. By the change of generators in
Lemma~\ref{lem:c2-fixed-slot} with $P=t,Q=1$, and by
Lemma~\ref{lem:c2-identity}, this equation is soluble in $r,z$
for a given $t$ if and only if
\begin{equation}\label{qequal}
 Q_1=\delta_1+[a,t^2+\pi)
       =\delta_2+[b,t^2+\sigma)=Q_2.
\end{equation}
With $D_0=t^2+\pi$, $D_1=t^2+\sigma$, the polynomial is
\[
 (r^2+r+\pi z^2+u)D_0D_1+a\pi D_1+(\eta_0+\eta_1x^3)(t+1)D_0 .
\]
Its total degree is six, as seen from the term $r^2t^4$. It is
primitive in $r$ over $\ov K[x,t,z]$. Indeed at a zero of $D_0$
the constant term in $r$ is $a\pi\ne0$, and at a zero of $D_1$
it is $\eta(t+1)$, a nonzero polynomial in $x$. Over
$\ov K(x,t,z)$ the translation $r\mapsto r+\sqrt\pi\,z$
leaves an Artin--Schreier equation whose right hand side has a
simple pole at $z=\infty$. Hence the polynomial is absolutely
irreducible.

\smallskip\noindent
{\it Necessity.}
Suppose $x$ is integral on $D(L)$. At the split places $Q_1$
vanishes except at $v_0$, where it is division. At the ramified
places, at the nonsplit zeros of $\pi$ or $\sigma$ and at the
possible nonsplit pole of $\pi$, we have $v(b)>0$, so $Q_2=0$.
At every other nonsplit place both extensions are unramified
or split locally and $\pi,\sigma$ are units. If $t$ is nonintegral
both second slots have even valuation. Otherwise at least one
is a unit. Thus at least one symbol vanishes, by the unramified
norm criterion. Equality in \eqref{qequal} would give a class
ramified at $v_0$ alone, contrary to reciprocity.

\smallskip\noindent
{\it Choice of the common class.}
Suppose now that $x$ has a pole $w\in D(L)$, choosing $w=v_1$
if possible. Let $Q$ ramify precisely at $v_0,w$. We first
arrange $Q_1=Q_2=Q$ locally. Outside $v_1,v_2,w$ we can kill
both symbols by taking $t$ with a sufficiently deep pole,
since $1+\pi/t^2$ and $1+\sigma/t^2$ are then local norms.
If $v_1\ne w$, take $t=0$ at $v_1$. The first symbol is division
since $v_1(\pi)=1$, and $b\in\wp(K_{v_1})$.
At $v_2$ we need the second symbol to be nonzero. This is
possible since $b\notin\wp(K_{v_2})$. Indeed the local division
class is killed by this quadratic extension, so is $[b,B)$.
Writing $B=P^2+\pi R^2$ gives $R\ne0$. Take $t=1+P/R$.

At $w$ put $m=-w(x)>0$. Here $w(\eta)=e_w-3m$. By
Lemma~\ref{lem:c2-identity} the second symbol equals
\[
 [\eta F(t),\pi)\ \ \t{with}\ \ F(t)=\f{t+1}{(t+1)^2+\pi}.
\]
We need both $Q_1,Q_2$ to be division. In the following local
computations let $\beta$ be an integral element of residue
trace one.

\smallskip\noindent
{\it The inert case.}
If $w=v_1$, take $t=1+\pi Z$ with $Z$ integral. Then $t^2+\pi$
is a unit, so $Q_1=\delta_1$ locally. The values of
$F(t)=Z/(1+\pi Z^2)$ fill the valuation ring by Hensel's lemma.
Take $\eta F(t)=\beta$, which is possible since $w(\eta)\ls-1$.
If $\pi$ has a simple pole, take $t+1$ integral. Then
$w(t^2+\pi)=-1$, and $F(t)$ fills $\m_w$ by the same calculation
with $1/\pi$. Again take $\eta F(t)=\beta$.

For every other inert $w$, lift $\sqrt{\ov\pi}$ to an element
$c$ of the coefficient field of $K_w$. Then $\omega=\pi+c^2$
is a uniformizer since $w(d\pi)=0$. For every
$t\eq c\pmod{\m_w}$ we have $w(t^2+\pi)=1$, so the first
symbol is division. The denominator and derivative of $F$ at $c$
are units. Its image contains $F(c)+\m_w$ by Hensel's lemma.
Since $w(\eta)\ls-2$, we can change $\eta F(t)$ by
$\pi\beta/\omega$. This changes the second symbol by
\[
 [\pi\beta/\omega,\pi)=[\beta,\omega)\ne0.
\]
Thus one choice gives both required classes.

\smallskip\noindent
{\it The ramified case.}
Now $\pi$ is a uniformizer. Put $k=k_w$, $A=a_w$ and
$N=1-w(\eta)=1-e_w+3m$. We have $N\gs2$ and $N\ne k$.
On $t\in1+\m_w$, the two symbols have the common second slot
$\pi$ and first slots
\[
 B_1(t)=\f{A\pi}{t^2+\pi}\ \ \t{and}\ \  B_2(t)=\eta F(t).
\]
For $k=0$, $B_1(t)$ is integral of residue trace one by
Lemma~\ref{differential}, and the first symbol is division.
For $k>0$, set $h=\pi^k Z$ with $Z$ integral. Then
\[
 B_1(t+h)+B_1(t)=
 \f{A\pi h^2}{(t^2+\pi)((t+h)^2+\pi)}.
\]
This is integral of residue $\ov{A\pi^{2k+1}}\,\ov Z^2$.
Its trace takes either value, and a change of greater depth
leaves the symbol unchanged.

For the second symbol put $y=t+1$. With $h=\pi^N Z$ we have
\[
 B_2(t+h)+B_2(t)=
 \f{\eta h(\pi+y(y+h))}{(y^2+\pi)((y+h)^2+\pi)}.
\]
This is integral of residue $\ov{\eta\pi^{N-1}}\,\ov Z$.
Again either trace is possible and a deeper change has no effect.
These trace computations suffice since $[B,\pi)$ for integral
$B$ is division precisely for residue trace one. Starting at $t=1$,
make the change of smaller depth first and the other change last,
omitting the adjustment of $B_1$ for $k=0$. This gives
$Q_1=Q_2=Q$ at $w$.

\smallskip\noindent
{\it Passage to a global parameter.}
By the local invariant formula $Q+\delta_1$ and $Q+\delta_2$
are killed by $L$ and $\operatorname{AS}_K(b)$, respectively.
Write them as $[a,d)$ and $[b,e)$ by the cyclic presentation.
The latter ramifies at $v_2,w$, so $e$ is not a norm, even if
$w=v_1$. The local choices above verify \eqref{twonorm} locally,
since the quotient and product of two second slots differ by a
square. Lemma~\ref{normpair} gives a global $t$ with $Q_1=Q_2=Q$.
This proves the theorem.
\end{proof}

\begin{corollary}\label{densitytwo}
Given any finite $S\se V_K$ in characteristic two and any
$n\gs1$, there is a set $D\se V_K\sm S$ of Dirichlet density
$1-2^{-n}$ such that $K\sm\bigcap_{v\in D}(K\cap\cO_v)$ is diophantine
over $K$ with three unknowns by a polynomial of degree $6n$.
\end{corollary}
\begin{proof}
Choose $n$ Artin--Schreier parameters with distinct single poles of
odd order outside $S$, vanishing at $S$, by Riemann--Roch.
Their classes are independent modulo $\wp(K)$ by the pole orders.
Take the union of the corresponding $D(L)$. The assertion follows
from Chebotarev and multiplication of the polynomials.
\end{proof}

\begin{remark}
In Corollary~\ref{densitytwo} the set $D$ misses every place
splitting completely in the compositum. There are infinitely many
such places outside $S$. By Riemann--Roch one can take a function
with its only pole at any one of them.
Thus the density assertion by itself does not give a three-unknown
definition of $K\sm\ox$.
\end{remark}

\subsection{An explicit sextic for the odd-degree places}

\begin{corollary}\label{odddeg}
Let $K=k(s)$, where $k$ is a finite field of characteristic
two and $s$ is transcendental. Choose $\la\in k$ of absolute
trace one, and put
\[
 \begin{gathered}
 p=s^2+s+\la,\qquad
 \eta=\f{s(s+1)}{p^2}\left(1+\f{s^2}p x^3\right),\\
 D_0=t^2+s,\qquad D_1=t^2+s+1,\\
 H=(r^2+r+s z^2+\la^2/p)D_0D_1+\la sD_1+\eta(t+1)D_0 .
 \end{gathered}
\]
Then $H\in K[x,t,r,z]$ has total degree six, and
\[
 \exists t,r,z\in K\ [H=0]\iff
 x\ \t{has a pole at a place of odd degree}.
\]
\end{corollary}
\begin{proof}
Take $a=\la$, so $L$ is the quadratic constant extension and
$D(L)$ consists precisely of the odd-degree places. Take $v_1,v_2$
at $s,p$, respectively, and $v_0$ any place of degree four.
Use $\pi=s$, $u=\la^2/p$. The class $[u,s)$ ramifies at $v_1$
since $u$ reduces to $\la$. It splits at infinity since $u$ has
positive valuation. The only other possible ramification is at
$v_2$, where it must ramify by reciprocity. Thus
$[u,s)=\delta_1+\delta_2$.

Put $b=\eta^2/s$. At $v_2$ we have $v_2(\eta)=-M$ with
$M\gs2$, since $v_2(s^2/p)=-1$ is prime to three.
If $b=y^2+y$ locally, we would have $v_2(y)=-M$ and
\[
 -2M=v_2(\eta^2\,ds/s^2)=v_2(db)=v_2(dy)\gs-M-1 ,
\]
which is impossible. Here $ds$ has order zero at $v_2$.
In particular the two Artin--Schreier fields are distinct.

For fixed $t$, solubility of $H=0$ in $r,z$ is equivalent to
\eqref{qequal}. If $x$ is integral at the odd-degree places, $b$ has
positive valuation at the zeros of $s,s+1$ and at infinity.
At every other odd-degree place $b$ is integral and $s,s+1$ are
units (the place defined by $p$ has degree two). The reciprocity argument in Theorem~\ref{inert} applies.

Conversely choose an odd-degree pole $w$ of $x$, giving priority
to $v_1$. The local choices outside $w$ in Theorem~\ref{inert}
are unchanged, by the verification at $v_2$ above. If
$m=-w(x)>0$, the respective values of $w(\eta)$ at the zeros of
$s,s+1$, at infinity and at all other odd-degree places are
\[
 3-3m,\qquad 1-3m,\qquad 2-3m,\qquad -3m .
\]
At $v_1$ the proof needs only $w(\eta)\ls0$, since $F(t)$ fills
the valuation ring. At infinity it needs $w(\eta)\ls-1$ and
elsewhere $w(\eta)\ls-2$. Thus all the choices in the inert case
work, and the same norm argument gives the assertion.
\end{proof}

\section{Subrings and finite modules}\label{modules}
\setcounter{equation}{0}

\begin{proof}[Completion of the proofs of Theorems~\ref{global}
and~\ref{primecond}]
In characteristic two we use the $S$-integer result of
Theorem~\ref{c2full} below, whose proof is independent of this
section. Let $R$ be a finitely generated subring with fraction
field $K$.
All subrings here contain $1$. Take $S$ to be the set of finite
poles of its generators. The normalization of $R$ is $\ox$ and
is finite over $R$. For function fields this is the finite
normalization of the affine curve, whose smooth projective
completion adds just the points where some generator has a pole.
For number fields $R\cO_K$ is finite over $R$ and equals $\ox$,
as one sees by localizing at every nonzero prime of $\cO_K$.
Thus $a\ox\se R$ for some $0\ne a\in R$.

There are only finitely many classes in $\ox/a\ox$ outside
$R/a\ox$. For a representative $t$ of each such class impose
\[
 \nu(x-t)\gs\nu(a)\ \ \t{for}\ \nu\notin S\ \t{with}\ \nu(a)>0.
\]
On $\ox$ these conditions select the required class. Apply
Lemma~\ref{balls} and take the product with the polynomial
representing $K\sm\ox$. This proves both assertions.
\end{proof}

\begin{corollary}\label{module}
Let $K$ satisfy the hypotheses of Theorem~\ref{global} or
Theorem~\ref{primecond}, and let $R\se K$ be a finitely generated
subring with fraction field $K$. If $M\se K^d$ is a finitely
generated $R$-module, then $K^d\sm M$ is diophantine over $K$
with three unknowns.
\end{corollary}
\begin{proof}
Use a linear change of coordinates to put the span of $M$ in the
first $r$ coordinates. Nonvanishing of any other coordinate is
detected by $x_i u=1$. It remains to consider full rank, the
zero module being immediate. After multiplying the input and
the generators by a common denominator, we have
\[
 a\ox^d\se M\se\ox^d
\]
for some $0\ne a\in R$. Indeed, express the standard basis in a
$K$-basis from $M$, clear denominators in $R$ and multiply by a
nonzero conductor element.

Test the failure of integrality in each coordinate separately.
For a remaining excluded residue vector $\boldsymbol t$ modulo
$a$ take, at every $\nu\notin S$ with $\nu(a)>0$, the norm form
of the degree $d$ extension of $\kappa_\nu$. By approximation
lift all these forms to one homogeneous form $P$ over $K$ of
degree $d$. Since each reduction vanishes only at the zero vector,
\[
 \nu(P(\boldsymbol x-\boldsymbol t))
      =d\min_i\nu(x_i-t_i).
\]
This follows on dividing the coordinates by a uniformizer to the
minimum valuation. Apply Lemma~\ref{balls} to this single value,
with bounds $d\nu(a)$, and take products.
\end{proof}

\begin{corollary}\label{pure}
In characteristics two and three the subring assertion of Theorem~\ref{global}
also holds if $K$ is finite purely inseparable over the fraction
field $L$ of $R$.
\end{corollary}
\begin{proof}
Write $p=\ch(K)$ and $[K:L]=p^e$. Then $L=K^{p^e}$, since
$K^{p^e}\se L$ and $[K:K^p]=p$ by comparison with a rational
function field. For $p=2$ take $t\notin K^2$. Then
$x\notin K^2$ is equivalent to $xv^2=u^2+t$ for some $u,v\in K$,
by the basis $1,t$ and the impossibility of $v=0$.
Similarly $x\notin L$ is the union of the conditions
$xv^{2^{j+1}}=(u^2+t)^{2^j}$ for $0\ls j<e$, since each
element of $K\sm L$ is a $2^j$th power of a nonsquare for
some such $j$.
For $p=3$ take $t\notin K^3$. The basis $1,t,t^2$ over $K^3$ gives
$x\notin L$ exactly when, for some $0\ls j<e$,
\[
 x=(u^3+tv^3+t^2w^3)^{3^j},\quad (v,w)\ne(0,0).
\]
For the branch $v\ne0$ substitute $1/v$ and clear denominators.
At $v=0$ the resulting right hand side is $t^{3^j}\ne0$ and
the left hand side is zero. Treat $w\ne0$ likewise.
On $L$ use its normalization ring as above. Places extend
uniquely, so its ring of $S'$-integers is $L\cap\ox$ with $S$
the places over $S'$. Multiply the valuation bounds of the residue
tests by the ramification indices and apply Lemma~\ref{balls}
over $K$. Include the two branches $K\sm L$ and $K\sm\ox$.
\end{proof}

\section{Nonsplit places over arbitrary global fields}\label{fixed}
\setcounter{equation}{0}

We return to nonintegrality over a global field $K$. The results
from here to the end of the paper do not depend on the pointwise
$2$-converse or on any rank hypothesis for elliptic curves. For a separable
quadratic extension $L/K$ write $D(L)$ for the finite places
which do not split in $L$, including ramified places. An inert
place will always mean an unramified nonsplit place.

\begin{theorem}\label{fixedmain}
Let $\ch(K)\ne2$ and $L/K$ be quadratic. Put
\[
 e=\max\big(\{v(2):v\in D(L)\}\cup\{0\}\big)
 \ \ \t{and}\ \  M=\begin{cases}1&e=0,\\2e+2&e>0.\end{cases}
\]
Then, there exist $A,a,D\in K^\times$ with $L=K(\sqrt A)$ such that
$x$ has a pole in $D(L)$ if and only if
\begin{equation}\label{fixedpoly}
 y^2-Az^2=f(1+af)\ \ \t{with}\ \ f=t^2-x^{2M}-D
\end{equation}
for some $t,y,z\in K$. This gives an absolutely irreducible
polynomial of total degree $4M$.
\end{theorem}

In particular we have a quartic whenever every dyadic place
splits in $L$, including the case of odd positive characteristic.
In characteristic two Theorem~\ref{inert} gives a sextic.
The following consequence of the arithmetic of Ch\^atelet surfaces
will also be used in Section~\ref{varying}.

\begin{lemma}\label{ct}
Let $K$ be a global field of characteristic different from two,
$A\in K^\times\sm K^{\times2}$ and $f,g\in K[t]$ coprime
quadratics. Suppose that at each place there is a $t_v\in K_v$
such that $f(t_v)g(t_v)$ is a nonzero norm from $K_v(\sqrt A)$,
using the split algebra where appropriate. If the number of places
where $f(t_v)$ is not a norm is finite and even, then
$y^2-Az^2=f(t)g(t)$ has a solution in $K$.
\end{lemma}
\begin{proof}
A rational root of either quadratic suffices, so assume that both
are irreducible and hence separable. Let $X$ be the smooth
projective conic bundle given by the homogeneous norm equation over the two standard
charts of $\PP^1$. In the second chart use $s=1/t$ and
$s^4f(1/s)g(1/s)$. The only singular fibres are over the simple
zeros of $fg$; the total space is smooth there since the derivative
of $fg$ does not vanish at its zeros.

Modulo constants the class $(A,f)$ generates the Brauer group
in characteristic zero and its $2$-primary part in positive
characteristic. Indeed a class on the generic conic comes from
$K(t)$ by the Brauer group sequence for a conic. For the
$2$-primary assertion we may take the $2$-primary component of
a lift. By the residue formula the lift has zero residue at each
smooth fibre. At a singular fibre its residue must vanish on
adjoining $\sqrt A$ to the residue field, by restriction to the
multiplicity-one components. Subtracting a combination of
$(A,f),(A,g)$ thus kills all residues, including the one at
infinity since the degrees are even. Use the Faddeev sequence
\cite{CTS}. Conversely these symbols are unramified on $X$ by
the same calculation, and their sum is zero. This proves the
assertion by purity.

The local points in the hypothesis are therefore orthogonal to
the indicated Brauer group. For number fields the theorem of
Colliot-Th\'el\`ene, Sansuc and Swinnerton-Dyer
\cite{CTSSD87I,CTSSD87II} gives $X(K)\ne\varnothing$.
For function fields use Tian \cite[Theorem~1.4]{Tian2025} with
$\ell=2$ on this geometrically rational surface. We obtain a
zero-cycle of odd degree. To see directly why this suffices, write
$fg=\sum_{j=0}^4 p_jt^j$ and consider in $\PP^4$ the equations
\[
 UW=T^2\ \t{and}\ 
 Y^2-AZ^2=p_4U^2+p_3UT+p_2T^2+p_1TW+p_0W^2 .
\]
The odd-degree cycle gives a point of $X$ over an odd-degree
extension. In that extension $A$ remains nonsquare, so the point
has affine norm coordinates in one of the two base charts.
Using $(U,T,W)=(t^2,t,1)$ or $(1,s,s^2)$ gives a point on
the two quadrics. By the odd-degree theorem for pairs of quadratic
forms \cite[Corollary~18.7]{EKM2008} they have a $K$-point.
At least one of $U,W$ is nonzero: otherwise $T=0$ and
$Y^2-AZ^2=0$ forces $Y=Z=0$, impossible for a projective point.
Thus division in the appropriate chart gives a point on $X$.

Finally if we have only found a point over infinity, $p_4$ is a
norm. Divide by this norm and write the resulting monic quartic
as $t^4+b_3t^3+b_2t^2+b_1t+b_0$. Put
\[
 y=t^2+b_3t/2+u,\quad z=t+\lambda,\quad
 2u=b_2-b_3^2/4+A.
\]
The difference of $y^2-Az^2$ and the monic quartic is linear
in $t$ with coefficient $b_3u-2A\lambda-b_1$. Choose $\lambda$
making it nonzero and solve for $t$. Multiplying back by a
norm representative of $p_4$ proves the lemma.
\end{proof}

\begin{proof}[Proof of Theorem~\ref{fixedmain}]
Choose $A$ defining $L$. Take a set $R$ of two or three distinct
nondyadic inert places so that $|R|$ plus the number of real
places becoming complex is even. Fix $q\in R$. There is an
$a\in K^\times$ with the following properties.
\begin{compactitem}
\item At every $v\in R$ we have $v(a)=1$.
\item At every other nonsplit finite place $a$ is a unit and
a local norm.
\item At every real place becoming complex we have $a<0$.
\end{compactitem}
For completeness invert a split finite place and take a ray class
field containing $L$, with all real places in the modulus and
finite support consisting of $R$, the ramified and the dyadic
places. Start with an element $a_0$ having the prescribed signs
and valuations at this support and sufficiently close to one
at the finite places of the support outside $R$. By reciprocity
the class of its divisor away from the support and the inverted
place restricts trivially to $L$. Replace this divisor by a single
prime in the same ray class, necessarily split, by Chebotarev.
Multiplication by a ray principal element with sufficiently high
modulus preserves the conditions. This gives $a$.

Write $B$ for the ramified and dyadic places in $D(L)$.
At $q$ take $D-1/a$ integral. At $v\in B$ put $e_v=v(2)$ and
require $D\sim A$ locally and
\[
 v(D)\in\{-2e_v-2,-2e_v-1\},
\]
choosing the parity of $v(A)$. At real places becoming complex
require $D>0$. Take $D$ integral at all other nonsplit places.
Strong approximation off a split finite place gives these data.

Use $g=1+af$. Suppose first that $x$ is integral on $D(L)$.
At $q$ we have $q(x^{2M}+D)=-1$. Thus $f$ has no rational
root. At any $r\in R\sm\{q\}$, $r(x^{2M}+D-1/a)=-1$,
so $g$ has no rational root either. On any solution we may thus
test the norm class of $f$.
\begin{compactitem}
\item At $q$ a pole of $t$ would give $q(f)=2q(t)\ls-2$
and $q(fg)=1+2q(f)$ odd. Thus $q(f)=-1$.
\item At every other inert place outside $B$, a negative valuation
of $f$ is even. A positive odd valuation would make $g$ a unit,
contradicting the norm equation.
\item At $v\in B$ we have $D+x^{2M}\sim D\sim A$ by Hensel's
lemma. Thus $f$ is a norm. At a real nonsplit place $f<0$ would
give $g>0$, also impossible.
\end{compactitem}
This contradicts reciprocity for $(A,f)$.

Conversely, choose a pole $w$ in $D(L)$, giving priority to $q$.
We produce local nonzero norm values of $fg$ with $f$ a non-norm
exactly at $q,w$ if $q\ne w$, and nowhere if $q=w$.
At a split place there is nothing to prove. At a nonsplit real
place choose $f$ positive and sufficiently small, using $D>0$.

At any $v\in D(L)\sm R$ different from $w$ take $t$ with a
sufficiently deep pole. Then $f$ is a square and $g\sim af$ is
a norm. For $q\ne w$ take $t$ integral at $q$ with
$t^2-x^{2M}-(D-1/a)$ a unit, avoiding at most two residues.
Then $q(f)=-1$ and $q(g)=1$. At $r\in R\sm\{q,w\}$ we want
$f$ a unit. For integral $x$ avoid at most two residues again.
For a pole of $x$ one can prescribe $f=1$, since $x^{2M}+D+1$
is a square. In both cases $g$ is a unit.

At $w=q$ prescribe $f=1$ in the same way, now using $q(D)=-1$.
If $w\in R\sm\{q\}$ prescribe $f=(\varpi-1)/a$ with $\varpi$ a
uniformizer at $w$. Then $w(f)=-1$, $w(g)=1$ and $x^{2M}+D+f$
is a square. At any remaining inert nondyadic $w$ prescribe
$w(f)=-1$. Here $w(g)=-1$ as well.

Finally at $w\in B$ take a non-norm $f$ with valuation either
$-2e_w-2$ or $-2e_w-1$, by rescaling by a square. At nondyadic
ramified places take valuation $-1$, possible since norms there
have all integral valuations. At such a place $w(D)=-1$ also.
In all cases
\[
 w((D+f)/x^{2M})>2e_w,\qquad w(1/(af))>2e_w.
\]
Indeed in the dyadic case $2M-2e_w-2\gs2e_w+2$.
Thus $x^{2M}+D+f$ is a square and $g\sim af$.
As $a$ is a norm, $fg$ is a norm. This proves the required
local assertions. Apply Lemma~\ref{ct}.

The term $a x^{4M}$ gives the degree. Over $\ov K$, a linear
change of $y,z$ gives the equation $YZ=f(1+af)$, which is
irreducible by primitivity and linearity in $Y$.
\end{proof}

\begin{remark}\label{gauss}
For example take $K=\Q(i)$ with $i^2=-1$, $L=K(\sqrt{17})$.
For this field the quartic \eqref{fixedpoly} works with
\[
 A=17,\qquad a=15,\qquad M=1,\qquad
 D=\f1{17}-\f2{2+i}.
\]
Indeed $17$ is square in $\Q_2$, and the two primes of $K$
over $5$ are inert in $L$. Take these for $R$, with $q=(2+i)$.
The prime over $3$ splits in $L$ since $17$ is square in
$\F_9$. At the primes over $17$ the unit $15$ reduces to
$7^2$, and $17D\eq1$. Finally
\[
 D-\f1{15}=\f1{17}+\f{-13+6i}{15}
\]
is integral at $q$ since $i\eq-2\pmod q$. These are all the
required conditions. For example, poles supported on split
primes alone do not give a solution.
\end{remark}

\subsection{A common nonsplit place}

We prove Theorem~\ref{bothintro}. Multiplying the separate
polynomials would detect a pole in the union. We need a pole in
the intersection.
Write $D_i=D(L_i)$ and $D_{12}=D_1\cap D_2$. We may assume
$L_1\ne L_2$ by Theorems~\ref{fixedmain} and~\ref{inert}.

\begin{proof}[Proof of Theorem~\ref{bothintro} for $\ch(K)\ne2$]
Write $L_1=K(\sqrt A)$, $L_2=K(\sqrt B)$ and put $C=AB$.
For a sufficiently large integer $M$ use
\begin{equation}\label{commonodd}
 y^2-Az^2=f(1+af),\qquad f=t^2-Cx^{2M}-D .
\end{equation}
Let $U\se D_1$ consist of the dyadic places, the places
ramified in $L_1$ and those with $v(C)\ne0$, all restricted
to $D_1$. Choose the set $R$ in the proof of
Theorem~\ref{fixedmain} outside $U$, with every member inert
in both extensions. There are infinitely many such places by
Chebotarev. At each of them $C$ is a square unit. This time
take $|R|$ equal to two or three with the same parity as the
number of real places where $A<0$ and $C>0$. Fix $q\in R$.
Use exactly the same construction of $a$ for $L_1$, now taking
$a<0$ at those real places and $a>0$ where $A<0$ and $C<0$.
The parity condition again gives trivial restriction of the
ray class to $L_1$.

Take $D-1/a$ integral at $q$, and at $v\in U$ require
\[
 D\sim A\ \ \t{and}\ \ v(D)<v(C)-2v(2).
\]
Take $D$ integral at all remaining places of $D_1$ and of the
same sign as $C$ wherever $A<0$ at a real place. Strong
approximation off a split place of $L_1$ suffices. Write
$H=Cx^{2M}+D$. At $v\in U$ we then have
\[
 H\sim A\quad(v(x)\gs0),\qquad H\sim C\quad(v(x)<0)
\]
once $2M>v(C)-v(D)+2v(2)$.

For each $v\in U\cap D_2$ choose $z_v\in K_v$ such that
$\alpha_v=z_v^2-C$ is a nonzero non-norm from $L_1$ locally.
Indeed $C$ is not in the class of $A$ since $B$ is nonsquare.
If $C$ is square the form $Z^2-CW^2$ represents all elements,
and otherwise its nonzero values form a different index-two
norm subgroup by nondegeneracy of the Hilbert pairing. A
non-norm value has $W\ne0$, so divide by $W^2$. Increase $M$
so that at these finitely many places
\[
 v(\alpha_v)-2M<\min\{v(D),0\}-2v(2).
\]

Suppose $x$ has no pole in $D_{12}$. At $q$ and a second member
of $R$ the argument of Theorem~\ref{fixedmain} rules out zeros
of $f$ and $1+af$, respectively. It forces $q(f)=-1$ on a
solution. At $v\in U$ we have $H\sim A$ even if $x$ has a pole,
since such a pole requires $B$ square. Hence $f$ is a norm.
At $v\in D_1\sm(U\cup R)$ with a pole of $x$, $C$ is a
nonsquare unit since $B$ is square. Thus $H\sim C\sim A$ again.
At the other inert places apart from $q$ the calculation for
integral $x$ is unchanged. At real places with $A<0$ we have
either $a<0$ or $H<0$, so $f$ is positive on a solution.
This contradicts reciprocity.

Conversely let $w\in D_{12}$ be a pole, giving priority to $q$.
At the places of $R$ use the local choices of
Theorem~\ref{fixedmain} with $\sqrt C x^M$ in place of $x^M$.
At the nonsplit real places take $f$ small positive if $C>0$,
and arbitrary $t$ if $C<0$. Elsewhere in $D_1$ apart from $w$
take $t$ with a deep pole. If $w\notin R\cup U$ then $C$ is
a square unit at $w$ and we can prescribe $w(f)=-1$ as before.
If $w\in U$ take $t=z_w x^M$. Then
\[
 f=\alpha_w x^{2M}-D\sim\alpha_w\ \ \t{and}\ \ 1+af\sim af .
\]
Both factors are non-norms and their product is a norm.
We have arranged precisely the parity required in
Lemma~\ref{ct}. This proves the equivalence. Absolute
irreducibility follows as for \eqref{fixedpoly}.
\end{proof}

\begin{proof}[Proof of Theorem~\ref{bothintro} in characteristic two]
Write $L_1=\operatorname{AS}_K(a)$ and
$L_2=\operatorname{AS}_K(b)$. Choose a place $q$ split in both,
a place $r_1$ inert in the first and split in the second, and
$r_2$ with the reverse behaviour. Chebotarev gives all three.
Let $\delta_i$ ramify precisely at $q,r_i$. Fix $\pi\in K\sm K^2$
and write $\delta_1+\delta_2=[u,\pi)$.

For $x\ne0$ set $H=\lambda x^M$, $h=1/H$, with
$\lambda\in K^\times$ and $M\gs1$ to be chosen. We seek
\begin{equation}\label{commonclasses}
 Q_1=\delta_1+[a,t^2+\pi)=
 \delta_2+[b,(t+h)^2+\pi)=Q_2 .
\end{equation}
With $D_0=t^2+\pi$ and $D_*=1+H^2D_0$, the polynomial equation is
\begin{equation}\label{commonchar}
 (y^2+y+\pi z^2+u)D_0D_*+a\pi D_*+b\pi H^2D_0=0
\end{equation}
by Lemma~\ref{lem:c2-fixed-slot}. Indeed $D_*=H^2((t+h)^2+\pi)$
and the two denominators never vanish. At $x=0$ the polynomial
would give $\delta_1+[a,t^2+\pi)=\delta_2$, impossible at $r_2$.
It is absolutely irreducible by the same argument as for
\eqref{c2eq}, since $D_0,D_*$ are coprime and $H$ is invertible
modulo $D_*$.

We specify the separation $h$ of the two arguments. For $v\in
D_{12}$ consider the two subsets of $K_v$ given by
\[
 I_v=\{T:[a,T^2+\pi)\ne0\}\ \ \t{and}\ \ 
 J_v=\{T:[b,T^2+\pi)\ne0\}.
\]
Both are open and bounded, since the norm characters are continuous
and $1+\pi/T^2$ tends to one as $T$ tends to infinity. Their intersection
is nonempty. The two proper norm subgroups cannot cover
$K_v^\times$, and a common non-norm can be written
$P^2+\pi R^2$ with $R\ne0$. Then $P/R$ lies in both sets.
Consequently there are integers $l_v\ls u_v$ such that
\[
 \begin{array}{ll}
 I_v\cap(h+J_v)=\varnothing &\text{if }v(h)\ls l_v,\\
 I_v\cap(h+J_v)\ne\varnothing &\text{if }v(h)\gs u_v .
 \end{array}
\]
For almost all $v\in D_{12}$ we can use $l_v=0$, $u_v=1$.
Indeed both extensions are then unramified, $\pi$ is integral
and $d\pi$ has order zero. Each set is exactly the residue
class of $\sqrt{\ov\pi}$. For $T$ in this class $T^2+\pi$ has
valuation one, by its linear Laurent coefficient, and otherwise
its valuation is zero or negative even.

By strong approximation off $q$ choose $\lambda$ integral on
$D_{12}$ with $-v(\lambda)\ls l_v$ there, using the finitely
many exceptions just described. Take $M$ large enough that
$M-v(\lambda)\gs u_v$ for all $v\in D_{12}$. Thus for integral
$x$ at $v$ the two symbols cannot both be division. For a pole
at $v$ we can make them both division.

If $x$ has no pole in $D_{12}$, equality in
\eqref{commonclasses} would force the common class to ramify
only at $q$. Indeed at $r_i$ the other class is zero and at
every remaining place outside $D_{12}\cup\{q\}$ at least one
class is zero. Conversely, given a pole $w\in D_{12}$ take $Q$
ramified at $q,w$. At $w$ use the intersection just obtained.
At $r_1$ make the first symbol division and at $r_2$ make the
second division, possible by the same representation of a local
non-norm. At all other places take $t$ with a sufficiently
deep pole to kill both symbols. Thus $Q_1=Q_2=Q$ locally.

As in Theorem~\ref{inert} we can write $Q+\delta_1=[a,d)$ and
$Q+\delta_2=[b,e)$ globally, since these classes are split by
$L_1,L_2$, respectively. Both are nonzero. Apply
Lemma~\ref{normpair} with $\pi$ replaced by $\pi/h^2$ and
parameter $t/h$. The second slots are then those in
\eqref{commonclasses} divided by $h^2$. The lemma gives the
required global $t$, proving the theorem.
\end{proof}

\begin{corollary}\label{infinitemodule}
Let $K$ be any global field and $D$ the union of a finite set
of finite places and finitely many sets $D(L_1)\cap D(L_2)$
for separable quadratic extensions $L_1,L_2$ of $K$, possibly
equal. Write $R_D=\bigcap_{v\in D}(K\cap\cO_v)$. If $R$ is a
subring of $R_D$ containing a nonzero ideal of $R_D$ and
$M\se K^d$ is a finitely generated $R$-module, then $K^d\sm M$
is diophantine over $K$ with three unknowns.
\end{corollary}
\begin{proof}
Theorem~\ref{bothintro} and Lemma~\ref{balls} give the assertion for $K\sm R_D$. There is a finite place
outside $D$ by Chebotarev. In function fields we may first
invert such a place. The ring of integers so obtained in either case has finite
ideal class group, so inverting the remaining places off $D$
gives $R_D$, since a power of each prime ideal is principal.
In particular its fraction field is $K$, and reduction modulo
a nonzero principal ideal is finite and given by the residue
conditions at $D$. The same holds for the fraction field of
$R$ since $bR_D\se R$ for some $b\ne0$. The argument of
Corollary~\ref{module} now applies word for word with $R_D$ in
place of $\ox$.
\end{proof}

\section{Poles of odd order}\label{varying}
\setcounter{equation}{0}

The degree of a place and the order of a pole play different
roles here. Even if a place splits completely in all the fixed
extensions, we can still detect every pole of odd order there,
apart from a finite set handled separately.

\begin{theorem}\label{oddorder}
Let $K$ be any global field and $S\se V_K$ finite. There are
a finite $T\se V_K\sm S$ and a polynomial $P\in K[x,t,y,z]$
such that for $x$ integral at $T$ we have
\[
 \exists t,y,z\in K\ [P(x,t,y,z)=0]
 \iff
 \exists w\notin S\ [w(x)<0,\quad 2\nmid w(x)] .
\]
We may take $P$ absolutely irreducible of total degree four
in characteristic different from two and nine in characteristic
two.
\end{theorem}

For unrestricted $x$ we will take the union with the condition
that $x$ has a pole at $T$. This qualification matters, as a
pole of even order at $T$ will then be accepted. All the
coefficients and $T$ are independent of $x$.

\subsection{Characteristic different from two}

\begin{proof}[Proof of Theorem~\ref{oddorder} for $\ch(K)\ne2$]
We let the quadratic field vary with $x$. For a nonconstant
linear polynomial $A=A(x)$ and constants $c,\rho\in K^\times$
put
\begin{equation}\label{moving}
 \begin{aligned}
 H&=A(A+\rho),& f&=t^2-H,\\
 a&=c/(A-1)^2,& g&=1+af .
 \end{aligned}
\end{equation}
Our equation is
\begin{equation}\label{quartic}
 y^2-Az^2=f\big((A-1)^2+cf\big).
\end{equation}
For $A\ne1$ division by $(A-1)^2$ gives a norm equation with
right hand side $fg$. The degree of \eqref{quartic} is four by
the term $ct^4$. Over $\ov K(x,t)$ its projective conic in
$y,z$ is nonsingular. Primitivity gives absolute irreducibility.

\smallskip\noindent
{\it The data.}
Take a nondyadic place $q$ off $S$ and choose a unit $\alpha$
there with nonsquare residue. By approximation take
\[
 q(c)=1\ \ \t{and}\ \ v(c)>8v(2)+2\quad(v\in S).
\]
At $q$ require $\rho-(\alpha-1)^2/(c\alpha)$ integral and at $S$
require $\rho$ integral. Take $c,\rho$ negative at every real
place. We may include the real places in weak approximation.

Let $T_0$ consist of $q$ and, off $S$, all dyadic places, all
places of residue cardinality at most $64$, and all zeros and
poles of $c,c-1,\rho$. Choose $A=u+v_0 x$, $v_0\ne0$, and a
finite $T\supseteq T_0$ disjoint from $S$ such that
\begin{compactitem}
\item for integral inputs at $q$ we have $A\eq\alpha\pmod{\m_q}$,
\item for integral inputs at each place of $T\sm\{q\}$ we have
$A$ a nonzero local square,
\item off $T\cup S$ the coefficient $u$ is integral and $v_0$
is a unit.
\end{compactitem}
For number fields first choose an integral slope sufficiently
small at $T_0$, add its zeros off $S$ to $T$, and use the
Chinese remainder theorem for $u$. At new odd places it suffices
to take $u\eq1$. In function fields reserve an extra place
$o\notin S\cup T_0$ and allow poles there. Use Riemann--Roch
for the slope and then for $u$, giving $u$ a pole at $o$ of
sufficiently large even order and square leading coefficient.
Include $o$ in $T$. This gives the stated square condition also
at $o$.

Assume $x$ integral at $T$. Then $A$ is a nonsquare, $q(a)=1$
and $H-1/a$ is integral at $q$. Indeed the numerator
$cA\rho-(A-1)^2$ vanishes modulo $\m_q$. Hence $q(H)=-1$,
and $f$ has no rational zero. As in Theorem~\ref{fixedmain},
on any solution $q(f)=-1$. At this place we can always choose
an integral $t$ with $q(g)=1$ by avoiding the roots of
$t^2-(H-1/a)$ in the residue field. Thus $fg$ is locally a
nonzero norm and $f$ is a non-norm.

At the rest of $T$ the quadratic algebra splits. At a real
nonsplit place $H>0$, $a<0$, so $f<0$ is impossible on a solution.
We may take $f$ small and positive there.

\smallskip\noindent
{\it The places in $S$.}
Suppose $A$ is locally nonsquare at $v\in S$. Put $e=v(2)$,
$b=\min(v(A),0)$. Then
\[
 v(A-1)\ls b+2e,\qquad v(H)\gs2b,\qquad
 v(a)>4e+2-2b.
\]
The first bound follows from Hensel's lemma for units.
If $v(t)<b-e$, then $f$ is a square. Otherwise
$v(f)\gs2b-2e$ and $v(af)>2e$. Thus $g$ is a square in the second case, and
$f$ must be a norm on any solution. Taking $v(t)=b-e-1$
makes both $f,g$ nonzero squares. There is no restriction on
the pole orders of $x$ in $S$.

\smallskip\noindent
{\it The other finite places.}
Let $w\notin S\cup T$ with $A$ locally nonsquare. If $w(x)\gs0$
then $A$ is integral, $A-1$ is a unit, and $a$ is a unit.
For nonintegral $t$ the value $f$ is square. For integral $t$,
a positive valuation of $f$ gives $g\eq1$, so $f$ must be a
norm on any solution. If $f$ is a unit and $w(A)=0$, it is
already a norm. If $w(A)>0$ a unit $f$ reduces to a square,
and hence is square. Conversely, when $w(A)=0$ take $t$ with
a deep pole. Both factors have even valuation. When $w(A)>0$,
take a unit $t$ such that $1+\ov c\,\ov t^2$ is a nonzero
square. This is possible by the quadratic character sum, since
$|\kappa_w|>64$. Both factors are then square.

Suppose $m=-w(x)>0$. Then $w(A)=-m$ and $w(a)=2m$.
If $m$ is even the extension is unramified. An odd valuation of
$f$ must be greater than $-2m$, since $w(H)=-2m$ and
$w(t^2)$ is even when finite. It would imply $g\eq1$, a
contradiction. Local solubility with both factors norms follows
again by taking $t$ with a deep pole.

If $m$ is odd we can prescribe either common norm class of the
two factors. Indeed put $t=AZ$ with $Z$ integral. The reductions
of $f/A^2$ and $g$ are
\[
 Z^2-1\ \ \t{and}\ \  1+\ov c(Z^2-1).
\]
Since $\ov c\notin\{0,1\}$ the two quadratics are squarefree
and coprime. For either common sign the number of $Z$ giving
that sign for both quadratic characters is at least
$(|\kappa_w|-10-3\sqrt{|\kappa_w|})/4>0$, by the same estimate
as in Section~\ref{Qsection}. The extension is ramified, so a
unit is a norm exactly when its residue is square. This proves
the assertion.

If there is no pole of odd order off $S$, a solution would make
$(A,f)$ ramify at $q$ alone. This is impossible, even if $g=0$,
since the preceding exclusions apply also to zero norm values.
If there is such a pole, choose one of them. Give $f$ the
non-norm class there and at $q$, and the norm class everywhere
else. The local choices above and Lemma~\ref{ct} give a global
solution. Here $f,g$ are coprime since $g=1+af$; if either has a rational
root the equation is already soluble, as noted in Lemma~\ref{ct}.
\end{proof}

\subsection{Characteristic two}

We first give the finite field calculation used at a pole.
For a finite field $k$ of characteristic two write $\tr_k$ for
the absolute trace.

\begin{lemma}\label{traces}
Suppose $|k|>64$ and $\gamma,\beta\in k^\times$. As $t$ runs
through $k\sm\{0,1\}$, the pair
\[
 \left(\tr_k(\gamma/t^2),\ \tr_k(\beta^2/(t+1)^2)\right)
\]
takes every value in $\F_2^2$.
\end{lemma}
\begin{proof}
By invariance of trace under squaring the arguments may be
replaced by $\sqrt\gamma/t$ and $\beta/(t+1)$. Each individual
additive character sum has absolute value at most two. The sum
for the product has absolute value at most $2\sqrt{|k|}+1$.
Indeed the Artin--Schreier curve with right hand side
$\sqrt\gamma/t+\beta/(t+1)$ has genus one by its two simple
poles. Counting points on its smooth projective model includes
one point over each pole and two over infinity. Apply the
Hasse bound. Expanding the two trace indicators gives at least
$(|k|-7-2\sqrt{|k|})/4$ choices.
\end{proof}

\begin{proof}[Proof of Theorem~\ref{oddorder} in characteristic two]
Choose distinct places outside $S$, denoted by $q,q',o$.
By approximation choose $c,\gamma,\beta\in K^\times$ such that
\begin{compactitem}
\item at $q,q'$ the element $c$ is integral of residue trace one,
$q(\gamma)=1$, $q'(\gamma)>0$ and $q(\beta)=0$,
\item at $S\cup\{o\}$ the three elements have positive valuation.
\end{compactitem}
Take $T_0$ off $S\cup\{o\}$ containing $q,q'$, all remaining
poles and zeros of the three elements and the remaining places
with residue cardinality at most $64$.

Take a nonconstant linear polynomial $X=u+v_0x$ satisfying
the following conditions for inputs integral at the indicated
places. At $q$ require
\[
 q(X)=-1\ \ \t{and}\ \ q(c+\gamma X)>0 .
\]
At the rest of $T_0$ require $X$ sufficiently close to one that
$[c,1/X)$ is split, using openness of the local norm group.
Choose the slope first, integral off $o$ and sufficiently small
at $T_0$. Add its zeros off $S\cup\{o\}$ to $T_0$ and include $o$ to form $T$.
Take $u$ close to $c/\gamma$ at $q$, close to one at the other
places of $T_0$, congruent to one at any new zeros of the slope, and
integral outside $\{q,o\}$. Riemann--Roch gives both choices.
At the new zeros, $c$ is integral, so a unit $X$ suffices.

Assume $x$ integral at $T$. Put
\[
 \pi=1/X,\quad a=c+\gamma X,\quad b=\beta^2 X,\qquad
 D_0=1+Xt^2,\quad D_1=1+X(t+1)^2 .
\]
The valuation at $q$ makes $\pi$ nonsquare, so $D_0D_1\ne0$.
The Artin--Schreier algebra of $a$ splits at $q$ and is a field
at $q'$. That of $b$ is a field at $q$ by the odd pole there.
Thus they are distinct quadratic fields over $K$.

Use the polynomial
\begin{equation}\label{nine}
 P=(y^2+y+Xz^2+c)D_0D_1+aD_1+bD_0 .
\end{equation}
It has total degree nine. The factors $D_0,D_1$ are coprime in
$\ov K[x,t]$, and each is coprime to any nonzero polynomial
in $x$ alone. Thus $P$ is primitive in $y$. Over an algebraic
closure of $K(x,t)$ the translation $y\mapsto y+\sqrt X z$
leaves a simple pole at $z=\infty$ in the Artin--Schreier
equation. Hence $P$ is absolutely irreducible.

By Lemma~\ref{lem:c2-fixed-slot}, using $\pi(Xz)^2=Xz^2$,
solubility in $y,z$ for fixed $t$ is equivalent to
\begin{equation}\label{pairvary}
 Q_1=[c,\pi)+[a,t^2+\pi)=[b,(t+1)^2+\pi)=Q_2.
\end{equation}
When using second slot $\pi$, the respective first slots of
$Q_1,Q_2$ are
\begin{equation}\label{twoslots}
 c+\f{c\pi+\gamma}{t^2+\pi}\ \ \t{and}\ \ 
 \f{\beta^2}{(t+1)^2+\pi}.
\end{equation}

At $q$, $Q_1$ is always division. We can make $Q_2$ division
there by taking $t=1+Y$ and using the fact that $[b,Y^2+\pi)$
takes the division value when $b\notin\wp(K_q)$, as proved at
$v_2$ in Theorem~\ref{inert}. At $T\sm\{q,o\}$ the constant
term $[c,\pi)$ vanishes, so both classes can be killed by
taking $t$ with a sufficiently deep pole.

At $S\cup\{o\}$ the class $[c,\pi)$ is zero. If $\pi$ is not
in the maximal ideal, $a,b$ are in the maximal ideal, so both
classes vanish. Otherwise at least one of $t,t+1$ has valuation
at most zero, and the corresponding first slot in
\eqref{twoslots} has positive valuation. Thus the classes
cannot be simultaneously division. We can make both zero
by taking $t$ with a deep pole.

Take $w\notin S\cup T$. If $w(X)>0$, then $Q_2=0$
and $t=0$ gives $Q_1=[\gamma X,\pi)=0$. If $w(X)=0$ then
$[c,\pi)=0$ and $a,b$ are integral. The two second slots in
\eqref{pairvary} differ by one. For integral $t$ at least one
is a unit, and for nonintegral $t$ both have even valuation.
Again simultaneous division is impossible, and both may be
killed by taking a deep pole.

It remains that $w(X)=w(x)=-m<0$. If $m$ is even, at least
one first slot in \eqref{twoslots} is integral. With $\pi$ of
even valuation the corresponding class vanishes. Both vanish
for a residue of $t$ different from zero and one. If $m$ is
odd, take such a residue again. The two invariants, multiplied
by two and read in $\F_2$, are the absolute traces of
\[
 \ov c+\ov\gamma/\ov t^2\ \ \t{and}\ \ 
 \ov\beta^2/(\ov t+1)^2 .
\]
Lemma~\ref{traces} gives either common value.

Consequently, if there is no pole of odd order outside $S$,
equality would force ramification just at $q$. Conversely, if
$w$ is such a pole let $Q$ ramify at $q,w$. The preceding choices
give $Q_1=Q_2=Q$ locally everywhere. The classes $Q+[c,\pi)$
and $Q$ are therefore split by the Artin--Schreier fields of
$a,b$, respectively, by the local invariant formula and the
local-global theorem for the Brauer group over those fields.
Write them as $[a,d)$ and $[b,e)$, respectively. Since $Q\ne0$,
$e$ is not a norm. Lemma~\ref{normpair} now supplies one global
$t$ realizing both classes. Equation \eqref{nine} follows.
\end{proof}

\section{The remaining denominators}\label{bounds}
\setcounter{equation}{0}

\begin{proof}[Proof of Theorem~\ref{almost}]
Take $T$ and $P$ from Theorem~\ref{oddorder}. Choose $n$
independent separable quadratic extensions $L_i/K$, split at
$S$, with every place of $T$ nonsplit in $L_1$. We can require
the compositum $F$ to be geometric in the function field case,
i.e., to have the same full constant field as $K$.
Indeed, at $n$ further distinct places off $S\cup T$, make the
$i$th extension ramified at the $i$th place and split at all
the others. Impose splitting at $S$ and inertia at $T$ by
weak approximation. For quadratic extensions use local square
classes in characteristic different from two and local
Artin--Schreier classes in characteristic two. The ramification
conditions give independence. Each nontrivial quadratic
subextension ramifies somewhere, excluding a larger constant
field.

For each $L_i$ take the polynomial from Theorem~\ref{fixedmain}
or Theorem~\ref{inert}. Multiply them with $P$, using the same
three unknowns throughout. A pole at $T$ is already covered by
the factor for $L_1$. For $x$ integral at $T$, the variable
extension detects exactly a pole of odd order outside $S$.
The other factors detect a pole at a place not splitting
completely in $F$. This proves \eqref{exactset}. The argument
also works with any prescribed separable quadratic extensions
split at $S$, provided their nonsplit places together cover $T$.

If all dyadic places lie in $S$, the total degree in characteristic
different from two is $4n+4$. In general it is at most
$4nM_K+4$, where $M_K=2\max_{v\mid2}v(2)+2$ for number fields
and $M_K=1$ in odd characteristic. In characteristic two the
degree is $6n+9$.
\end{proof}

We quantify the omission. Use the height relative to $K$ given by
\begin{equation}\label{Ht}
 H_K(x)=\N\mathfrak b(x)\prod_{v\mid\infty}
                 \max(1,|x|_v)^{d_v}\ \ \t{with}\ \ 
 \mathfrak b(x)=\prod_{v(x)<0}\mathfrak p_v^{-v(x)} .
\end{equation}
Here $d_v$ is one or two according as the embedding is real or
complex, and $|\ | _v$ is the usual modulus. In function fields
$\mathfrak b(x)$ denotes the effective pole divisor, written
multiplicatively, with $\N\mathfrak p_v=|\kappa_v|$. Then
$H_K(x)$ is the cardinality of the full constant field raised
to the degree of the pole divisor. In number fields
$H_K(x)=H_{\rm abs}(x)^{[K:\Q]}$ for the absolute Weil height.

\begin{theorem}\label{count}
Let $F/K$ and $P_n$ be as in the construction of
Theorem~\ref{almost}, and put $\delta=2^{-n}$. As $B\to\infty$,
the number of $x\in K\sm\ox$ with $H_K(x)\ls B$ for which
$P_n(x,t,y,z)=0$ has no solution is
\[
 \asymp_{K,S,F} B^{3/2}(\log B)^{\delta-1}.
\]
\end{theorem}

In particular the exponent $3/2$ describes the actual omission
of these polynomials. It gives no lower bound on the omission
of other possible polynomials.

\begin{proof}
Let $\mathcal P$ be the places outside $S$ splitting completely
in $F$. Write $\mathcal C$ for the monoid of integral ideals
(or effective divisors) supported on $\mathcal P$. By
\eqref{exactset} the missed denominators are exactly
\begin{equation}\label{miss}
 \mathfrak b=\mathfrak s\mathfrak c^2,\quad
 \supp\mathfrak s\se S,\quad \mathfrak c\in\mathcal C,\quad
 \mathfrak c\ne1 .
\end{equation}

\smallskip\noindent
{\it Counting the square roots of the denominators.}
For $Y\gs2$ we have
\begin{equation}\label{primeest}
 \sum_{\substack{\mathfrak p\in\mathcal P\\\N\mathfrak p\ls Y}}
       \f1{\N\mathfrak p}=\delta\log\log Y+O(1).
\end{equation}
Indeed apply the prime ideal theorem with its usual error term
to $F$ and use partial summation. In function fields use the
prime number theorem for curves, summing by degree.
A split place contributes $[F:K]$ primes of the same norm.
Away from the finitely many ramified places the rest contribute
a bounded sum, by residue degree at least two. Likewise the
number of members of $\mathcal P$ of norm in $(Y/C,Y]$ is
$\gg Y/\log Y$ for large $Y$ and a sufficiently large fixed
$C$. In function fields take $C$ larger than the size of the
constant field and use geometricity. We also use
\[
 \sum_{\N\mathfrak p\ls Y}\log\N\mathfrak p\ll Y\ \ \t{and}\ \ 
 \sum_{\N\mathfrak p\ls Y}\f{\log\N\mathfrak p}{\N\mathfrak p}
 \ll\log Y,
\]
where the sums are over all primes of $K$.

Set $g(\mathfrak c)=\prod_{\mathfrak p\mid\mathfrak c}
(1-1/\N\mathfrak p)$. We claim that
\begin{equation}\label{idealest}
 \sum_{\substack{\mathfrak c\in\mathcal C\\Y/C<\N\mathfrak c\ls Y}}
 g(\mathfrak c)
 \gg Y(\log Y)^{\delta-1}\ \ \t{and}\ \ 
 \sum_{\substack{\mathfrak c\in\mathcal C\\\N\mathfrak c\ls Y}}1
 \ll Y(\log Y)^{\delta-1}
\end{equation}
for large $Y$. For the upper bound the sum of $1/\N\mathfrak c$
up to $Y$ is $O((\log Y)^\delta)$ by the Euler product and
\eqref{primeest}. Sum $\log\N\mathfrak c$ over the same range.
Writing $\mathfrak c=\mathfrak d\mathfrak p^j$ for each prime
power dividing $\mathfrak c$, the inner sum for fixed
$\mathfrak d$ is
\[
 \sum_{\N\mathfrak p^j\ls Y/\N\mathfrak d,\ j\gs1}
                  \log\N\mathfrak p\ll Y/\N\mathfrak d.
\]
Divide by $\frac12\log Y$ for norms above $\sqrt Y$ and use the
reciprocal sum directly below $\sqrt Y$.

For the lower bound restrict first to squarefree $\mathfrak d$
supported on primes of $\mathcal P$ up to $Y^\epsilon$, for
small fixed $\epsilon>0$. The sum of
$g(\mathfrak d)/\N\mathfrak d$ over all these products is
$\asymp_\epsilon(\log Y)^\delta$ by \eqref{primeest}. Under
these weights the mean of $\log\N\mathfrak d$ is bounded by
$\sum_{\N\mathfrak p\ls Y^\epsilon}(\log\N\mathfrak p)/
\N\mathfrak p\ll\epsilon\log Y$. Thus at least half the weight
has $\N\mathfrak d\ls Y^{1/3}$ for $\epsilon$ small enough.
Adjoin one prime of $\mathcal P$ of norm in
$(Y/(C\N\mathfrak d),Y/\N\mathfrak d]$. There are
$\gg Y/(\N\mathfrak d\log Y)$ choices and this prime is uniquely
recoverable as the largest prime factor. Since $g(\mathfrak p)
\gs1/2$, this proves \eqref{idealest}.

Let $A(X)$ count the denominators in \eqref{miss} of norm at
most $X$. We obtain
\[
 A(X)\ll X^{1/2}(\log(2X))^{\delta-1}\quad(X\gs1).
\]
Indeed, for $\N\mathfrak s\ls\sqrt X$ apply \eqref{idealest}
and use the convergence of the series
\[
 \sum_{\mathfrak s}(\N\mathfrak s)^{-1/2}.
\]
For the larger $\mathfrak s$, its tail is $O(X^{-1/8})$ by
comparison with exponent $1/4$.

\smallskip\noindent
{\it Counting numerators.}
For fixed $\mathfrak b$ of norm at most $B$ the number of
possible $x$ is
\begin{equation}\label{numer}
 \ll_K B(1+\log(B/\N\mathfrak b))^{r},
\end{equation}
with $r$ the number of archimedean places. For function fields
this follows from Riemann--Roch. For number fields group the
archimedean maxima in dyadic intervals. The number of boxes is
$O_K((1+\log(B/\N\mathfrak b))^r)$.
If $R_v$ are the upper radii of one box, then
$\prod_v R_v^{d_v}\ll_K B/\N\mathfrak b$. After dividing each
coordinate by $R_v$, any two distinct points are separated in
sup norm by $\gg_K B^{-1/[K:\Q]}$, since their difference
belongs to $\mathfrak b^{-1}$ and has absolute norm at least
$1/\N\mathfrak b$. Packing in a bounded box proves \eqref{numer}.
Sum this estimate over dyadic ranges of $\N\mathfrak b$ using
$A(X)$. Above $\sqrt B$ the geometric decay absorbs the
logarithmic factor in \eqref{numer}. Below $\sqrt B$ even
$B A(\sqrt B)(1+\log B)^r$ is sufficient.

For the reverse bound take $\mathfrak b=\mathfrak c^2$ with
$Y/C<\N\mathfrak c\ls Y$, $Y=c_0\sqrt B$ and $c_0>0$ fixed
and small. Over number fields, take representatives for
$\mathfrak b^{-1}/\cO_K$ in a fixed bounded fundamental domain
for $\cO_K$. Exactly $\N\mathfrak b\,g(\mathfrak c)$ of them
have exact denominator $\mathfrak b$ by the Chinese remainder
theorem. All have height at most $B$ if $c_0$ is small enough.
In function fields the leading coefficients at the places of
$\mathfrak b$ may be independently prescribed, since the degree
of $\mathfrak b$ minus its reduced support is at least half its
degree. Riemann--Roch gives
$|k|^{1-g_K}\N\mathfrak b\,g(\mathfrak c)$ functions with
exactly that pole divisor, where $k$ is the constant field
and $g_K$ the genus. Now use the lower bound in \eqref{idealest}.
\end{proof}

\begin{remark}
There are $\asymp_K B^2$ elements of $K$ of height at most $B$.
For instance the argument above with all primes, $S=\varnothing$, $\delta=1$ and
$\mathfrak b=\mathfrak c$ gives the upper bound and the
number field lower bound. For the function field lower bound one
may also count coprime pairs of sections as follows. Fix a place
$v$ and take $D=mv$ of norm comparable to $B$, with $\N D\ls B$.
For two uniformly chosen sections of $\mathcal L(D)$ the
probability of no common zero at the places of degree at most
$h$ tends, for fixed $h$, to the product of
$1-|\kappa_w|^{-2}$ over those places. This follows by
Riemann--Roch. For $\deg w\ls\deg D$ the probability of a common
zero at $w$ is $O_K(|\kappa_w|^{-2})$ by
$\dim\mathcal L(D-w)\ls\deg(D-w)+1$. Larger places cannot
occur for a nonzero section. The product is bounded away from
zero and the tail sum tends to zero as $h$ grows. Coprime pairs
with nonzero second section give distinct quotients up to common
constant factors, of height at most $B$. This proves the claim.
Thus the missed set has relative density zero.
\end{remark}

\begin{proof}[Proof of Corollary~\ref{fourunknowns}]
Enlarge $S$ to $S'=S\cup\{v\in V_K:v(2)>0\}$. Applying
Theorem~\ref{almost} to $S'$ with $n=1$, we obtain a quadratic
extension $F=K(\sqrt a)$ with $a\in K^\times\sm K^{\times2}$,
and a polynomial $P_1\in K[x,t,y,z]$. For $u\in K$, put
\[
 r(u)=\frac{4a}{u^2-a}\ \ \t{and}\ \  X(x,u)=x^2-r(u)^2.
\]
The denominator is nonzero for every $u\in K$. If $v(r(u))<0$
for a finite place $v$, then
\[
 u^2=a\left(1+\frac4{r(u)}\right).
\]
Since $v(4/r(u))>2v(2)$, Hensel's lemma shows that the
parenthesized factor is a nonzero square in $K_v$. Thus $a$
is a square in $K_v$ and $v$ splits in $F$. In particular,
$r(u)$ is integral at every nonsplit place.

If $x\in\cO_{K,S'}$, every pole of $X(x,u)$ outside $S'$ is
a pole of $r(u)$, of even order, at a place splitting in $F$.
By \eqref{exactset}, $P_1(X(x,u),t,y,z)$ cannot vanish for
any $u,t,y,z\in K$.

Conversely, suppose $w(x)=-m<0$ at some $w\notin S'$.
If $w$ is nonsplit in $F$, then $X(x,u)$ has a pole at $w$
for every $u\in K$, and \eqref{exactset} applies.
If $w$ splits in $F$, choose a uniformizer $\varpi$ of $K_w$ and
put $r_0=x+\varpi^{1-m}$. Since $w(2)=0$, we have
\[
 w(r_0)=-m\ \ \t{and}\ \ 
 w(x^2-r_0^2)=1-2m<0.
\]
The element $a(1+4/r_0)$ is a nonzero square in $K_w$, by
Hensel's lemma and the splitting of $w$ in $F$. Hence there is
$u_0\in K_w$ with $u_0^2-a=4a/r_0$, so that $r(u_0)=r_0$.
By density of $K$ in $K_w$ and continuity, one can choose $u\in K$
sufficiently close to $u_0$ that $w(X(x,u))=1-2m$.
Now \eqref{exactset} again gives $t,y,z\in K$ with
$P_1(X(x,u),t,y,z)=0$.

Writing $d=\deg_x P_1$, we see that
\[
 Q(x,u,t,y,z)=(u^2-a)^{2d}P_1(X(x,u),t,y,z)
\]
is a polynomial in $K[x,u,t,y,z]$, and its solvability in the
four unknowns $u,t,y,z$ is equivalent to $x\notin\cO_{K,S'}$.
For each $v\in S'\sm S$, take a polynomial $B_v(x,t,y,z)$
representing $\{x\in K:v(x)<0\}$ by Lemma~\ref{balls}.
Then the polynomial
\[
 Q(x,u,t,y,z)\prod_{v\in S'\sm S}B_v(x,t,y,z)
\]
represents $K\sm\ox$ with the same four unknowns. (As usual, we regard an empty
product as one.) The subring assertion follows by the conductor
and finite residue class argument in Section~\ref{modules},
using these four-unknown representations in place of the
three-unknown ones and padding the local tests with a dummy
unknown.
\end{proof}

\section{Descent from a quadratic algebra in characteristic two}
\label{newadd}
\setcounter{equation}{0}

In this section and the next, $K$ is a global function field of
characteristic two. We will detect poles of every order outside $S$. We use a quadratic
extension $E$ and put one additive equation over $E$ in place
of the two equations over $K$ in Section~\ref{add}. Its two
coordinates are coupled by Frobenius. This coupling allows us
to exclude all the places in $S$ and still use poles of arbitrary
order elsewhere.

Write $\wp(z)=z^2+z$. Let
\[
 E=K(\theta)\ \ \t{with}\ \theta^2+\theta=d\notin\wp(K).
\]
We use $\Tr$ and $\operatorname{cor}$ for the trace and the
corestriction from $E$ to $K$, and likewise for $E_v=E\otimes_K
K_v$ over $K_v$. For the split algebra we take sums over the
two factors. For a local field we identify the two-torsion of
its Brauer group with $\F_2$ by twice the invariant. We recall
that under this identification local corestriction for a field
extension is the identity. We use the projection formulas
\[
 \operatorname{cor}[a,c)=[\Tr(a),c),\qquad
 \operatorname{cor}[c,z)=[c,\N_{E/K}z)\qquad(c\in K^\times).
\]
These follow from the projection formula for the cup product
and the trace and norm on the Artin--Schreier and Kummer
groups, respectively (cf. \cite{GilleSzamuely}). For example if $\wp(U)=a$, then
the sum of the translates of $U$ by representatives of
the two Galois cosets satisfies the Artin--Schreier equation
with parameter $\Tr(a)$. Its character is the transfer of
the character of $U$.

\subsection{An additive local-global principle}
As in Section~\ref{add} fix $\pi\notin K^2$ and use primes for
derivatives with respect to $\pi$. For a matrix $M$ over $K$
write $M'$ for its entrywise derivative.

\begin{lemma}\label{twistedadd}
Suppose $M\in{\rm GL}_2(K)$ and
\[
 \det\left(M'+
 \begin{pmatrix}0&d'\\0&0\end{pmatrix}M\right)\ne0 .
\]
For any column $f$ of length two over $K$, the Hasse principle
holds for the system
\begin{equation}\label{twistedsys}
 \binom{u^2+u+dv^2}{v^2+v}
       +M\binom{T^2}{W^2}=f .
\end{equation}
\end{lemma}
\begin{proof}
Use the adelic pairing and the operator $C(A)=\sqrt{A'}$ of
Lemma~\ref{additive}. Write the columns of $M$ as $(m_j,n_j)^{\rm t}$
for $j=1,2$. If an adelic pair $A,B$ annihilates the image
on $K^4$, its adjoint has rational entries
\[
 C(A)+A=r_1,\quad C(dA+B)+B=r_2,\quad
 C(m_j A+n_jB)=r_{j+2}\quad(j=1,2).
\]
Put $R=r_1^2+A^2$ and $L=r_2^2+B^2$. Squaring gives
$A'=R$, $B'=L+d'A+dR$ and
\begin{equation}\label{newadjoint}
 (m_j'+n_jd')A+n_j'B+(m_j+n_jd)R+n_j L=r_{j+2}^2 .
\end{equation}
Conversely, differentiating the two equations
\eqref{newadjoint} gives
\[
 (m_j'+n_j d')(A'+R)+n_j'(B'+L+d'A+dR)=0 .
\]
Thus the determinant assumption recovers both derivative
identities and hence the entire adjoint system.

The two equations \eqref{newadjoint} define a finite \'etale
scheme of degree four. In the order of the equations indexed by
$j=1,2$, the matrix of their linear terms is the transpose of
$M'+\left(\begin{smallmatrix}0&d'\\0&0\end{smallmatrix}\right)M$,
and the matrix of their quadratic terms is the transpose of
$\left(\begin{smallmatrix}1&d\\0&1\end{smallmatrix}\right)M$.
The latter is invertible, so the homogenized quadrics have no
common point at infinity. The former is invertible, so every
intersection is transverse; B\'ezout's theorem gives four
geometric points. The original adelic pair gives a point over
every completion. For completeness, let $G$ act on the four
geometric points of this finite \'etale scheme. If there were
no $K$-rational point, every orbit would have size at least two.
A transitive action on more than one point has a fixed-point-free
element by the orbit-counting formula. In the remaining case,
the orbit decomposition must be $2+2$. If every group element
fixed a point, $G$ would then be the union of the two proper
index-two subgroups fixing each of these two orbits pointwise,
which is impossible. Thus in either case some element of $G$
acts without a fixed point; Chebotarev would give a completion
at which the scheme has no point. Hence it has a $K$-rational
point. Subtract this rational pair from the adelic pair. The
adjoint is now zero locally and the resulting pair gives the
same functional on $K^2$. If $f$ is in the local images everywhere,
that functional vanishes on $f$. Adelic duality as in
Lemma~\ref{additive} proves the assertion.
\end{proof}

\begin{remark}\label{avoidmatrix}
With $M=\tau M_0$, $M_0\in{\rm GL}_2(K)$, one can arrange the
determinant condition by an open condition on $\tau$ at any
one place, within any prescribed nonempty open subset of
$K_v^\times$. After division by $\tau^2$ the determinant is
a quadratic polynomial in $\tau'/\tau$ with leading coefficient
$\det M_0$. The logarithmic derivative is continuous and takes
infinitely many values on every such subset. Indeed multiply
a fixed element by $1+\varpi^{2i+1}$ for arbitrarily large $i$,
with $\varpi$ a uniformizer. The changes in the logarithmic
derivative have distinct orders.
\end{remark}

\subsection{The equation in three unknowns}
Let
\[
 a=a_0+b\theta,\qquad \lambda=\gamma+\theta,\qquad
 Z=t^2+\theta^2+\epsilon,\qquad
 R+\theta Y=\lambda Z
\]
with $a_0,b,\gamma,\epsilon\in K$. Thus
\begin{equation}\label{parts}
 \rho=\gamma+1+d,\quad Y=t^2+\rho+\epsilon,\quad
 R=\gamma Y+\N_{E/K}\lambda,\qquad
 \N_{E/K}\lambda=\gamma^2+\gamma+d.
\end{equation}
Suppose $\epsilon,\rho+\epsilon\notin K^2$. Then $Y$ and $Z$
are invertible for every $t$, also over the completions, by
Lemma~\ref{lem:c2-fixed-slot} and separability. Consider
\begin{equation}\label{descconic}
 Y(y^2+y+dz^2+a_0)=R(z^2+z+b).
\end{equation}

\begin{lemma}\label{twistedconic}
For fixed $t$, over $K$ or $K_v$, equation \eqref{descconic}
is soluble if and only if
\begin{equation}\label{twistedbr}
 Q_1(t)=[b,Y)+\operatorname{cor}[a,\lambda)
   =\operatorname{cor}[a,Z)=Q_2(t).
\end{equation}
In that case there exist $U$ in the quadratic algebra and
$\tau\ne0$ in the base field such that
\begin{equation}\label{tauform}
 \wp(U)=a+\tau\lambda Z.
\end{equation}
\end{lemma}
\begin{proof}
Put $r=R/Y$. The sum of the two classes in \eqref{twistedbr}
is $\operatorname{cor}[a,r+\theta)$. Write
$a=a_0+rb+b(r+\theta)$. The last summand contributes zero,
trivially if $b=0$; for $b\ne0$ use $[c,c)=0$ with $c=b(r+\theta)$
and then $\operatorname{cor}[c,b)=[b,b)=0$. Thus the sum is
$ [a_0+rb,D)$,
where \[D=d+r^2+r=\N_{E/K}(r+\theta)
   =\f{\N_{E/K}(\lambda)\N_{E/K}(Z)}{Y^2}\ne0 .
\]
This last expression proves nonvanishing even over a completion
where the quadratic algebra splits.
On replacing $y$ by $y+rz$ the equation is
$\wp(y)+Dz^2=a_0+rb$. This is the splitting criterion of
Lemma~\ref{lem:c2-fixed-slot}. If $D=s^2$ with $s\ne0$, the
equation is always soluble: take $y=a_0+rb$ and $z=y/s$.
In the original coordinates take $U=y+\theta z$ and
$\tau=(z^2+z+b)/Y$. We may avoid $\tau=0$, since the
projective conic is smooth, has infinitely many points once
soluble, and only finitely many lie at infinity or above the
two possible exceptional $z$.
\end{proof}

\begin{proposition}\label{globaltau}
Let $q$ satisfy $b\in\wp(K_q)$ and
$\operatorname{cor}[a,\lambda)_q\ne0$, and let $r_0$ be an inert place
of $E/K$ with $a\in\wp(E_{r_0})$. Suppose there are local
$t_v$ satisfying \eqref{twistedbr} such that the common class
is nonzero at just a finite even number of places. Then
\eqref{descconic} has a solution $t,y,z$ in $K$.
\end{proposition}
\begin{proof}
Let $M_0$ have columns the coordinates of $\lambda$ and
$\lambda(\theta^2+\epsilon)$ in the basis $1,\theta$.
It is invertible since $\theta^2+\epsilon\notin K$.
We will choose $\tau\in K^\times$ so that
\begin{equation}\label{lifted}
 \wp(U)=a+\tau\lambda\big(T^2+(\theta^2+\epsilon)W^2\big)
\end{equation}
is locally soluble everywhere. Its coordinates are precisely
\eqref{twistedsys} with $M=\tau M_0$ and $f=(a_0,b)^{\rm t}$.

Take a finite set $\Sigma$ containing $q,r_0$, all places with
nonzero common class, all places with nonzero
$\operatorname{cor}[a,\lambda)$, all ramified places of $E/K$
and of the Artin--Schreier algebra of $b$, and all places where
$d,a_0,b,M_0,M_0^{-1}$ are not all integral. At each $v\in\Sigma$
choose $\tau_v$ by Lemma~\ref{twistedconic}, using $T=t_v,W=1$.
Taking traces in \eqref{tauform} gives
$\wp(\Tr U)=b+\tau_vY$, whence
\[
 [b,\tau_v)_v=[b,Y)_v
     =Q_1(t_v)+\operatorname{cor}[a,\lambda)_v .
\]
Thus $\sum_{v\in\Sigma}[b,\tau_v)_v=0$ by the parity hypothesis
and reciprocity. At $r_0$ every value of $\tau_{r_0}\ne0$
works in \eqref{lifted} by taking $T=W=0$, and $b$ is
Artin--Schreier there by taking the trace of an Artin--Schreier
preimage of $a$. Since $r_0$ is inert, $[d,\tau_{r_0})$ is the
valuation parity of $\tau_{r_0}$. Thus we can arrange also
\[
 \sum_{v\in\Sigma}[d,\tau_v)_v=1 .
\]
Local solubility persists under sufficiently close approximation
of the $\tau_v$, by the invertible derivative in the two
coordinates of $U$. Preserve both character conditions and
impose Remark~\ref{avoidmatrix} as well.

Invert a place $o'$ outside $\Sigma$ split completely in a finite
Galois extension of $K$ containing $E$ and the roots of
$\wp(U)=a$ and $\wp(U)=b$. Such places exist by Chebotarev. By the ray class argument of
Lemma~\ref{support} take $\tau$ approximating the $\tau_v$
with divisor off $\Sigma\cup\{o'\}$ equal to a single prime $l$.
Explicitly, approximate first by $\tau_0\ne0$, replace its divisor
away from these places by a prime in the same ray class using
Chebotarev, and multiply $\tau_0$ by the corresponding ray
principal element. Use a modulus supported on $\Sigma$ of large
enough exponents to preserve the approximations.
For both characters, the contribution from $o'$ is zero by
splitting. At all other places outside $\Sigma\cup\{o',l\}$,
$\tau$ is a unit and both Artin--Schreier algebras are unramified
or split, so those contributions are zero as well. By reciprocity
$[d,\tau)_l=1$ and $[b,\tau)_l=0$. Since $l(\tau)=1$ and the two
algebras are unramified or split at $l$, the first condition
makes $l$ inert in $E$ and the second gives $b\in\wp(K_l)$.

At $l$ the quadratic field $E_l/K_l$ is unramified, and
$a=a_0+b\theta$ is integral by the choice of $\Sigma$. Since
$[b,\tau)_l=0$ and $l(\tau)=1$, the unramified Artin--Schreier
character defined by $b$ is trivial. Hence
$\operatorname{Tr}_{\kappa_l/\F_2}(\ov b)=0$. By transitivity
of finite-field trace and $\Tr_{E/K}(a)=b$, we have
\[
 \operatorname{Tr}_{\kappa_{E_l}/\F_2}(\ov a)
   =\operatorname{Tr}_{\kappa_l/\F_2}(\ov b)=0.
\]
The Artin--Schreier equation $\wp(U)=a$ therefore has a
solution over $E_l$, by the residue-field criterion followed by
Hensel's lemma. Take $T=W=0$.
At a place outside $\Sigma\cup\{o',l\}$, put $U=0$ modulo the
maximal ideal and solve the two equations for $T^2,W^2$ there,
using the invertible matrix and perfect residue field. Lift in
$U$. At $o'$ the choice $T=W=0$ works for every $\tau$ by the
splitting condition.

Lemma~\ref{twistedadd} gives a global solution of
\eqref{lifted}. If $W=0$, then $a+\tau\lambda T^2\in\wp(E)$ by
\eqref{lifted}. For $T\ne0$, this gives
$[a,\tau\lambda)=[\tau\lambda T^2,\tau\lambda T^2)=0$;
for $T=0$ it follows directly from $a\in\wp(E)$.
Corestriction at $q$ contradicts $[b,\tau)_q=0$ and
$\operatorname{cor}[a,\lambda)_q\ne0$. Hence $W\ne0$.
Take $t=T/W$ and replace $\tau$ by $\tau W^2$ in
\eqref{tauform}. The two coordinates of $U$ now give
\eqref{descconic}.
\end{proof}

\section{All poles outside a finite set in characteristic two}
\label{everypole}
\setcounter{equation}{0}

We continue with the notation of Section~\ref{newadd}. The local
calculation below uses changes of $t$ at two depths. When these
coincide we use two trace conditions in the residue field.
We write $\mathrm d$ for the differential, to distinguish it
from the Artin--Schreier parameter $d$. If $\varpi$ is a local
uniformizer, the order of a differential is the valuation of its
coefficient of $\mathrm d\varpi$.

\begin{lemma}\label{twochanges}
Let $F$ be a completion of $K$ with valuation $v$ and uniformizer
$\varpi$. Suppose $v(X)=-m<0$, $v(A)=0$ and
$v(\mathrm d A)=0$. Put $P=t^2+\Pi\ne0$ with
$v(P)=s$ even and $v(\mathrm d\Pi)=2j$ finite. Put
\[
 L=2m+s-j-1 .
\]
If $2L\gs s+2$, changing $t$ by $\varpi^L u$ with $u$ integral
permits either value of $[AX^4,t^2+\Pi)$.
A change of valuation greater than $L$ leaves it unchanged.
\end{lemma}
\begin{proof}
Write $P=P_0^2+\varpi P_1^2$. Then $v(P_1)=j$.
For $h=\varpi^L u$ the change of class is
\[
 \left[\f{AX^4h^2}{P+h^2},P\right)
 =\left[\f{AX^4h^2\varpi P_1^2}{P(P+h^2)},\varpi\right).
\]
Indeed apply the change of second slot in
Lemma~\ref{lem:c2-fixed-slot}, first to $P+h^2$ and then to
$P$. The formula for the change of generators works also for
a split symbol and a nonzero coefficient of the nonsquare in
the second slot. The first slot on the right has valuation
at least $-1$ since
\[
 -4m+2L+1+2j-2s=-1.
\]
Replacing $P(P+h^2)$ by $P^2$ in that fraction changes the
first slot by an element of valuation at least one, since
$v(h^2/P)\gs2$; such an element is Artin--Schreier. The resulting
expression is $\varpi^{-1} A V^2 u^2$, where
\[
 V=\f{X^2\varpi^{L+1}P_1}{P}\ \t{with}\  v(V)=0.
\]
Its coefficient of $\varpi^{-1}$ can be removed by adding
$\varpi$ times a square, which does not affect the symbol by
\eqref{eq:c2-splitting}. (The coefficient field is perfect.)
Its constant coefficient is
$A_1\ov V^2\ov u^2$, where $A_1$ is the coefficient of
$\varpi$ in $A$ and is nonzero by hypothesis. Thus the change in the invariant is
$\tr_k(\beta\ov u^2)$ for a fixed $\beta\in k^\times$, where
$k$ is the residue field and $\tr_k$ its absolute trace. Indeed
use the unramified norm criterion. This is a surjective additive
function of $\ov u$. For a change of valuation greater than $L$
the unreduced first slot above already has valuation at least
one, and hence gives zero. This proves the lemma.
\end{proof}

\begin{theorem}\label{c2full}
Let $K$ be a global function field of characteristic two and
$S\se V_K$ finite. Then $K\sm\ox$ is diophantine over $K$ with
three unknowns.
\end{theorem}

\begin{proof}
We may suppose $S\ne\varnothing$, as explained in
Section~\ref{params}. By weak approximation take $d_1,d_2\in K$
with respective pole orders one and three at every place of $S$.
Put $d_3=d_1+d_2$. All three define quadratic fields nonsplit
at $S$. At every place where $d_1,d_2$ are integral, at least
one of the three fields splits, by additivity of the absolute
residue trace. We will use one polynomial for each field,
and finitely many local factors.

\smallskip\noindent
{\it The constants.}
Fix $d$ among the three and let $E=K(\theta)$ as before.
Choose three distinct places $q,r_0,o$ off $S$ where $d$ is
integral, with $q$ split and $r_0,o$ inert in $E$.
For $\lambda=\gamma+\theta$ choose $\gamma\in K$ such that
in the split algebra at $q$ the first component of $\lambda$
has valuation one. The second then has valuation zero.
Choose $A=A_0+B\theta\in E$ by imposing the following conditions.
\begin{compactitem}
\item At $q$ both components of $A$ are integral with residue
of absolute trace one.
\item At $S\cup\{o\}$ take $v(B)=3$ and $v(A_0)>0$.
\end{compactitem}
This is possible by weak approximation. On $S\cup\{o\}$ use
the extension of $v$ to $E_v$ with its original normalization
on $K_v$. We have $v(\theta)\gs-3/2$, so $v(A)>0$ there.
At each such $v$ fix an upper bound $c_v$ for $v(t+\theta)$
as $t$ runs through $K_v$. This exists since $K_v$ is closed
in $E_v$ and $\theta\notin K_v$. Choose $C\in K^\times$ with
\[
 q(C)=3,\qquad v(C)>2c_v\quad (v\in S\cup\{o\}).
\]
In particular $C$ and $B$ are nonsquare, and so is $A$ in $E$
since its trace is $B$. The element $\rho$ of \eqref{parts}
is nonsquare as well. In fact if the two components of
$\theta$ at $q$ are $\theta_1,\theta_2$, then
$\rho=\theta_2^2+\lambda_1$ with $q(\lambda_1)=1$.

Away from $S\cup\{o\}$ take a finite exceptional set $T_0$
containing $q,r_0$ and all places where any of the following
conditions fails:
\begin{compactitem}
\item $d,\gamma,A_0$ are integral and $B,C,\N_{E/K}\lambda$
are units.
\item $\mathrm d B,\mathrm d C,\mathrm d\rho$ have order zero
and at every place above the given place both $A$ and
$\mathrm d A$ have order zero.
\item The residue field has more than $16$ elements.
\end{compactitem}
Since the differentials are nonzero, only finitely many
places are excluded by the differential conditions. Here
the test for $A$ is made on the curve with function field $E$,
and the other tests are made over $K$. We include also the poles of all three $d_i$
outside $S\cup\{o\}$.

Take a linear polynomial $X=u_0+u_1 x$ with $u_1\ne0$.
For inputs integral on $T_0$ require $X\eq1$ modulo $\m_q$
at $q$, and $X$ so small at the rest of $T_0$ that $AX^4$
has positive valuation at every place above it. Choose $u_1$
first with no poles off $o$ and with sufficiently high valuations
at $T_0$. Add all its zeros outside $S\cup\{o\}\cup T_0$ to
$T_0$. Choose $u_0$ integral off $o$ meeting the prescribed
conditions and vanishing at the new places. Both choices follow
from Riemann--Roch, allowing an arbitrarily large pole at $o$.
Put $T=T_0\cup\{o\}$ for this enlarged $T_0$.

\smallskip\noindent
{\it The polynomial.}
Assume for now that $x$ is integral on $T$. In particular
$X\ne0$. Make the substitutions
\begin{equation}\label{powers}
 a=AX^4,\qquad a_0=A_0X^4,\qquad b=BX^4,
 \qquad \epsilon=C/X^4.
\end{equation}
Both $\epsilon$ and $\rho+\epsilon$ are nonsquare by the
conditions at $q$, since $q(\epsilon)=3$ and
$q(\rho+\epsilon+\theta_2^2)=1$. Set
\[
 Y_0=X^4(t^2+\rho)+C\ \ \t{and}\ \ 
 R_0=\gamma Y_0+X^4\N_{E/K}\lambda.
\]
We use the polynomial
\begin{equation}\label{fullpoly}
 P=Y_0(y^2+y+dz^2+A_0X^4)+R_0(z^2+z+BX^4).
\end{equation}
Its degree is at most $10$. It gives \eqref{descconic} after
division by $X^4$. We will check \eqref{twistedbr} place
by place. We will also use the elementary implication
\begin{equation}\label{deepnorm}
 v(ch)>0,\quad 1+h\ne0\quad\Longrightarrow\quad [c,1+h)=0 .
\end{equation}
For $c\ne0$, solve $z+cz^2=h$ by applying Hensel's lemma to
$\wp(cz)=ch$. Then $1+h$ is the norm of $1+z\alpha$ with
$\wp(\alpha)=c$.

\smallskip\noindent
{\it The exceptional places.}
At $q$, $b$ has residue trace zero and lies in $\wp(K_q)$,
whereas $\operatorname{cor}[a,\lambda)$ is nonzero by the odd
valuation of $\lambda_1$ and the trace-one residues. Thus
$Q_1=1$ for every $t$. Taking $t=\theta_1$ gives $Q_2=1$ since
the two components of $Z$ have valuations three and zero.
At $T\sm\{q,o\}$ both $a$ and $b$ are Artin--Schreier locally.
This gives $Q_1=Q_2=0$ and also gives the hypothesis at $r_0$
of Proposition~\ref{globaltau}.

At $S\cup\{o\}$ both classes vanish if $X$ is integral.
If $v(X)<0$, then
\[
 v\left(a\,\f{\epsilon}{(t+\theta)^2}\right)
 \gs v(A)+v(C)-2c_v>0 .
\]
Thus \eqref{deepnorm} gives $Q_2=0$ for all $t$ since
$Z=(t+\theta)^2+\epsilon$. We have $v(b)=3+4v(X)$ negative
odd. Hence $[b,t^2+\rho+\epsilon)$ takes both values. Indeed
take a deep pole of $t$ for zero. For the other value write a
non-norm as $P_0^2+(\rho+\epsilon)P_1^2$ and take $t=P_0/P_1$
as in Section~\ref{fixed}. Thus $Q_1=Q_2=0$ can be achieved.

\smallskip\noindent
{\it Integral inputs elsewhere.}
Let $w\notin S\cup T$. If $w(x)\gs0$ then $w(X)\gs0$.
For $w(X)>0$ both classes vanish. If $w(X)=0$ then $a,b$
are integral and $\lambda$ is a unit everywhere above $w$,
so $\operatorname{cor}[a,\lambda)=0$ there. For $w(t)<0$
both classes vanish by the even valuations of the second slots.
For integral $t$, $Q_1\ne0$ requires $Y$ to reduce to zero.
But then $R=\gamma Y+\N_{E/K}\lambda$ is a unit. Hence
$\lambda Z=R+\theta Y$ is a unit above $w$, so $Q_2=0$.
This proves that simultaneous nonzero values are impossible
at these integral inputs.

\smallskip\noindent
{\it A pole of arbitrary order.}
Now suppose $w(x)=-m<0$, so $w(X)=-m$. Then
\[
 w(\epsilon)=4m,\qquad
 w(\mathrm d\epsilon)=4m,\qquad
 w(\mathrm d(\rho+\epsilon))=0 .
\]
The following identity will be useful at every place over $w$:
\begin{equation}\label{unitzero}
 [a,Z)=[a\epsilon/Z,\epsilon)=[AC/Z,C).
\end{equation}
Indeed apply the change of generators in
Lemma~\ref{lem:c2-fixed-slot} with nonsquare second slot
$\epsilon$ and with $P=t+\theta$, $Q=1$ in that lemma. This
calculation is valid in each local field factor of $E$ since
$\epsilon$ stays nonsquare there. Also $X^4$ is a square.
In particular, if $Z$ is a unit at a place over $w$, then
$AC/Z$ is integral and $C$ is a unit, so the symbol vanishes
by the unramified norm criterion.
First, whether or not $E$ splits at $w$, choose an integral $t$
so that $Y$ and $t+\theta$ above $w$ are units. The first
condition excludes one residue and the second excludes at most
two, because the residue fields above $w$ are finite and perfect.
Then $Q_2=0$ throughout this residue class.
Lemma~\ref{twochanges} for $B$ and $Y$, with $s=j=0$, allows
$Q_1=0$ by a change at depth $2m-1\gs1$.

Suppose next that $E$ splits at $w$. We claim that we can
achieve $Q_1=Q_2=1$ as well. Use the first component $\theta_1$
at this place and put $k=2m-1$. Take
\[
 t=\theta_1+\varpi^k u\ \ \t{with}\  u\in\cO_w^\times ,
\]
where $\varpi$ is a uniformizer. Here $Y$ is a unit since
$\rho+\theta_1^2=\lambda_2$ is a unit. Also $Z_2$ is a unit,
so only $Z_1$ contributes to $Q_2$. By the proof of
Lemma~\ref{twochanges} applied at $\theta_1$,
\[
 Q_1(t)=Q_1(\theta_1)+\tr_{\kappa_w}(\beta\ov u^2)
              \quad\text{for some }\beta\in\kappa_w^\times .
\]
Both trace values occur with $\ov u\ne0$.

If $m\gs2$, choose $u$ making $Q_1=1$. We have
$w(Z_1)=2k$ and $w(\mathrm d Z_1)=4m$. Apply
Lemma~\ref{twochanges} to the first component of $A$
and to $Z_1$, with $s=2k$ and $j=2m$. The depth is
\[
 L=2m+2k-2m-1=4m-3>2m-1=k .
\]
Here $2L\gs s+2$ because $m\gs2$. This change preserves
$w(t-\theta_1)=k$ and the unit conditions for $Y$ and $Z_2$,
and gives $Q_2=1$ without changing $Q_1$.

If $m=1$ the depths coincide. Write $C=C_0^2+\varpi C_1^2$
locally. The condition $w(\mathrm d C)=0$ means that $C_1$
is a unit. Denote the first component
of $A$ by $A^{(1)}$. By \eqref{unitzero} we get
\[
 Q_2(t)=\left[\f{A^{(1)}\varpi C_1^2}{Z_1},\varpi\right)
       =\tr_{\kappa_w}(\alpha/\ov u^2)
       \quad\text{for some }\alpha\in\kappa_w^\times .
\]
In fact $Z_1=\varpi^2 u^2+\epsilon$ with $w(\epsilon)=4$.
Replacing $Z_1$ by $\varpi^2 u^2$ changes the first slot by an
element of positive valuation, hence does not change the symbol.
The new first slot is $\varpi^{-1}A^{(1)}(C_1/u)^2$.
Its coefficient of $\varpi^{-1}$ can again be removed by adding
$\varpi$ times a square. The remaining residue is the coefficient
of $\varpi$ in $A^{(1)}$ times $(\ov C_1/\ov u)^2$; the former
is nonzero by the differential condition on $A$. This proves
the asserted formula with $\alpha\ne0$.

For clarity, over a finite field $k_0$ of cardinality $Q>16$
in characteristic two, with $\alpha\beta\ne0$, the two traces
of $\beta s$ and $\alpha/s$ take all four pairs of values on
$k_0^\times$. Each single additive character sum is $-1$.
The sum for their product is bounded in absolute value by
$2\sqrt Q$, by the Hasse bound on
$\wp(V)=\beta s+\alpha/s$. Its smooth projective model has
genus one by the two simple poles, with one rational point over
each pole. Each pair occurs at least $(Q-3-2\sqrt Q)/4$ times.
Take $s=\ov u^2$. This proves the claim also for a simple pole.

\smallskip\noindent
{\it Conclusion.}
If $x\in\ox$, a solution of \eqref{fullpoly} would give a
common Brauer class ramified just at $q$, contrary to
reciprocity. If $x$ is integral on $T$ and has a pole $w$
outside $S\cup T$ split in $E$, choose the common nonzero
value at $q,w$ and zero elsewhere. Proposition~\ref{globaltau}
gives a global solution of \eqref{fullpoly}.

Finally take the union $T^*$ of the three finite sets $T$.
Multiply the three polynomials \eqref{fullpoly} and the local
polynomials of Lemma~\ref{balls} for a pole at each member of
$T^*$, using the same $t,y,z$. The extra factors take care
of all inputs where a specialization with $X=0$ could occur.
Every remaining pole outside $S$ splits in at least one of the
three fields. This proves the theorem.
The resulting degree is at most $30+4|T^*|$ since the
clearing of the denominator in Lemma~\ref{balls} gives
degree at most four for a single pole condition.
\end{proof}

\begin{remark}
Each of the three main polynomials \eqref{fullpoly} is absolutely
irreducible. Over $\ov K(x,t)$ the projective conic is smooth by
the calculation with $D$ in Lemma~\ref{twistedconic}.
Over $\ov K[x,t]$ the coefficients $Y_0,R_0$ are coprime
by \eqref{parts}, since $C\ne0$. Now use primitivity.
\end{remark}

\section{Local squares at the denominator primes of a number field}
\label{sharp}
\setcounter{equation}{0}

We return to a number field $K$. For ordinary integers we can
further reduce the exceptional set of Theorem~\ref{almost}.
We also give a lower bound for every finite union of equations
of the form used here. No conclusion about arbitrary
three-unknown polynomials is implied by this lower bound.

\subsection{An additional quartic}
\begin{theorem}\label{localsquare}
For every $n\gs1$ we can choose $F/K$ as in Theorem~\ref{almost}
with $S=\varnothing$ and a polynomial $G_n\in K[x,t,y,z]$
such that
\begin{equation}\label{nonsquarepole}
\begin{split}
 &\exists t,y,z\in K\ [G_n(x,t,y,z)=0]\\
 \iff&\text{there is a pole $v$ of $x$ at which either $x\notin K_v^{\times2}$}\\
 & \text{or $v$ does not split
 completely in $F$.}
\end{split}
\end{equation}
The total degree can be taken at most $4nM_K+8$.
\end{theorem}
\begin{proof}
Use the odd-order polynomial of Section~\ref{varying} with
$S=\varnothing$. For the additional polynomial take fresh
constants $c,\rho$ and a linear polynomial $A=u+v_0 x$. Use
\begin{equation}\label{secondquartic}
 y^2-Az^2=f(1+cf)\ \ \t{with}\  f=t^2-A(A+\rho).
\end{equation}
As in Section~\ref{varying}, take a nondyadic place $q$, a
unit $\alpha$ with nonsquare residue there, $q(c)=1$ and
$c,\rho$ negative at the real places. This time require
$\rho-1/(c\alpha)$ integral at $q$. Make the same choice of
$T_0,T,u,v_0$ as in that section for the new data, with
$v_0$ a nonzero square. This is possible by taking the
square of an integral element sufficiently small at $T_0$
before choosing $u$. Enlarge the finite exceptional set
to include the one for the odd-order polynomial. Call the
union $T'$.

Suppose $x$ is integral on $T'$ and every pole of $x$ has
even order. We show that \eqref{secondquartic} is soluble
exactly when $x$ is locally nonsquare at some pole.
At $q$, $A(A+\rho)-1/c$ is integral and $q(A(A+\rho))=-1$.
As in Section~\ref{varying} this excludes $f=0$, forces
$q(f)=-1$ on any solution, and permits a local choice with
$q(1+cf)=1$. The other places of the new $T$ split, and
the real calculation is unchanged. At a remaining finite
place where $x$ is integral, $c$ is a unit. If $A$ is
nonsquare, negative valuations of $f$ give squares and
positive valuations give $1+cf\eq1$ modulo the maximal ideal.
A unit $f$ is a norm if $A$ is a unit and is a square if
$A$ has positive valuation. Local solubility with both factors
norms follows by taking a deep pole of $t$ in the unit case
and a unit $t$ with $1+\ov c\,\ov t^2$ a nonzero square
otherwise, as before.

At any pole $w$ of $x$ we have $A\sim x$ since $v_0$ is
a square unit there. If $x$ is locally nonsquare, the extension
is unramified quadratic. A deep pole of $t$ makes both factors
norms. We can also prescribe $f$ of valuation $-1$, since
\[
 A(A+\rho)+f=A^2(1+\rho/A+f/A^2)
\]
is square. Then $w(1+cf)=-1$ as well. Hence if such a pole
exists, choose the non-norm class there and at $q$, using
norms elsewhere, and apply Lemma~\ref{ct}. If none exists,
reciprocity for $(A,f)$ gives a contradiction.

Choose $F$ by Section~\ref{bounds} with all of $T'$ inert in
the first quadratic field. Multiply the $n$ fixed-field factors
and the two quartics. Poles on $T'$ and poles of odd order
are already covered by the other factors, so the restriction
made in analysing \eqref{secondquartic} costs nothing.
\end{proof}

\subsection{A limitation of the norm equations}

Consider finitely many equations over $K$ of the form
\begin{equation}\label{class}
 y^2-A_i(x)z^2=c_i f_i(x,t)g_i(x,t),
\end{equation}
where $A_i\in K[x]$ is nonzero of degree at most one,
$c_i\in K^\times$, and $f_i,g_i$ are monic coprime separable
quadratics in $t$ over $K(x)$. We consider their union of
solubility sets and allow arbitrary modifications at finitely
many inputs. The leading coefficient $c_i$ can also be
multiplied by a nonzero square in $K(x)$ by rescaling $y,z$.
Thus these equations include the factors of
Theorems~\ref{almost} and~\ref{localsquare} over number fields.
Let $L$ be obtained by adjoining to $K$ square roots of the
leading coefficients of all the $A_i$, using the constant
itself in degree zero. Write $\delta=1/[L:K]$.

\begin{theorem}\label{barrier}
Suppose the union just described is disjoint from $\ox$, with
$S$ finite. Then the number of elements of $K\sm\ox$
of relative height at most $B$ which it misses is
\[
 \gg B^{3/2}(\log B)^{\delta/2-1}
\]
for all
sufficiently large $B$. The implied constant may depend on
the family, $K$ and $S$.
\end{theorem}

\begin{proof}
We first prove a transfer assertion for one equation, omitting
the subscript $i$. Exclude the finitely many parameters at which
coefficients are undefined, $A=0$, the product of the quadratics
is not separable, or a modification was made. At every real
embedding restrict $x$ to a sufficiently far positive ray. On
this ray the sign of $A$ and the real root pattern of the two
monic quadratics are constant, including the relative order of
their roots. In particular the pairs of signs attained by
nonzero $f,g$ are constant as sets.

Suppose that the equation is soluble at $x$. Assume at each
pole $v$ of $x$ that $A(x)$ is a local square and, for
nonconstant $A$, that its root $\xi$ is integral at $v$.
We claim there are infinitely many integral inputs with a
solution. If $A(x)$ is a global square, this is immediate by
the substitution below: $A(n)$ is then square as well, and the
split norm form represents every element of $K$. Otherwise there
are local $t_v$ for which $cfg$ is a nonzero norm and $(A(x),f(x,t_v))_v=-1$
at just a finite even number of places. For a global solution
with $fg\ne0$ this follows from reciprocity. If $f$ has a
rational root, choose $t_v$ close to that root with $cfg$ a
nonzero square, possible by the simple zero and the local
inverse function theorem. The sign is then the Hilbert
symbol of $A(x)$ with $cg$ evaluated at the root. Use
reciprocity again. At a rational root of $g$ use the same
argument with $f$ evaluated there.

For nonconstant $A$ set $\xi$ equal to its root, and otherwise
put $\xi=0$. Consider
\[
 n=\xi+h^2(x-\xi)\ \ \t{with}\  h\in\cO_K .
\]
For $h\ne0$ the global square class of $A(n)$ is unchanged.
At the poles of $x$ take $h$ sufficiently divisible to make
$n$ integral. At all other finite places in a finite set take
$h$ sufficiently close to one. Include the denominator places
of $\xi$, all dyadic places, the supports of $c,A(x)$ and all
places with a negative sign, except for the already treated
poles of $x$. Then $n$ is integral everywhere and the local
choices of $t_v$ with their norm and sign conditions persist
at the places of approximation to one. At the poles the algebra
is split. The Chinese remainder theorem permits arbitrarily
large positive real images of $h$ simultaneously by addition
of multiples of a positive rational integer. Choose the initial
rays for $x$ above $\xi$. Thus $n$ stays on the same rays, the
real signs can be retained and all exceptional inputs avoided.
At every remaining finite place $A(n)$ has the class of a
unit and $c$ is a unit. A sufficiently deep pole of $t$ makes
both monic quadratics squares and $c$ is a norm. The parity is
preserved, so Lemma~\ref{ct} applied to $f,cg$ gives a solution
at $n$. This proves the transfer assertion.

Take common real rays and let $\mathcal P$ be the primes split
completely in $L$, deleting $S$ and the finitely many dyadic
places and places where a leading coefficient is not a unit
or some $\xi$ is nonintegral. If $x$ has all poles in
$\mathcal P$ and is locally square at each pole, then each
$A_i(x)$ is locally square there, by Hensel's lemma. The
transfer assertion shows that on these rays all such
nonintegral $x$ are missed, apart from finitely many exceptions.

It remains to count. Use the notation of Section~\ref{bounds}
for $\mathcal C,g$ with this $\mathcal P$ (whose prime density is
$\delta$ by Chebotarev), and let
$\omega(\mathfrak c)$ count distinct prime divisors. For exact
denominator $\mathfrak b=\mathfrak c^2$ with $\mathfrak c\in
\mathcal C$, the number of classes modulo $\cO_K$ with these
local square conditions is
\[
 \N\mathfrak b\,g(\mathfrak c)\,2^{-\omega(\mathfrak c)} .
\]
Indeed, at each pole exactly half of the nonzero leading
residues are squares. Translate a bounded fundamental domain
by a fixed large positive integer to meet the real ray conditions
throughout. Thus all the representatives have height at most
$B$ for $\N\mathfrak c\ls Y=c_0\sqrt B$ with $c_0$ small.

The lower estimate in \eqref{idealest} holds with
$g(\mathfrak c)$ replaced by
$g(\mathfrak c)2^{-\omega(\mathfrak c)}$ and $\delta$ in the
logarithm replaced by $\delta/2$. Indeed the initial Euler
product has local factors $1+g(\mathfrak p)/(2\N\mathfrak p)$,
the mean logarithm only decreases and the final prime
contributes a factor at least $1/4$. Restricting to
$Y/C<\N\mathfrak c\ls Y$ proves the lower bound.
\end{proof}

\begin{corollary}\label{sharpcount}
For $G_n$ of Theorem~\ref{localsquare} the number of missed
nonintegers of height at most $B$ is
\[
 \asymp_{K,F} B^{3/2}(\log B)^{2^{-n-1}-1}.
\]
\end{corollary}
\begin{proof}
In the construction take the slope of the odd-order test
also to be a square, as for \eqref{secondquartic}. Then
$L=F$ in Theorem~\ref{barrier}, giving the lower bound.
For the upper bound \eqref{nonsquarepole} gives precisely
the indicated local square restrictions, with all dyadic
places already excluded from the support by the choice of
$F$. For each denominator, the packing bound in \eqref{numer}
can be multiplied by $2^{-\omega(\mathfrak c)}$. Indeed in
each archimedean box the number of representatives of a single
class modulo $\cO_K$ is $O_K(B/\N\mathfrak b)$ by the same
packing argument with differences in $\cO_K$. Now the upper
bound of \eqref{idealest} with weight
$2^{-\omega(\mathfrak c)}$ has logarithmic exponent
$\delta/2-1$. The reciprocal sum uses the local factors
$1+1/(2(\N\mathfrak p-1))$, and in the logarithmically
weighted sum the weight of $\mathfrak d\mathfrak p^j$ is at
most that of $\mathfrak d$. Summing over dyadic ranges as in
Section~\ref{bounds} proves the assertion.
\end{proof}

\section{An obstruction to one-unknown representations}\label{oneobstruction}
\setcounter{equation}{0}

\begin{proof}[Proof of Theorem~\ref{oneunknownobstruction}]
Put $R=\ox$ and suppose that there is a polynomial $P\in K[X,Y]$
such that, for every $x\in K$ we have
\[
 x\notin R\iff\exists y\in K\ [P(x,y)=0].
\]
Since $R$ is infinite, $P$ is nonzero. Choose a place
$w\in V_K\sm S$ and an element $\pi\in K$ with $w(\pi)=1$.
The complement of $R$ is also infinite, since $\pi^{-m}\notin R$
for every positive integer $m$. Hence $\deg_Y P>0$. Write
\[
 P(X,Y)=c(X)\prod_{i=1}^r P_i(X,Y)^{e_i}\ \ \t{with}\ c(X)\in K(X)^\times,
\]
where the $P_i$ are distinct monic
irreducible polynomials in $K(X)[Y]$ of positive degree in $Y$, and the $e_i$
are positive integers. Let $E\se K$ be the finite set consisting
of the zeros and poles of $c(X)$ and the poles of the coefficients
of the $P_i$. The factorization specializes at every $x\in K\sm E$.

If some $P_i$ has degree one in $Y$, it has a root in $K$ after
every specialization outside $E$, contradicting the infinitude
of $R$. Thus $\deg_Y P_i\gs 2$ for all $i$.

Set $d_i=\deg_Y P_i$ and take a prime number $\ell>\max_i d_i$.
Put $\phi(T)=\pi^{-1}+T^\ell$, where $T$ is an indeterminate.
For any $t\in K$, since $\ell w(t)\ne-1$, we have
\[
 w(\phi(t))=\min\{-1,\ell w(t)\}\ls -1,
\]
where the formula also holds at $t=0$ with $w(0)=+\infty$.
In particular, $\phi(t)\notin R$ for every $t\in K$.

Identify $F=K(X)$ with a subfield of $L=K(T)$ via $X=\phi(T)$.
Then $[L:F]=\ell$, since $U^\ell-(X-\pi^{-1})$ is irreducible
in $K(X)[U]$ by Eisenstein's criterion at $X-\pi^{-1}$.
For each $i$, choose a root $\alpha_i$ of $P_i(X,Y)$ in an
algebraic closure of $L$ and put $M_i=F(\alpha_i)$.
We have $[M_i:F]=d_i$, and hence
\[
 \ell[LM_i:L]=d_i[LM_i:M_i].
\]
As $\gcd(\ell,d_i)=1$ and $[LM_i:L]\ls d_i$, we get
$[LM_i:L]=d_i$. Thus each $P_i(\phi(T),Y)$ is irreducible
in $K(T)[Y]$, no matter $P_i$ is separable or not.

Every global field is Hilbertian \cite[Theorem~13.4.2]{FriedJarden}.
If $\ch(K)=p>0$, then $\pi\notin K^p$ since $w(\pi)=1$, so $K$
is imperfect. By Hilbert's irreducibility theorem, including
Uchida's extension to possibly inseparable polynomials over
imperfect Hilbertian fields \cite[Proposition~12.4.3]{FriedJarden},
we can choose $t\in K$ such that $\phi(t)\notin E$ and all the
$P_i(\phi(t),Y)$ are irreducible in $K[Y]$.
Indeed, the nonconstant map $\phi$ has only finitely many
preimages in $K$ of the finite set $E$, and these can be
excluded in the Hilbert specialization.
Since the $P_i$ are monic of degrees $d_i\gs2$ in $Y$, none of
these specializations has a root in $K$. Therefore $P(\phi(t),Y)$
has no root in $K$, although $\phi(t)\notin R$. This contradiction concludes our proof.
\end{proof}

\begin{remark}
For a more general obstruction in terms of thin sets and
essential fibre dimension, see Daans, Dittmann and Fehm
\cite[Corollary~8.5]{DDF}.
\end{remark}


\begin{thebibliography}{99}


\bibitem{CTS}
J.-L. Colliot-Thélène and A. N. Skorobogatov,
{\it The Brauer--Grothendieck Group}, Springer, New York, 2021.


\bibitem{CTSSD87I}
J.-L. Colliot-Th\'el\`ene, J.-J. Sansuc and P. Swinnerton-Dyer,
\emph{Intersections of two quadrics and Ch\^atelet surfaces. I},
J. Reine Angew. Math. \textbf{373} (1987), 37--107.



\bibitem{CTSSD87II}
J.-L. Colliot-Th\'el\`ene, J.-J. Sansuc and P. Swinnerton-Dyer,
\emph{Intersections of two quadrics and Ch\^atelet surfaces. II},
J. Reine Angew. Math. \textbf{374} (1987), 72--168.



\bibitem{Daans2021}
N. Daans,
\emph{Universally defining finitely generated subrings of global fields},
Documenta Math. \textbf{26} (2021), 1851--1869.



\bibitem{Daans2024}
N. Daans,
\emph{Universally defining $\mathbb Z$ in $\mathbb Q$ with $10$ quantifiers},
J. London Math. Soc. \textbf{109} (2024), no.~2, Article e12864.




\bibitem{DDF}
N. Daans, P. Dittmann and A. Fehm,
\emph{Existential rank and essential dimension of diophantine sets},
preprint, \href{https://arxiv.org/abs/2102.06941v5}{arXiv:2102.06941v5}, 2025.


\bibitem{EKM2008}
R. Elman, N. Karpenko and A. Merkurjev,
\emph{The Algebraic and Geometric Theory of Quadratic Forms},
American Mathematical Society Colloquium Publications 56,
American Mathematical Society, Providence, RI, 2008.



\bibitem{FriedJarden}
M. D. Fried and M. Jarden,
\emph{Field Arithmetic}, 3rd ed.,
Ergebnisse der Mathematik und ihrer Grenzgebiete, 3. Folge, vol.~11,
Springer, Berlin, 2008.


\bibitem{GilleSzamuely}
P. Gille and T. Szamuely,
\emph{Central Simple Algebras and Galois Cohomology},
Cambridge Studies in Advanced Mathematics 101,
Cambridge University Press, Cambridge, 2006.


\bibitem{Harpaz}
Y. Harpaz,
\href{https://www.math.univ-paris13.fr/~harpaz/IHP_course_notes.pdf}
{\it Rational points on elliptic fibrations}, Course Notes, Section~5.



\bibitem{K} J. Koenigsmann, {\it Defining $\Z$ in $\Q$}, Annals of Math. {\bf 183} (2016), 73--93.



\bibitem{LidlNiederreiter}
R. Lidl and H. Niederreiter,
\emph{Finite Fields}, 2nd ed.,
Encyclopedia of Mathematics and its Applications 20,
Cambridge University Press, Cambridge, 1997.



\bibitem {M70} Y. Matiyasevich, {\it Enumerable sets are diophantine},
 Dokl. Akad. Nauk SSSR {\bf 191} (1970), 279--282;
English translation with addendum, Soviet Math. Doklady {\bf 11} (1970), 354--357.

\bibitem{N96} M. B. Nathanson, {\it Additive Number Theory: The
Classical Bases}, Grad. Texts in Math., 164, Springer,
New York, 1996.

\bibitem{OAI2}
OpenAI,
{\it A pointwise $2$-converse for elliptic curves with rational
two-torsion}, preprint posted to Github, October 7, 2026.
\href{https://github.com/openai/math/blob/main/preprints/A-pointwise-2-converse-for-elliptic-curves-with-rational-two-torsion-October-7-2026/paper.pdf}{Preprint PDF}.



\bibitem{Po} B. Poonen, {\it Characterizing integers among rational numbers with a universal-ex\-is\-ten\-tial formula}, Amer. J. Math. {\bf 131} (2009), 675--682.

\bibitem{PS}
B. Poonen and M. Stoll,
{\it The Cassels--Tate pairing on polarized abelian varieties},
Ann. of Math. {\bf 150} (1999), 1109--1149.


\bibitem{Qiu}
C. Qiu, {\it The Gross--Zagier--Zhang formula over function fields},
Math. Ann. {\bf 384} (2022), 625--731.


\bibitem{R49} J. Robinson, {\it Definability and decision problems in arithmetic}, J. Symbolic Logic
{\bf 14} (1949), 98--114.

\bibitem{SS}
M. Sch\"utt and T. Shioda, {\it Elliptic surfaces},
in: Algebraic Geometry in East Asia -- Seoul 2008, 51--160, Adv. Stud. Pure Math. 60, Math.
Soc. of Japan, Tokyo, 2010. See also
\href{https://arxiv.org/abs/0907.0298}{arXiv:0907.0298}.


\bibitem{Stichtenoth}
H. Stichtenoth,
\emph{Algebraic Function Fields and Codes}, 2nd ed.,
Graduate Texts in Mathematics 254,
Springer, Berlin, 2009.

\bibitem{Sun7} Z.-W. Sun,
\emph{$\mathbb Q\setminus\mathbb Z$ is Diophantine over $\mathbb Q$ with 7 unknowns},
arXiv:2607.28606, 2026.

\bibitem{Sun4}
Z.-W. Sun,
{\it $\mathbb Q\setminus\mathbb Z$ is diophantine over $\mathbb Q$ with 4 unknowns},
 \href{https://hexagonmath.org/2612.00791}{hexagon:2612.00791}, 2026.

\bibitem{SunXie}
Z.-W. Sun and J. Xie,
{\it On Hilbert's tenth problem with 4 or 5 unknowns},
preprint, \href{https://hexagonmath.org/2612.00568}{hexagon:2612.00568}, 2026.


\bibitem{Tian2025}
Z. Tian,
\emph{Local-global principle and integral Tate conjecture for certain varieties},
J. Amer. Math. Soc. \textbf{38} (2025), no.~3, 703--782.


\bibitem{Ulm}
D. Ulmer, {\it Elliptic curves over function fields}, in: Arithmetic of $L$-functions, 211-280,
IAS/Park City Math. Ser. 18,
American Mathematical Society, Providence, RI, 2011.
See also \href{https://arxiv.org/abs/1101.1939}{arXiv:1101.1939}.


\bibitem{ZS2022}
G.-R. Zhang and Z.-W. Sun,
\emph{$\mathbb Q\setminus\mathbb Z$ is diophantine over $\mathbb Q$ with
$32$ unknowns},
Bull. Pol. Acad. Sci. Math. \textbf{70} (2022), no.~2, 93--106.




\end{thebibliography}
\end{document}